\documentclass[11pt,reqno]{amsart}
\usepackage[T1]{fontenc}
\usepackage{lmodern,amssymb,booktabs,array,tabularx}
\usepackage[expansion=false]{microtype}
\usepackage[hmargin=1in,vmargin=0.94in]{geometry}
\usepackage{xurl}
\usepackage[hidelinks,breaklinks=true]{hyperref}
\hypersetup{
  pdftitle={Semisimplicity of BMW algebras associated with finite Coxeter types},
  pdfauthor={Shoumin Liu and Yongzhi Luan},
  pdfkeywords={BMW algebras, semisimplicity, Coxeter groups, Hecke algebras, Brauer algebras, Gram determinants}}
\allowdisplaybreaks
\newtheorem{theorem}{Theorem}[section]
\newtheorem{lemma}[theorem]{Lemma}
\newtheorem{proposition}[theorem]{Proposition}

\theoremstyle{definition}
\newtheorem{definition}[theorem]{Definition}
\newtheorem{remark}[theorem]{Remark}
\newcommand{\C}{\mathbb C}
\newcommand{\CC}{\C}
\newcommand{\Z}{\mathbb Z}
\newcommand{\ZZ}{\Z}
\newcommand{\QQ}{\mathbb Q}
\newcommand{\OO}{\mathcal O}

\newcommand{\BB}{\mathcal B}
\newcommand{\BMW}{\mathsf{BMW}}
\newcommand{\Br}{\mathsf{Br}}
\newcommand{\rad}{\operatorname{rad}}

\newcommand{\tr}{\operatorname{tr}}
\newcommand{\rk}{\operatorname{rank}}

\newcommand{\ord}{\operatorname{ord}}
\newcommand{\Mat}{\operatorname{Mat}}

\newcommand{\HHt}{\mathcal H_3}
\newcommand{\HHf}{\mathcal H_4}
\newcommand{\Dg}{\mathcal D}
\title[Semisimplicity of BMW algebras]{Semisimplicity of BMW algebras associated with finite Coxeter types}
\author[S. Liu]{Shoumin Liu}
\address[S. Liu]{School of Mathematics, Shandong University, Jinan 250100, China}
\email{s.liu@sdu.edu.cn}
\author[Y. Luan]{Yongzhi Luan}
\address[Y. Luan]{School of Mathematics, Shandong University, Jinan 250100, China}
\email{luanyongzhi@email.sdu.edu.cn}



\begin{document}
\begin{abstract}
We give semisimplicity criteria over \(\C\) for BMW algebras
associated with finite Coxeter diagrams. For the Cohen--Gijsbers--Wales
algebras of types \(D_n,E_6,E_7,E_8\) with invertible loop, the
quantum criterion consists of the Hecke test and one exclusion
\(\delta\ne1+[d-1]_v\) for each classical singular label \(d\)
of Liu and Luan. We prove both directions using the full twist
and two Brauer limits. For Chen-type presentations with the Artin
braids, we determine the dihedral criteria, identify the extra
endpoint condition in type \(B_n\), and give global criteria in
types \(F_4,H_3,H_4\). In type \(I_2(2n)\) with \(n\) odd,
we determine the module structure over the parameter ring and
the dimensions of the surviving cup ideals. In type \(H_4\) we prove
freeness of rank \(452025\) and obtain exactly seventeen loop labels.
\end{abstract}
\maketitle
\setcounter{tocdepth}{1}
\tableofcontents

\section{Introduction}
Fix a finite Coxeter diagram and a complex specialization of a BMW algebra associated with it. We ask when the specialized algebra is a product of full matrix algebras. The answer depends on the presentation and parameter ring. When the algebra is free over its parameter ring, the regular trace determinant defines its singular locus. Our aim is to identify that locus explicitly, including parameters where singular components intersect.

Birman and Wenzl~\cite{BirmanWenzl} and Murakami~\cite{Murakami}
introduced the original BMW algebras for braid groups on strands, with
Coxeter diagram \(A\). Rui and Si~\cite{RSclass} computed their cell Gram
determinants and gave necessary and sufficient conditions for semisimplicity.
H\"aring-Oldenburg~\cite{HO} introduced the cyclotomic BMW algebras and
studied their generic semisimplicity. Rui and Si~\cite{RS} gave the
specialization criterion under admissibility. We use these results for the
strand family and the level-two quotient in type \(B\). Passing to this
quotient kills one cup, leaving a further ideal to analyze in the full
diagram algebra.

Cohen, Gijsbers and Wales~\cite{CGW} introduced the simply laced extensions.
Their work on type \(D\)~\cite{CGWD} and that of Cohen and Wales on
type \(E\)~\cite{CW} establish the rank and generic semisimplicity
theorems and describe the coefficient Hecke algebras.
We construct the exceptional layers directly over the integral
parameter ring and identify their corners with Hecke algebras
after arbitrary base change. This gives four explicit generators
for the pair in \(E_7\).
Liu~\cite[Theorem~6.3 and Remark~6.4]{LiuMorita} proved a generic Morita
equivalence to a direct sum of coefficient Hecke algebras and asked what
happens under specialization. Levaillant~\cite{LevaillantD,LevaillantE}
studied reducibility of the Cohen--Wales representations in types
\(D_n\) and \(E_6\). In type \(D_n\) she proved nonsemisimplicity at
specific parameters and proposed a list of possible exceptions.
Liu and Luan~\cite{LL} classified the classical Brauer fibers, providing
the integer lists used here.

We pass from these classical lists to a criterion in types
\(D_n,E_6,E_7,E_8\) at every complex parameter with invertible loop.
After treating a strand ideal in type \(D\), we show that any further
singularity away from the Hecke zeros forces a full-twist collision
between layers of different sizes. A large-loop degeneration restricts the possible singular curves, and the
finite Brauer fibers identify them.

Chen~\cite{Chen} introduced rank-two deformations and a presentation
for general Coxeter diagrams. We factor the odd dihedral compression
form. For the even presentation with odd half-length we determine
the torsion in each cup ideal and its effect on semisimplicity.
In type \(B_n\) we analyze the ideal left out by the cyclotomic
quotient. In types \(F_4,H_3,H_4\) we construct bases and compute
the determinants that decide semisimplicity. We use the full
\(H_4\) diagram algebra. Its classical specialization~\cite{Andreou}
has a reflection-line stabilizer quotient of order \(120\), whereas
the folded model~\cite{Liu,LL} uses a quotient of order \(60\).

\smallskip\noindent\textbf{Results and scope.}
The table specifies the presentation and parameter range in each case.
The \(m_i\) are skein parameters and \(\delta\) is the simply laced loop. The loop can vanish in the Chen presentations.
\begin{center}
\small
\begin{tabularx}{\textwidth}{@{}l X l@{}}
\toprule
Diagram & Presentation and domain & Criterion\\
\midrule
\(A_{n-1}\) & CGW on \(l\delta\ne0\). For the strand presentation with \(m\ne0\) the known zero-loop criterion is included. & Theorem~\ref{ade:thm:main}, Remark~\ref{rem:A-zero}\\
\(D_n,E_6,E_7,E_8\) & CGW on \(l\delta\ne0\), including the Brauer fibers & Theorem~\ref{ade:thm:main}\\
\(I_2(d)\), \(d\) odd & Chen, Definition 2.1, with \(m\ne0\) & Theorem~\ref{ade:thm:odd}\\
\(I_2(2n)\) & Chen, Definition 5.1, with \(m_0m_1\ne0\) & Theorem~\ref{ade:thm:even}\\
\(B_n/C_n\) & Chen-type presentation with the four-braid and \(m_i\ne0\) & Theorem~\ref{ns:main}\\
\(F_4\) & Chen-type presentation with the four-braid and \(m_i\ne0\) & Theorem~\ref{ns:fmain}\\
\(H_3\) & Chen, Definition 8.1, with \(m\ne0\) & Theorem~\ref{ns:h3main}\\
\(H_4\) & Chen, Definition 8.1, with \(m\ne0\) & Theorem~\ref{h4:main}\\
\bottomrule
\end{tabularx}
\end{center}
Here \(B_n/C_n\) refers to the common Coxeter diagram. The cases
\(I_2(4),I_2(6)\) include \(B_2/C_2,G_2\). Disconnected diagrams
give tensor products. Each factor is a quotient of the product by
using one-dimensional Hecke characters on the other components.
Conversely, when the component tests hold, the factors are finite
products of full matrix algebras over \(\C\), and so is their tensor product.

\smallskip\noindent\textbf{The common criterion for diagrams with only odd bonds.}
Use \(m=v-v^{-1}\ne0\) and let \(t\) be the loop. In the simply
laced convention take \(v=r^{-1},\,t=\delta\), with \(\delta\ne0\).
In Chen's convention take \(t=\tau\). For \(A_{n-1}\) with \(n\ge2\), \(D_n,E_6,E_7,E_8\), odd
\(I_2(p)\), \(H_3\) and \(H_4\), the criterion is
\[
 \boxed{\quad P_W(v^2)\ne0,\qquad
       t\notin\{1+[d-1]_v:d\in S_W\}.\quad}
\]
The sets \(S_W\) for \(A,D,E\) are listed in
Section~\ref{ade:sec:parameters}. For odd \(p\) use
\(S_{I_2(p)}=\{1,1-p\}\). The lists \(S_{H_3}=S\) and \(S_{H_4}=S_H\) are given
in Sections~\ref{ns:h3} and~\ref{sec:hfour}.
Diagrams with two classes of simple reflections require separate tests. For the higher-rank Chen presentations we treat both
the positive and the full contraction relations. The results for
\(C_n\) concern the indicated diagram presentation. We make no
identification with a folded quantum algebra. The accompanying
software~\cite{Code} covers the finite computations in
Sections~\ref{ade:sec:parameters} and~\ref{ns:f4}--\ref{sec:hfour}.

\section{Preliminaries}\label{sec:prelims}
We work over \(\C\) after specialization. For a finite-dimensional algebra \(A\), semisimplicity means \(\rad A=0\). Write \(L_a(x)=ax\) for left multiplication. The kernel of the pairing \((a,b)\mapsto\tr L_{ab}\) is \(\rad A\). A composition series of the regular module expresses this trace as the sum of ordinary traces on the matrix blocks of \(A/\rad A\), with strictly positive multiplicities. For an algebra free of finite rank as a module over a parameter ring, the determinant in a free basis therefore tests the specialized fibers. The same criterion holds over a field of characteristic zero by scalar extension.

For a two-sided ideal \(I\), one has \(\rad I=I\cap\rad A\) and \(\rad(A/I)=(\rad A+I)/I\). We take radicals of nonunital algebras using unitization. An ideal with its own identity \(u\) is a direct factor, since \(au=uau=ua\) for all \(a\in A\).

\begin{lemma}\label{lem:matrix-ideal}
Let \(H\) be a finite-dimensional unital algebra over \(\C\).
Give \(\Mat_b(H)\) the product \(U\star V=UGV\) for a fixed
\(G\in\Mat_b(H)\). This algebra has an identity precisely when
\(G\) is invertible. In that case it is isomorphic to \(\Mat_b(H)\)
with ordinary multiplication.
\end{lemma}
\begin{proof}
Testing a proposed identity against the ordinary identity matrix on
both sides shows that it must be \(G^{-1}\). Conversely \(U\mapsto GU\)
is an isomorphism when \(G\) is invertible.
\end{proof}

Thus in a filtration whose successive ideals have this form,
semisimplicity is equivalent to semisimplicity of every coefficient
algebra and invertibility of every intervening matrix. Indeed ideals
and quotients of a semisimple algebra are semisimple with their own
identities. Conversely, split off the lowest unital ideal and proceed
in the quotient. Invertibility can always be tested on \(H^b\), since
an inverse linear map to the action of \(G\) is right \(H\)-linear.

We use equal-parameter Hecke generators satisfying \((T_i-q)(T_i+1)=0\), and write
\[
 [h]^+_q=1+q+\cdots+q^{h-1},\qquad
 P_W(q)=\sum_{w\in W}q^{\ell(w)}
       =\prod_{h\in\mathcal D_W}[h]^+_q .
\]
Here \(\ell\) is Coxeter length and \(\mathcal D_W\) lists invariant degrees with multiplicities. The finite equal-parameter Hecke algebra over \(\C\) at \(q\in\C^\times\) is semisimple exactly when \(P_W(q)\ne0\)~\cite{GP,Sol}. Killing the cups gives the Hecke quotient for the presentations below. We give unequal-parameter Hecke tests in the sections where they are used.

\smallskip\noindent\textbf{Parameter conventions.}
Section~\ref{ade:sec:parameters} uses the normalization of Cohen, Gijsbers and Wales.
From Section~\ref{sec:chen} onwards we use Chen's normalization.
To compare the same-node and three-edge relations on their common domain
\(m\ne0\), \(\delta\ne0\), write \(l_{\rm CGW}\) and \(l_{\rm Ch}\) for the two braid parameters and set
\[
 X_i=g_i,\quad E_i=e_i,\quad l_{\rm Ch}=l_{\rm CGW}^{-1},\quad
 v=r^{-1},\quad m=v-v^{-1}=r^{-1}-r,\quad \tau=\delta .
\]
Indeed \(g_ie_i=l_{\rm CGW}^{-1}e_i\) and \(X_iE_i=l_{\rm Ch}E_i\).
The normalized Hecke generators \(rg_i\) and \(-vX_i\) have respective
parameters \(q=r^2\) and \(q^{-1}=v^2\). Their tests agree since
\(P_W(q^{-1})=q^{-\ell(w_0)}P_W(q)\), where \(w_0\) is the longest element.
We distinguish the Poincar\'e factor \([h]^+_q\) from the symmetric quantum integer
\([j]_v=(v^j-v^{-j})/(v-v^{-1})\), which is unchanged under \(v\mapsto v^{-1}\).

For \(m\ne0\), if \(L=l_{\rm Ch}\) or \(l_{\rm CGW}^{-1}\), then
\[
 (L-v^{d-1})(L+v^{1-d})=mL\bigl(t-1-[d-1]_v\bigr).
\]
This explains the loop formulation in the introduction.
In these families the odd labels are stable under \(d\mapsto2-d\).
For type \(A\) the odd labels are precisely the odd integers in
\([4-n,n-2]\), and type \(D\) adds only even labels. The other
cases follow from the lists. Thus replacing \(v\) by \(-v^{-1}\)
permutes the loop exclusions and replaces the Hecke parameter by its
inverse. The test is independent of the chosen quadratic root.

\section{The simply laced algebras}\label{ade:sec:parameters}

Let \(M\) be a connected finite simply laced Dynkin diagram, with Weyl
group \(W=W(M)\), positive roots \(\Phi^+\), and simple roots \(\alpha_i\)
normalized to have squared length two. The possibilities are
\(A_{n-1}\) (\(n\) strands), \(D_n\) (\(n\ge4\)), and \(E_6,E_7,E_8\).
The algebra on one strand is \(\CC\). We work with the
Cohen--Gijsbers--Wales presentation over
\[
 R_{\mathrm{CGW}}=\ZZ[l^{\pm1},\delta^{\pm1},m]/
       \bigl(m(1-\delta)-(l-l^{-1})\bigr).
\]
The complex fibers are given by \(l,\delta\in\CC^\times\) and
\(m\in\CC\) satisfying this relation. Here \(l\) is the braid parameter
in the convention \(g_i e_i=l^{-1}e_i\), and \(\delta\) is the loop
parameter.

\begin{definition}
The algebra \(\BMW(M)\) is generated by \(g_i,e_i\) at the nodes of \(M\).
The same-node relations are
\[
 g_i^2=1-m(g_i-l^{-1}e_i),\qquad g_ie_i=e_ig_i=l^{-1}e_i,\qquad e_i^2=\delta e_i.
\]
Letters at distinct nonadjacent nodes commute. For each ordered adjacent
pair \(i\sim j\) impose
\begin{align*}
 g_ig_jg_i &= g_jg_ig_j,\\
 g_je_ig_j &= g_ie_jg_i
      +m(e_jg_i-e_ig_j+g_ie_j-g_je_i)+m^2(e_j-e_i),\\
 g_jg_ie_j &= e_ie_j,\qquad e_ig_jg_i=e_ie_j,\\
 g_je_ie_j &=g_ie_j+m(e_j-e_ie_j),\\
 e_ie_je_i&=e_i,\qquad e_ig_je_i=le_i,\qquad
 e_je_ig_j=e_jg_i+m(e_j-e_je_i).
\end{align*}
These are the relations of Cohen and Wales~\cite[Table~1]{CW}.
The extra three-node identities in the type-\(D\) presentation follow
from them~\cite[Remark~3.2]{CGWD}.
\end{definition}

In particular \(g_i^{-1}=g_i+m-me_i\), and word reversal defines an
anti-involution fixing the generators. Choose \(r\in\CC^\times\) with
\(m=r^{-1}-r\), and put \(q=r^2\). The quotient by the ideal of all
cups \(e_i\) is the equal-parameter Hecke algebra \(H_q(W)\). Its
standard generators \(T_i=rg_i\) satisfy
\((T_i-q)(T_i+1)=0\). At \(m=0\) we have \(l=\pm1\), and \(\delta\)
is independent. At \(l=1\), \(g_i\) becomes the simple reflection in
\(\Br(M;\delta)\). The isomorphism given by \(g_i\mapsto-g_i\),
\(e_i\mapsto e_i\) sends \((l,m)\) to \((-l,-m)\), so the other
\(m=0\) fiber is also Brauer. These statements use the integral
presentation, including at \(m=0\)~\cite{CGW,CW,CFW}.

Write \(P_M(q)=\prod_{j\in\mathcal D_M}[j]^+_q\), with degrees
counted with multiplicity.
\[
\begin{array}{ll}
\toprule
M & \mathcal D_M\\
\midrule
A_{n-1} & 2,3,\ldots,n\\
D_n & 2,4,\ldots,2n-2,\ \text{and}\ n\\
E_6 & 2,5,6,8,9,12\\
E_7 & 2,6,8,10,12,14,18\\
E_8 & 2,8,12,14,18,20,24,30\\
\bottomrule
\end{array}
\]
The equal-parameter finite Weyl Hecke algebra over \(\CC\) is split semisimple exactly
when \(P_M(q)\ne0\)~\cite[Theorem~1.1 and (1.9)]{Sol}. The length-additive coset decomposition
in~\cite[Proposition~2.1.1(a)]{GP} shows that the Poincar\'e polynomial
of every standard parabolic divides \(P_M\).

Define the classical integer set
\[
 Z(n)=\bigl([4-2n,n-2]\cap\ZZ\bigr)
       \setminus\{z\in2\ZZ+1:4-2n<z\le 3-n\},\qquad n\ge2.
\]
Let \(S_{A_{n-1}}=Z(n)\setminus\{0\}\) and
\(S_{D_n}=(Z(n)\cup 2Z(n))\setminus\{0\}\), where \(2Z(n)=\{2z:z\in Z(n)\}\).
The exceptional sets are
\begin{align*}
S_{E_6}=\{&-20,-14,-12,-8,-6,-5,-4,-3,-2,1,2,4,5,6,7,8,10\},\\
S_{E_7}=\{&-32,-24,-20,-16,-14,-12,-10,-8,-6,-5,-4,-3,-2,-1,\\
          &1,2,3,4,5,6,7,8,10,12,14,16\},\\
S_{E_8}=\{&-56,-44,-36,-32,-26,-24,-20,-18,-16,-14,-12,-11,\\
          &-10,-9,-8,-7,-6,-5,-4,-2,-1,1,2,3,4,6,7,8,9,10,\\
          &11,12,13,14,16,18,20,22,26,28\}.
\end{align*}
These are the nonzero singular Brauer parameters in the respective types,
by the classical criterion of Rui and Rui--Si~\cite{RuiBrauer,RSBrauer} and
the classifications of Liu and Luan~\cite[Theorems~2.20 and~3.9]{LL}.
The exceptional sets have sizes \(17,26,40\).

\par\ifdim\dimexpr\pagegoal-\pagetotal\relax<11\baselineskip\newpage\fi
\begin{theorem}[The simply laced criterion]\label{ade:thm:main}
On the complex specialization space \(l\delta\ne0\) of the ring \(R_{\mathrm{CGW}}\) above, the Cohen--Gijsbers--Wales algebra of type \(M\) is semisimple precisely as follows.
\begin{enumerate}
\item If \(m\ne0\), choose \(r\) with \(m=r^{-1}-r\). It is necessary and sufficient that
\[
 P_M(r^2)\ne0,\qquad
 l\notin\{r^{d-1},-r^{1-d}:d\in S_M\}.
\]
\item If \(m=0\), then \(l=\pm1\), and the condition is \(\delta\notin S_M\) for either sign.
\end{enumerate}
\end{theorem}

\smallskip\noindent\textbf{Proof of Theorem~\ref{ade:thm:main}.}
We first recall the strand case and identify the part of type \(D\)
which it controls. For the remaining layers, we prove that a
layer with its own identity is semisimple whenever the
Hecke test holds. Section~\ref{ade:sec:twists} constructs these identities away from
full-twist collisions between different layers. Section~\ref{ade:sec:geometry} uses
two Brauer limits to determine exactly which collision curves are
singular.

\subsection{The orbit filtration}
\subsubsection{The strand criterion}

In the convention of Rui--Si \cite[Theorem~5.9]{RSclass}, their
braid parameters \(r,q\) are our \(l,r\) and their skein difference is
\(r-r^{-1}\) in our notation. When \(m\ne0\) and \(\delta\ne0\),
\(l=r^{-1},-r\) are absent. The exclusion list of Rui and Si for \(n\ge3\)
is the union, for \(3\le j\le n\), of
\[
 \{r^{3-2j},\ \pm r^{3-j},\ -r^{2j-3},\ \pm r^{j-3}\}.
\]
For each \(j\) this is the signed lift of the three labels
\(4-2j,4-j,j-2\), with repetitions allowed. Deleting the label zero
and taking the union gives \(S_{A_{n-1}}\), since the two lifts
of zero have \(\delta=0\). Their Hecke condition gives
\(P_{A_{n-1}}(r^2)\ne0\).
For two strands only the repeated roots of the Hecke quadratic cause
degeneracy on the invertible-loop domain, since \(e_1/\delta\) splits off the one-dimensional cup ideal. The classical Brauer criterion covers \(m=0\).
This type-\(A\) result is part of the established literature.

\begin{remark}\label{rem:A-zero}
In the ordinary strand presentation with \(m\ne0\), the loop value \(\delta=0\) is allowed by expressing the loop in terms of the braid parameters. Then \(l\in\{r^{-1},-r\}\). For one strand the algebra is \(\C\). For even \(n\ge2\) and for odd \(n\ge7\) the zero-loop algebra is nonsemisimple. For \(n=3\) the test is \(\ord(r^2)>3\) and \(1+r^4\ne0\), and for \(n=5\) it is \(\ord(r^2)>5\) with \(1+r^6,1+r^8\ne0\). These are the zero-loop clauses of \cite[Theorem~5.9]{RSclass}. They concern the strand presentation with its loop expressed by the skein relation.
\end{remark}

\subsubsection{Normal forms and coefficient algebras}
An admissible set is a set of mutually orthogonal positive root lines
closed under the following rule. If three of its roots \(\beta_1,\beta_2,\beta_3\)
have inner product of absolute value one with a root \(\gamma\), it also
contains the line of \(s_\gamma s_{\beta_1}s_{\beta_2}s_{\beta_3}\gamma\).
Every mutually orthogonal set has a unique smallest admissible set
containing it. The Weyl group acts on lines and hence on admissible sets.
The Brauer and BMW normal bases are indexed by triples
\((B,w,C)\), with \(B,C\) in one orbit \(\mathcal O\) of admissible sets
and \(w\) in its residual Coxeter group \(W_{\mathcal O}\). The latter
is the normalizer quotient in the Brauer normal form. Its Coxeter type
can differ from that of the perpendicular roots. We use the classical
normal form in all types and the published quantum spanning words in type \(D\).
The exceptional quantum bases will follow from the defining relations.
The empty set gives \(H_q(W)\).
For the classical orbits see~\cite[Table~3 and Lemma~1.3]{CFW},
for the BMW representatives see~\cite[Table~3]{CGWD}
and~\cite[Table~3]{CW}, and for cellularity of the coefficient
algebras see~\cite[Theorem~1.1]{Geck}. We construct the exceptional
corner maps in Section~\ref{ade:sec:corners}.

Write \(b_{\mathcal O}=|\mathcal O|\). The full rank is \(\sum_{\mathcal O}b_{\mathcal O}^2|W_{\mathcal O}|\).
For the diagram \(A_{n-1}\), \(t\) denotes the number of
horizontal arcs in one row. There are
\(n!/(2^t t!(n-2t)!)\) frames, with residual group \(S_{n-2t}\).
The resulting rank is \((2n-1)!!\).

For \(D_n\), use the signed-coordinate realization. A root line
\(\epsilon_i\pm\epsilon_j\) is supported on \(\{i,j\}\), and the other
line on that support is its orthogonal mate. An ordinary frame has
one line on each support. A mated frame has both lines on every support.
For \(t\) supports put \(k=n-2t\) and \(b=n!/(2^t t!k!)\). The nonempty
orbits and their coefficient types are
\[
\begin{array}{lcll}
\toprule
\text{orbit} & \text{closed size} & \text{orbit size} & \text{coefficient type}\\
\midrule
\text{mated} & 2t & b & A_{k-1}\ (W_{\mathcal O}=S_k)\\
\text{ordinary},\ k\ge2 & t & 2^t b & A_1D_k\\
\text{ordinary},\ k=1 & t & 2^t b & A_1\\
\text{ordinary},\ k=0\ (\text{two orbits}) & t & 2^{t-1}b\ \text{each} & A_1\\
\bottomrule
\end{array}
\]
Here \(t\ge1\), \(D_2=A_1^2\), \(D_3=A_3\), and \(S_0,S_1\) are
trivial. In particular the ordinary row with \(n=2t+2\) has type
\(A_1^3\), with the three generators indexed by \(0,1,2\)
in~\cite[Notation~5.7]{CGWD}. The two even terminal orbits are
distinguished by the parity of the signs on the matching edges.
The rank is \((2^n+1)(2n-1)!!-(2^{n-1}+1)n!\)~\cite[Theorem~1.1
and Corollary~7.2]{CGWD}.

For the exceptional types there is one orbit of each listed positive
size. Each entry below gives (closed size, orbit size, coefficient type).
\[
\begin{array}{llr}
\toprule
M & (t,b_{\mathcal O},\text{type}) & \dim \BMW(M)\\
\midrule
E_6 &(1,36,A_5),\ (2,270,A_2),\ (4,135,1) & 1\,440\,585\\
E_7 &(1,63,D_6),\ (2,945,A_1A_3),\ (3,315,A_2), &139\,613\,625\\[-2pt]
    &\qquad(4,945,A_1),\ (7,135,1) &\\
E_8 &(1,120,E_7),\ (2,3780,A_5),\ (4,9450,A_2),\ (8,2025,1)
    &53\,328\,069\,225\\
\bottomrule
\end{array}
\]
The size \(t\) is the cardinality of the admissible closure. The number
of simple cups used to generate that stratum can be smaller.
For the orbit sizes see~\cite[pp.~339--340]{CFW}, and for the
ranks and cocliques see~\cite[Theorem~1 and Table~3]{CW}.

A coclique is a set of pairwise nonadjacent nodes. The base
cocliques \(Y\) in the exceptional rows, in the order displayed, are
\[
\begin{array}{ll}
 E_6 & \{6\},\ \{4,6\},\ \{2,3,6\},\\
 E_7 & \{7\},\ \{5,7\},\ \{2,5,7\},\ \{2,3,7\},\ \{2,3,5,7\},\\
 E_8 & \{8\},\ \{6,8\},\ \{2,3,8\},\ \{2,3,5,8\}.
\end{array}
\]
Here \(E_n\) has chain \(1,3,4,\ldots,n\) with \(2\) attached to
\(4\). For an ordinary \(D_n\) orbit take
\(Y=\{n,n-2,\ldots,n-2t+2\}\), interchanging \(1,2\) for the
second terminal orbit when \(n=2t\). For a mated row take
\(Y^*(t)=\{1,2\}\cup\{n-2j:0\le j<t-1\}\).
For any coclique write \(e_Y=\prod_{i\in Y}e_i\) and
\(\hat e_Y=\delta^{-|Y|}e_Y\), an idempotent. We use
\(\hat e_i=e_i/\delta\) for a single node.

\subsubsection{Generic ranks and the mated ideal in type D}\label{ade:sec:mated}
For types \(D,E\) write \(A=\BMW(M)\). For the complex
classification extend scalars to
\[
 S=\CC[r^{\pm1},l^{\pm1},\delta^{\pm1}]
       /\bigl((r^{-1}-r)(1-\delta)-(l-l^{-1})\bigr).
\]
Both \(R_{\mathrm{CGW}}\) and \(S\) are domains. In each case
the defining polynomial is linear in \(\delta\) and primitive,
since the coefficient \(m\) or \(r^{-1}-r\) is relatively prime
to \(l-l^{-1}\). Inverting \(\delta\) preserves integrality.

\smallskip\noindent\textbf{A lower bound independent of the normal words.}
We give a common verification of the generic rank lower bound in types
\(D,E\). It will supply the independence step in the exceptional
construction below. Specializing a dependence and dividing out a common
vanishing factor would require control of torsion.

Fix \(t\in\C\) transcendental over \(\QQ\). Use the regular module of
the classical algebra \(\Br(M;t)\), with the logarithmic connection
\[
 dF=\frac{h}{\pi\mathrm i}\sum_H(s_H-e_H)
                     \frac{d\alpha_H}{\alpha_H}F ,
 \qquad H=\ker\alpha_H .
\]
Here \(e_H\) is the Weyl conjugate of a simple cup, well defined
by~\cite[Lemma~4.2]{CFW}. The connection is equivariant and flat.
Indeed, group the curvature terms by codimension-two intersection.
For \(A_1^2\) the residues commute. For \(A_2\) with simple
reflections \(a,b\) and \(c=aba\), one has
\(e_a c=e_a e_b\) and \(e_a e_c=e_a b\), by the adjacent relations.
Thus \(a-e_a\) commutes with \((b-e_b)+(c-e_c)\), by reversal
and conjugation. The cyclic versions give zero curvature by the
three-term identity for logarithmic differentials of three lines in
a plane, obtained by taking their equations to be \(x,y,x+y\).

Set
\[
 r=e^h,\qquad l=e^{(t-1)h},\qquad m=r^{-1}-r,\qquad
 \delta=1-(l-l^{-1})/m=t+O(h^2).
\]
Let \(G_i\) be the monodromy of a positive simple braid, with
the endpoints identified by the Weyl action. Thus \(G_i(0)=s_i\).
Its square is a meridian winding once about the simple hyperplane
and zero times about the others. Integration to first order gives
\(G_i^2=1+2h(s_i-e_i)+O(h^2)\). Hence
\[
 E_i=1+(G_i-G_i^{-1})/m
     =1+(G_i^2-1)G_i^{-1}/m
     \equiv 1-(s_i-e_i)s_i=e_i\pmod h ,
\]
since \(m=-2h+O(h^3)\). In particular the cups have power-series
entries. By~\cite[Proposition~2.3]{HMarinParabolic},
\(G_i\) is conjugate over \(\CC((h))\) to \(s_i\exp(h(s_i-e_i))\).
This last operator acts by \(l^{-1}\) on \(\operatorname{im}e_i\)
and has possible eigenvalues \(r,-r^{-1}\) on \(\ker e_i\).
The three scalars are distinct. Thus \(E_i\) is \(\delta\) times
the projector onto the \(l^{-1}\)-eigenspace of \(G_i\), giving
the same-node relations.

For two simple nodes, move the base point inside the real
chamber close to the relative interior of their common face.
The two standard half-turns there give the parabolic embedding
of~\cite[Section~2.3]{HMarinParabolic}. By equivariance, flatness
and~\cite[Theorem~2.9]{HMarinParabolic}, the two braids are
simultaneously conjugate over \(\CC((h))\) to the monodromies of
the parabolic connection. Its residues and endpoint actions come
from the classical rank-two algebra. Indeed the only extra
reflection in the adjacent case is \(c=aba\), with \(e_c=a e_b a\).
Parallel transport is computed coefficientwise by iterated products
of residues, so every identity checked in that algebra passes to
its action on \(\Br(M;t)\). Commuting nodes give a product connection.

For adjacent nodes we use
\(\Br(A_2;t)\simeq\CC[S_3]\times\Mat_3(\CC)\).
To see this directly, let \(b_\beta\) be the three basis vectors
indexed by root lines. Reflections permute them, and \(e_\beta\)
sends \(b_\beta\) to \(t b_\beta\) and the other two vectors to
\(b_\beta\). These operators satisfy the classical relations.
The image of the cup ideal contains \(e_\beta\) and
\(e_\beta e_\gamma\) for \(\beta\ne\gamma\). These nine matrices
place each row of \((t-1)I+J\), with \(J\) all ones, in each
of the three positions. They span since
\(\det((t-1)I+J)=(t-1)^2(t+2)\ne0\).
Together with the group quotient this accounts for all fifteen
dimensions by~\cite[Theorem~1.1]{CFW}. On the group quotient the rank-one formula gives
the Hecke quadratic and zero cups.

On the horizontal module denote the braids by \(A_1,A_2\),
their cups by \(E_1,E_2\), and put \(a=l^{-1}\).
For the first simple line take \(u_0=\delta^{-1}E_1 b_{\alpha_1}\).
This is an \(a\)-eigenvector reducing to \(b_{\alpha_1}\).
Then \(u_1=A_2u_0\) and \(u_2=A_1A_2u_0\) complete a basis over
\(\CC[[h]]\), since their reductions are the other two basis vectors
in the order \(b_{\alpha_1+\alpha_2},b_{\alpha_2}\).
The braid gives \(A_2u_2=a u_2\). The \(a\)-eigenspace of \(A_2\)
has dimension one by the rank-one formula, so \(u_2\) spans
\(\operatorname{im} E_2\) over \(\CC((h))\). Write \(E_1u_1=\gamma u_0\) and
\(E_2u_0=\eta u_2\). The classical actions give
\(\gamma,\eta\in 1+h\CC[[h]]\). The same-node
quadratics give
\[
 A_1u_2=ma\gamma u_0+u_1-mu_2,\qquad
 A_2u_1=u_0-mu_1+ma\eta u_2 .
\]
The \(u_0,u_1\) coordinates of
\((A_1A_2A_1-A_2A_1A_2)u_2\) give
\[
 m^2a^2\gamma(\eta-1)=0,\qquad ma(\eta-a\gamma)=0 .
\]
As \(\gamma\) is a unit and \(m\ne0\) in \(\CC((h))\), we obtain
\(\eta=1,\ \gamma=a^{-1}\). Using \(E_1u_2=aE_1u_1\) and \(E_2u_1=aE_2u_0\), we get
first row \((\delta,a^{-1},1)\) for \(E_1\) and last row
\((1,a,\delta)\) for \(E_2\). All other rows vanish.
Thus \(E_iA_jE_i=lE_i\) in both orders.
Together with the quadratics, absorption and braids this suffices
over \(\CC((h))\) by~\cite[Remark~3.2]{CGWD}.

Transports and endpoint identifications act by left multiplication.
Thus \(g_i\mapsto G_i,\ e_i\mapsto E_i\) define a homomorphism
\(A\otimes_{R_{\mathrm{CGW}}}\CC((h))\longrightarrow\Br(M;t)((h))\).
Choose words giving a basis of \(\Br(M;t)\). The same words in
\(G_i,E_i\), applied to the identity, have coordinate matrix
congruent to the identity modulo \(h\) in this basis.
This proves surjectivity onto the full target. The substitution embeds
\(\operatorname{Frac}(S)=\CC(r,l)\) in \(\CC((h))\) because
the exponents \(a+b(t-1)\) of distinct Laurent monomials \(r^a l^b\)
are distinct, and the initial derivatives of finitely many such
exponentials give a Vandermonde matrix. The map also embeds
\(\operatorname{Frac}(R_{\mathrm{CGW}})=\QQ(m,l)\), a subfield.
This gives a generic rank lower bound
\(\sum_{\mathcal O}b_{\mathcal O}^2|W_{\mathcal O}|\) over either domain.
Any spanning family of this size is therefore a basis. Indeed
the kernel of the surjection from a free module has zero generic
rank, so vanishes. In type \(D\) use the spanning words
of~\cite[Corollary~7.2]{CGWD}. In type \(E\) we obtain the
spanning family from the defining relations below.

\smallskip\noindent\textbf{Lifting the blocks.}
The next argument applies once the basis has been established.
We use it first for \(D\), and for \(E\) only after the independent
construction in Section~\ref{ade:sec:corners}.
Let \(D\) be an indeterminate over \(\C\), let \(k=\overline{\CC(D)}\) and put \(\mathcal V=k[[z]]\). Specialize \(r=1+z,\ \delta=D\), and solve
\[
 l-l^{-1}=(r^{-1}-r)(1-D),\qquad l\equiv1\pmod z.
\]
The solution exists by Hensel's lemma since the derivative at \(1\) is \(2\). This substitution embeds the parameter function field in \(k((z))\) because \(r,\delta\) remain algebraically independent, and \(l\) satisfies the irreducible quadratic of the integral parameter surface over \(\CC(r,\delta)\). The residue algebra of \(A_{\mathcal V}=A\otimes\mathcal V\) is split semisimple. Indeed the regular trace determinant of the positive Brauer family is nonzero over \(\CC(D)\) by the classical criterion.

We use the following elementary lifting argument for the algebra \(A_{\mathcal V}\). In a finite free algebra over a complete discrete valuation ring, an idempotent of the residue algebra lifts. Starting with a lift \(x\), apply Newton iteration to \(x^2-x\), using the inverse of \(2x-1\), which commutes with \(x\). Lifting successively in complementary corners lifts a complete orthogonal family of diagonal matrix idempotents. For two such idempotents \(p_i,p_j\), the space \(p_i A_{\mathcal V}p_j\) is a free direct summand with residue \(p_i(k\otimes_{\mathcal V} A_{\mathcal V})p_j\). Its rank is one within a residue matrix block and zero across blocks. Within each block choose lifts \(x_i\in p_iA_{\mathcal V}p_1\), \(y_i\in p_1A_{\mathcal V}p_i\) of the usual matrix units. Rescale \(y_i\) by a unit to make \(y_i x_i=p_1\). Then \(x_i y_i=p_i\), since it is an idempotent unit multiple of \(p_i\) in the free rank-one corner. The elements \(x_i y_j\) lift a full system of matrix units and span by Nakayama's lemma. This gives a product of full matrix algebras over \(\mathcal V\).

In a matrix block over \(\mathcal V\), a nonzero idempotent
has nonzero reduction. Otherwise it lies in every power of the
maximal ideal. It therefore has a unit entry and generates the
whole block by multiplication with matrix units. Thus for any ideal
\(J\) generated by a list of idempotents the generic blocks in
\(J\) are exactly the lifts of the blocks generated by their residues.
In particular its generic dimension equals that of the ideal generated
on the Brauer line at the indeterminate \(D\). This argument concerns
images in the algebra and presupposes no specialization of an ideal basis.

We will use this dimension comparison as follows. Suppose a subset of
a free basis of \(A\) lies in \(J\) and has cardinality equal to the
generic dimension of \(J\). Its span \(U\) is then all of \(J\).
Indeed \(J/U\) has rank zero and embeds in the free module \(A/U\).
Thus \(J\) is a direct summand as a module, and its basis and the
complementary quotient basis specialize at every point. The same
argument applies after removing any such ideal, since over
\(\mathcal V\) the quotient retains the remaining matrix blocks.

\smallskip\noindent\textbf{The mated ideal.}
In type \(D_n\) take fork nodes \(1,2\) and put \(I=Ae_1e_2A\).
On the Brauer line the ideal is exactly the span of the mated rows.
Indeed the admissible-set action preserves the presence of a mated
pair, and the base coclique \(Y^*(t)\) of each such row contains
both fork nodes. This is also the classical ideal
of~\cite[Proposition~6.4]{CGWD}. In the quantum normal basis choose
the left transport for each nonempty row in the form \(a'e_Y\)
up to a power of \(\delta\), as allowed by
\cite[Notations~6.10, 7.1 and Corollary~7.2]{CGWD}.
Thus the mated basis words belong to \(I\). The preceding comparison
applied to \(\hat e_1\hat e_2\) shows that they form a basis of \(I\).

Let \(Q=\BMW(A_{n-1})\) on the chain \(2,\ldots,n\). There is a surjection
\[
 \pi\colon A\longrightarrow Q,\qquad (g_1,e_1)\longmapsto(g_2,e_2),
\]
fixing the chain generators. Both fork edges map to the edge \(2,3\),
and the commutation relations of \(1,2\) become same-node identities.
Since \(\pi(e_1e_2)=\delta e_2\), we have \(\pi(I)=Qe_2Q\).
The rank of \(I\) is \(\sum_{1\le t\le n/2}b_t^2(n-2t)!\), where
\(b_t=n!/(2^t t!(n-2t)!)\). The tangle basis
of \(Qe_2Q\) has the same count, by choosing the two \(t\)-arc
matchings and a permutation of the through strands.
A surjection of finite free modules of equal rank is an isomorphism.
Both ideals have bases contained in the respective full bases, so
the isomorphism specializes everywhere. This proves the quantum
ideal identification stated in~\cite[p.~51]{CGWD} directly from
the presentation and the normal bases. For the diagram and tangle
models see~\cite[Theorem~1.1]{CGWt}.

If \(Q\) is semisimple then \(I\) has an identity and
\(A=I\times A/I\). Conversely a nonsemisimple \(I\) precludes
semisimplicity of \(A\). On \(P_{D_n}(r^2)\ne0\) the parabolic
Hecke test for \(A_{n-1}\) holds, so the strand criterion bounds
failure from \(I\) by signed monomial curves.

\subsubsection{Specialization of the orbit ideals}\label{ade:sec:layer}
Set \(B=A/I\) in type \(D_n\) and \(B=A\) in exceptional type.
Let \(B_{\ge t}\) be generated by the products \(e_Y\) for the
listed rows of closed size at least \(t\), using only ordinary
rows in type \(D\) and including \(e_\varnothing=1\) at \(t=0\).
Write \(B_{>t}=B_{\ge t+1}\). These are the images of the ideals
of~\cite[Definition~8.3]{CGWD} and~\cite[Definition~8]{CW},
with the next nonempty row used at a gap.

Classically these ideals have bases consisting of precisely the
indicated rows. Indeed in the admissible-set action a simple
reflection preserves the orbit. A cup fixes the boundary, moves it
by a Weyl element, or enlarges it by admissible closure.
Reversal gives the same assertion at the other boundary, and
every classical normal word of a row lies in the ideal of its
base cup product. For \(D\) the generic rank of \(B_{\ge t}\) is
therefore the sum of \(b_{\mathcal O}^2|W_{\mathcal O}|\) over
these rows by the idempotent comparison in Section~\ref{ade:sec:mated}.

In type \(D\) the chosen quantum normal words contain \(e_Y\), so
the comparison proves that these rows form an ideal basis.
When \(n=2t\), apply the same argument separately to the ideal
generated by each terminal \(\hat e_Y\) in \(B\). Classically a
change of orbit would require an increase of size, which gives a
mated set and hence zero in \(B\). Each terminal ideal therefore has
exactly its own row as basis. The two bases are disjoint subsets
of a single basis, so the ideals have zero intersection and zero
products in both orders, also after every specialization.

\smallskip\noindent\textbf{Exceptional cup products.}
We shall prove the corresponding assertion for the exceptional ideals
while constructing their corners. We record one elementary move.
In each \(E_n\), any distant pair can be moved to \(\{n-2,n\}\)
by sliding one endpoint at a time, always keeping the endpoints
distant. If one endpoint is \(2\), first move the other from
\(3\) to \(1\) or from \(5\) to \(6\) when necessary. Move \(2\)
to \(4\). On the chain move the rightmost endpoint to \(n\),
then the other to \(n-2\).
For a move from \(\{i,k\}\) to \(\{j,k\}\) with \(i\sim j\),
\(e_i(e_j e_k)e_i=e_i e_k\) and the reverse identity give
equality of the two quantum ideals. The same argument works with
further cups held fixed whenever all the intermediate sets are cocliques.

\subsubsection{Semisimplicity of a unital layer}\label{ade:sec:corners}

Fix an orbit \(\mathcal O\) of closed sets of size \(t\), and work in \(\bar B=B/B_{>t}\). Denote the orbit ideal of its layer by \(L_{\mathcal O}\). For the empty orbit the layer is the top Hecke quotient. Otherwise let \(Y\) be the base coclique, \(B_0\) its admissible closure, and
\[
 f=\delta^{-|Y|}\prod_{i\in Y} e_i\in L_{\mathcal O}.
\]
The orbit ideal is \(\bar B f\bar B\), by the ideal generators
just described. Put \(C_f=f\bar Bf\). Write \(H_{\mathcal O}\)
for the Hecke algebra of \(W_{\mathcal O}\) with quadratic
\(x^2=1-mx\), over the base ring in use. Its standard words form
a basis already over \(\ZZ[m]\). The braid and length rules give
spanning, and the injection \(\ZZ[m]\hookrightarrow\QQ(r)\),
\(m\mapsto r^{-1}-r\), gives independence by rescaling to
the usual Hecke basis. Base change preserves this basis.

\smallskip\noindent\textbf{The corner rank in type \(D\).}
Here we have the quotient basis. The image \(C_f\) of the
idempotent \(x\mapsto fxf\) on a finite free module is
projective of constant rank. Compute its rank on the Brauer line
\(r=l=1\). Each surviving product with \(f\) on the left has
left boundary containing \(Y\), hence \(B_0\), by the admissible-set
action. Its size is \(t\), so this boundary is \(B_0\). Conversely
\(f\) fixes every word with that boundary. The same holds on the
right. The classical normal form therefore gives
\[
                 \rk C_f=|W_{\mathcal O}|
\]
and identifies the classical corner with the group algebra of the
residual group~\cite[Propositions~4.7 and~4.9, Corollary~5.5]{CFW}.
In this identification \(f\) equals the product of the normalized
cups for all lines of \(B_0\), by~\cite[Lemma~4.4]{CFW}.
The setwise stabilizer acts by \(w\mapsto wf\) and maps onto the
residual group. These assertions transport from a highest
representative to \(B_0\) by Weyl conjugation.

We need this corner only where \(P_M(r^2)\ne0\).
It suffices to give a unital map
\[
                   H_{\mathcal O}\longrightarrow C_f
\]
which is an isomorphism at the generic point of the positive Brauer
line. Indeed this implies an isomorphism over the parameter function
field, by equality of ranks. The map thus preserves regular trace
pairings over that field and hence over the base, since traces on
finite projective modules commute with base change. At a complex
point with \(P_M(r^2)\ne0\), the source is semisimple. Each
coefficient degree divides some degree of \(M\), as seen from the
tables. In particular, for \(D_k\) in an ordinary
\(D_n\) layer we have \(k\le n-2\) and the degree \(k\)
divides the ambient degree \(2k\).
If a specialized element maps to zero, the preserved trace
pairing evaluates to zero with every element of the source.
Nondegeneracy on the source gives injectivity. Thus the specialized
map is bijective by equality of dimensions.

In type \(D\) use the coefficient generators
of~\cite[Propositions~5.8 and~8.4]{CGWD}. In the two even
terminal corners one can take \(g_1 f\) for \(2\in Y\) and
\(g_2 f\) for \(1\in Y\). Their quadratic relations follow from
\(e_1e_2=0\) in \(B\), and the corresponding classical reflections
generate the residual \(A_1\) by~\cite[Table~3]{CGWD}.

\smallskip\noindent\textbf{Exceptional corners.}
Throughout the exceptional construction we use \(R_{\mathrm{CGW}}\)
and take \(\bar B\) over this ring. One row of
\cite[Table~3, p.~687]{CW} requires particular care.
For \(Y=\{5,7\}\) in \(E_7\) the coefficient type is \(A_1A_3\),
but the generator column lists only \(e_5e_4e_3r_2e_4\) and \(r_1\)
before multiplication by \(\hat e_Y\).
Our four images, with the last three in chain order, are
\begin{equation}\label{ade:e7-four}
 \underbrace{g_2 f}_{A_1},\qquad
 \underbrace{g_3 f,\quad g_1 f,\quad e_5 e_4 e_3 g_2 e_4 f}_{A_3}.
\end{equation}

For the singleton and pair in \(E_n\) put \(j=n\) and \(j=n-2\),
respectively. Thus \(Y=\{j,n\}\), with repetitions dropped.
Take \(g_i f\) for \(i\in I_j\), where \(I_4=\{1\}\) and
\(I_j=\{1,\ldots,j-2\}\) for \(j\ge5\). Adjoin \(x_j f\), where
\[
 U_4=g_2g_4,\qquad U_{k+1}=(g_k g_{k+1})U_k,\qquad
 x_k=U_k(g_3\hat e_2)U_k^{-1}.
\]
For \(a\sim b\), \((g_ag_b)e_a=e_b e_a\) and
\(e_a e_b(g_ag_b)=e_a e_b e_a=e_a\). Consequently
\((g_ag_b)e_a(g_ag_b)^{-1}=e_b\), by inserting \(e_a^2/\delta\)
for \(e_a\). Thus \(U_k\hat e_2 U_k^{-1}=\hat e_k\). Moreover
\[
 e_4e_2g_3e_4=e_4g_2g_4g_3e_4=e_4g_2e_3e_4.
\]
It follows that \(x_4=\delta^{-1}e_4e_2g_3e_4
=\delta^{-1}e_4e_3g_2e_4\) and
\(x_{k+1}=e_{k+1}x_ke_{k+1}\), using
\(x_k=\hat e_k x_k\hat e_k\). In the pair case \(U_j\)
commutes with \(\hat e_n\). For \(j=5,\ n=7\), the rightmost \(e_5\)
in the expansion of \(x_5\) absorbs into \(f\), cancelling
\(\delta^{-1}\) and giving exactly~\eqref{ade:e7-four}.

For the quadratics of \(g_i f\) the error term is \(ml^{-1}e_i f\).
For the extra node, put \(p=U_j^{-1}fU_j\), which is \(\hat e_2\)
for a singleton and \(\hat e_2\hat e_n\) for a pair. Then
\[
 U_j^{-1}(x_j f)U_j=g_3p,\qquad
 (g_3p)^2+m g_3p-p=ml^{-1}e_3p.
\]
These errors vanish in \(\bar B\). For a singleton all distant pairs generate the same
ideal by the slides of Section~\ref{ade:sec:layer}. For a pair,
\(\{2,3,n\}\) is a deeper row. For a triple \(\{i,j,n\}\)
with \(i\ne2\), move \(i\) to \(1\) along the chain,
then \(j\) to \(4\), then \(4\) to \(2\) and \(1\) to \(3\).
For \(i=2,\ j=6\) first move \(2\) through \(4,3\) to \(1\)
and continue as above.
The remaining triple \(\{2,5,7\}\) is itself a deeper row.
This proves all the required quadratics.

The generators \(g_i f\) satisfy the indicated braids by commutation
with \(f\). Conjugation by \(U_j^{-1}\) sends \(g_1 f\) to \(g_1p\).
As \(p\) commutes with \(g_1,g_3\), the new node braids with node \(1\).
For commutation use the braid identity on a chain \(a,b,c\),
\[
 V=(g_b g_c)(g_a g_b),\qquad Vg_c=g_aV .
\]
Indeed, commute \(g_a,g_c\), then braid \(g_cg_bg_c\)
and \(g_bg_ag_b\). At \(j=5\) take \((a,b,c)=(2,4,5)\).
Here \(V=U_5\) and \(g_5\) commutes with \(g_3\hat e_2\).
Thus \(g_2\) commutes with \(x_5\). Interchanging \(2,3\) in
the subdiagram on \(2,3,4,5\) fixes \(x_4\) by the identity at
node \(4\), hence fixes \(x_5\) and gives commutation with \(g_3\).
For \(j\ge6\), conjugation by \(g_{j-1}g_j\) preserves all the
commutations for \(2\le i\le j-3\). For the last one take
\((a,b,c)=(j-2,j-1,j)\). We have
\(x_j=Vx_{j-2}V^{-1}\), and \(g_j\) commutes with \(x_{j-2}\).
This proves commutation with \(g_{j-2}\). The diagrams so obtained
are \(A_5,D_6,E_7\) for the singletons and \(A_2,A_1A_3,A_5\)
for the pairs.

\smallskip\noindent\textbf{Higher exceptional layers.}
Apart from trivial coefficient groups there are three cases.
For the triple \(\{2,5,7\}\) in \(E_7\) take \(g_1 f,g_3 f\).
For the four-line closures of \(\{2,3,n\}\) take \(g_5 f\) in
\(E_7\) and \(g_5 f,g_6 f\) in \(E_8\). The braids are immediate.
For the quadratics, adding the corresponding cup gives the last
row, using the slide \(1\to3\) or \(6\to5\) when needed.

These checks give a unital map
\(\varphi:H_{\mathcal O}\to C_f\) for each nonempty orbit,
with the scalar map in the trivial cases. Write \(K\) for its
image. Word reversal fixes the generators, including \(x_jf\)
by the cup formulas above, so \(K^*=K\). At this stage we
assume neither injectivity nor surjectivity onto \(C_f\).

\smallskip\noindent\textbf{Spanning a column.}
For \(M_f=\bar Bf\) use the right \(K\)-module filtration
\[
 F_dM_f=\sum_{\operatorname{ht}(w)\le d}wfK,\qquad
 F_{-1}M_f=0,
\]
where \(\operatorname{ht}\) counts braid letters in a positive word.
The inverse formula makes these words sufficient. On the associated
graded module the left operators \(g_i,e_i\) have degrees \(1,0\),
respectively. Right coefficients have degree zero. We prove that
\(b_{\mathcal O}\) words \(w_a f\), with \(w_1=1\), suffice to
generate \(M_f\) over \(K\).

Here are the full rules for the finite verification in~\cite{Code}.
For a word \(w\), its symbol means the class in degree
\(\operatorname{ht}(w)\), which may be zero if its value has
smaller filtration degree. We identify symbols in one degree
up to multiplication by an integral power of the unit \(\delta\),
writing \(\doteq\) for this equivalence. A single absorbing
symbol represents zero in any degree.
Write juxtaposition for left action. The following are leading
relations, valid on every suffix. Distant letters commute, and
\[
 g_i^2=g_ie_i=e_ig_i=0,\qquad e_i^2\doteq e_i,\qquad
 e_Z=0\quad\text{for each listed deeper coclique }Z.
\]
For each ordered edge \(i\sim j\) use
\begin{align*}
 g_i g_j g_i&=g_j g_i g_j,& g_i e_j g_i&=g_j e_i g_j,\\
 g_i g_j e_i&= e_i g_j g_i=e_i g_j e_i=0,&
 e_i e_j e_i&=e_i,\\
 g_i e_j e_i&=g_j e_i,& e_i e_j g_i&=e_i g_j .
\end{align*}
Each zero here discards terms of strictly lower degree or a deeper
ideal. There are also relations at the initial vector \(o=[f]\) alone.
For \(i\in Y\) impose \(e_i o\doteq o,\ g_i o=0\).
For \(i\notin Y\) distant from every member of \(Y\), impose
\(g_i o=0\). In the singleton and pair cases also impose
\[
 e_j\cdots e_4 e_3 g_2 e_4\cdots e_j\,o=0.
\]
Indeed the distant indices are exactly those used for the
generators \(g_i f\) above, and the displayed word applied to
\(f\) equals \(\delta x_j f\). These elements belong to \(fK\),
so their degree-one symbols vanish.

Start with \(o\) and zero. Store a transition for each letter at
each state, initially undefined except at zero. Read words from
right to left, creating a fresh state for a missing transition.
Impose the initial relations at \(o\). Scan surviving states in
order of creation. To impose a universal relation identify the
two endpoints read at the current state. If two states are
identified, keep the older representative and copy any missing
transitions. Identify the targets of common transitions by
left multiplication of the equality just proved. The invariant
is that each live state has a representative word and each
stored transition gives the symbol of one left letter applied to
that word, up to a power of \(\delta\). This follows by induction
on creation and identification, since a copied transition
uses the equality of its two source words. Once the transitions
are total, induction on word length proves that the representatives
span. The verification in~\cite{Code} contains the construction
of the table from these relations.

The complete tables give the following class counts, excluding
zero, and maximum degrees, in the order of the cocliques above.
\[
\begin{array}{c|ccc}
 & E_6&E_7&E_8\\ \hline
 \text{classes}&36,270,135&63,945,315,945,135&120,3780,9450,2025\\
 \text{degrees}&10,11,7&16,20,12,13,7&28,38,25,14
\end{array}
\]
Take the word of the retained representative for each nonzero
class, using the empty word at \(o\). For a word of degree \(d\),
a transition ending in zero gives an element of \(F_{d-1}M_f\).
Any other transition word of degree \(d\) is equal to its
representative modulo \(F_{d-1}M_f\), up to a unit.
Thus descending on \(d\) gives a spanning family over \(K\),
with \(F_dM_f\) generated by the representatives of degree at
most \(d\).

\smallskip\noindent\textbf{Independence and the integral corner.}
By reversal the orbit ideal in \(\bar B\) is spanned by
\[
            w_a\,\varphi(T_z)\,w_b^* ,
 \qquad 1\le a,b\le b_{\mathcal O},\quad z\in W_{\mathcal O},
\]
where \(T_z\) denotes a standard Hecke basis element. Indeed
\(\bar Bf\bar B=(\bar Bf)(f\bar B)\) and \(K^*=K\).
For the empty row we have the Hecke quotient since any two simple
cups generate the same ideal along a connected diagram. Lift each
list to its defining ideal in \(B\). Starting at the deepest ideal,
spanning modulo the next deeper ideal proves spanning at each step.
The resulting list of \(\sum b_{\mathcal O}^2|W_{\mathcal O}|\)
elements is a basis by Section~\ref{ade:sec:mated}.
In particular the lists for the ideals are sublists of a single
basis, so every quotient \(\bar B\) has the corresponding quotient
basis. The field calculation supplied only the lower bound.
All spanning steps took place over \(R_{\mathrm{CGW}}\).

In this basis of \(\bar B\), the entries with \(b=1\) form a
basis of \(\bar Bf\). They belong to the column and span it by
construction, since \(w_1=1\). By reversal the entries with \(a=1\)
form a basis of \(f\bar B\), as \(\varphi(T_z)^*=\varphi(T_{z^{-1}})\).
These are coordinate submodules for the \emph{same} basis. Hence
\[
 f\bar Bf=\bar Bf\cap f\bar B
          =\bigoplus_{z\in W_{\mathcal O}}
             R_{\mathrm{CGW}}\,\varphi(T_z)=K .
\]
The first equality holds because \(xf=x=fx\) implies \(fxf=x\).
The second retains exactly \(a=b=1\). This proves the algebra
isomorphism \(H_{\mathcal O}\simeq f\bar Bf\) over
\(R_{\mathrm{CGW}}\). The argument with the same basis works
after any change of scalars, since the ideals, the row and the
column are spanned by the same sublists after tensoring.
In particular \(\bar Bf\) is free as a right \(K\)-module on
the \(w_a f\), with the bounded-degree sublists giving bases of
its filtration pieces. The four elements in~\eqref{ade:e7-four}
generate a corner of rank \(48\). Each exceptional coefficient
degree divides an ambient degree, so the complex corners are
semisimple whenever \(P_M(r^2)\ne0\).

\smallskip\noindent\textbf{From corners to layers.}
Finally, if \(L_{\mathcal O}\) has an identity \(c\), then \(f\)
is full in this ideal. Indeed \(L_{\mathcal O}=\bar Bf\bar B\)
and multiplication by \(c\) on both sides gives
\(c=\sum_i a_i f b_i\) with \(a_i,b_i\in L_{\mathcal O}\).
When \(C_f\) is semisimple, \(f(\rad L_{\mathcal O})f=0\)
because it is a nilpotent ideal of \(C_f\). Inserting the sum on
both sides of \(x=cxc\) gives \(x=0\) for \(x\in\rad L_{\mathcal O}\).
The next step constructs the required identities away from collisions.

\subsection{Bounding the singular divisor by full-twist collisions}
\label{ade:sec:twists}
Keep \(B=A/I\) in type \(D_n\) and \(B=A\) in exceptional type. Put \(N=|\Phi^+|\) and write \(Z\) for the square of the positive lift of the longest Weyl group element. Its braid length is \(2N\). It is central in the braid group~\cite[Satz~7.2]{BS}. It commutes with the cups over the generic field because there the cups are polynomials in the braids. Freeness extends the commutation identities to the parameter ring.

\begin{lemma}\label{ade:lem:twist}
There is an integer \(L>0\) such that on each absolutely simple module of generic \(B\) belonging to a size-\(t\) layer, the element \(Z^L\) acts by \(l^{-2Lt}r^a\) for an integer \(a\) depending on the module.
\end{lemma}
\begin{proof}
Use the lifted blocks of Section~\ref{ade:sec:mated}, retaining
in type \(D\) only those outside the mated ideal. By
Sections~\ref{ade:sec:layer} and~\ref{ade:sec:corners} a block
and its reduction belong to the same layer.
On a free matrix column \(e_i/\delta\) has the same rank before
and after reduction, since its image is a direct summand.

We compute this rank on the residue layer. The classical normal
form decomposes the orbit ideal into the direct sum of its
fixed-left-boundary spaces, one for each \(X\in\mathcal O\).
These are right ideals, since in a product the left boundary is
preserved for every nonzero product in the layer. Equivalently
the space for \(X\) is the image of left multiplication by
\(D^{-t}\prod_{\beta\in X} e_\beta\), by the same boundary argument
as for \(f\). Here Weyl conjugates of a simple cup define the \(e_\beta\).
Multiplying this direct sum on the right by a primitive idempotent
of the block gives the corresponding decomposition of a simple
column. Its summands have equal dimensions since left multiplication
by the Weyl group permutes the boundary spaces transitively and
commutes with right multiplication. By the admissible-set action,
the image of \(e_i/D\) is precisely the sum of the summands with
\(\alpha_i\in X\). It fixes each such summand and every surviving
image has this boundary condition~\cite[Definition~3, (2)]{CW}. Of the
\(b_{\mathcal O}\) sets, exactly \(b_{\mathcal O}t/N\) contain the
given line, by double counting and transitivity on root lines.
On a simple of dimension \(b\) we therefore have
\(\rk(e_i/\delta)=u=tb/N\), also for the top layer \(t=0\).

Generically \(g_i\) acts by \(l^{-1}\) on the image of \(e_i\), and its two possible eigenvalues on the complementary kernel are \(r,-r^{-1}\). Write \(p,s\) for their multiplicities there. Each \(g_i\) preserves both summands since it commutes with \(e_i\). The \(g_i\) are conjugate by the three-braids and connectedness, and \(Z\) has even braid length \(2N\). If \(Z\) acts by \(\lambda_Z\), taking determinants gives
\[
 \lambda_Z^b=l^{-2Nu}r^{2N(p-s)}.
\]
Taking \(L\) divisible by all generic simple dimensions gives the asserted monomial with \(a=2N(p-s)L/b\). All the absolutely simple blocks appear after the exhibited splitting extension.
\end{proof}

\begin{proposition}\label{ade:prop:collision}
On \(P_M(r^2)\ne0,\ m\ne0\), the nonsemisimple locus is contained in a finite union of torus curves \(l^A=\xi r^B\), \(A>0\), \(B\in\ZZ\), and \(\xi\) a root of unity.
\end{proposition}
\begin{proof}
For each \(t\) let \(F_t\) be the monic polynomial whose roots are the monomials at size \(t\) from Lemma~\ref{ade:lem:twist}. Then \(F_t(Z^L)\) annihilates its free size-\(t\) quotient, since it does so over a splitting extension of the function field. The product of the \(F_t\)'s annihilates \(B\) by the descending filtration. At a specialization where no two distinct sizes share a root, the \(F_t\)'s specialize to pairwise coprime polynomials. The Chinese remainder theorem gives orthogonal central idempotents \(c_t\) in the specialized algebra. On \(B_{\ge s}/B_{>s}\) the action of \(c_t\) is \(1\) for \(s=t\) and \(0\) otherwise. The induced filtration on \(c_t B\) has quotients \(c_t(B_{\ge s}/B_{>s})\), because multiplication by a central idempotent is an exact projection. It has one surviving quotient. More explicitly,
\(c_tB=c_t B_{\ge t}\) and \(c_tB_{>t}=0\).
Hence the quotient map identifies \(c_tB\) multiplicatively with
\(B_{\ge t}/B_{>t}\). Its identity is the image of \(c_t\).
For the two terminal orbits in even type \(D\), its components
are separate identities since the cross-products vanish. The
corner argument in Section~\ref{ade:sec:corners} now proves
semisimplicity on \(P_M(r^2)\ne0\), even if two eigenvalues
\emph{within} a layer coincide.

It follows that singularity in \(B\) requires an equality of monomials from different sizes, of the form \(l^{2L(t-t')}=r^{a-a'}\). Factoring these Laurent binomials gives finitely many irreducible torus curves of the asserted form. The extra curves needed to bound the failure of the mated factor of \(A\) in type \(D\) come from the strand criterion by Section~\ref{ade:sec:mated}.
\end{proof}

\subsection{Identifying the singular divisor}\label{ade:sec:geometry}

\subsubsection{A semisimple large-loop limit}

\begin{proposition}\label{ade:prop:boundary}
Let \(\OO=\CC[[z]]\), \(K=\CC((z))\), \(0\ne u\in z\OO\) and
\(l\in\OO^\times\) with \(l(0)\ne\pm1\). Put
\(\delta=u^{-1}\) and \(m=u(l-l^{-1})/(u-1)\). The BMW algebra
over \(K\) at these parameters is semisimple.
\end{proposition}
\begin{proof}
Use the actual \(\OO\)-subalgebra generated by \(g_i,p_i=ue_i\) inside
the specialized finite-dimensional \(K\)-algebra. The same-node
reductions are
\[
 p_i^2=p_i,\qquad g_ip_i=p_ig_i=l^{-1}p_i,\qquad
 g_i^2=1-mg_i+(m/u)l^{-1}p_i .
\]
Here \(m/u=(l-l^{-1})/(u-1)\) belongs to \(\OO\).
Distant letters commute. For \(i\sim j\) the eight tagged patterns
for the three-letter braid are governed by
\begin{align*}
 g_ig_jg_i&=g_jg_ig_j, &
 p_i g_jg_i&=g_jg_i p_j, &
 g_ig_j p_i&=p_j g_ig_j,\\
 g_i p_j g_i&=g_jp_i g_j
   -m(p_jg_i-p_i g_j+g_i p_j-g_jp_i)-m^2(p_j-p_i),\\
 p_i p_jg_i&=u p_i g_j+mu p_i-mp_i p_j,\\
 g_i p_j p_i&=u g_j p_i+mu p_i-mp_j p_i,\\
 p_i g_j p_i &= l u p_i, &
 p_i p_j p_i &= u^2p_i .
\end{align*}
The first four transport the braid, with any extra terms shorter.
The remaining four shorten the word directly. All coefficients
belong to \(\OO\). Erasing the distinction between
\(g_i,p_i\), any word longer than \(N\) is nonreduced in \(W\).
The Coxeter reduction brings equal nodes together by braid moves.
Inducting on word length shows that words of length at most \(N\)
span the order over \(\OO\). This is the normalized word-length
argument of \cite[Proposition~2.9]{CGW}. The order is torsion-free
because it lies in the \(K\)-algebra. It is finite free over the
DVR and has the entire BMW algebra as its generic fiber.

In its special fiber denote the generators by \(G_i,P_i\), put
\(\lambda=l(0)^{-1}\), and set \(S_i=G_i+(1-\lambda)P_i\).
Since \(G_i^2=1+(\lambda^2-1)P_i\) and \(G_iP_i=\lambda P_i\),
we have \(S_i^2=1\) and \(S_iP_i=P_iS_i=P_i\).
For adjacent nodes \(P_iP_j=0\) follows by reducing
\(p_i p_j=u g_jg_i p_j\), and \(P_iG_jP_i=0\).
In \((G_i+cP_i)(G_j+cP_j)(G_i+cP_i)\), \(c=1-\lambda\),
all terms involving two or more \(P\)'s vanish. The single-\(P\)
terms match those with \(i,j\) reversed by the reduced mixed
identities. Thus the \(S_i\) satisfy the Weyl group relations. Also
\(S_iP_jS_i=G_iP_jG_i=G_jP_iG_j=S_jP_iS_j\)
for adjacent nodes, and
\([S_i,P_j]=[P_i,P_j]=0\) for distinct nonadjacent nodes.

Fix a reflecting hyperplane \(H\) of the real Weyl group. To the facet in \(H=wH_i\) incident with chamber \(wC\), attach \(S_wP_iS_w^{-1}\). Crossing that facet replaces \(w\) by \(ws_i\) and preserves the projector. Two consecutive facets in \(H\) meet at a ridge of the full chamber arrangement. At a generic point of the ridge the local system is \(A_1^2\) or \(A_2\). Starting at \(wC\), in the first case take chamber \(ws_jC\) with wall label \(i\). In the second take \(ws_js_iC\) with wall label \(j\). The identities \([S_j,P_i]=0\) and \(S_jS_iP_jS_iS_j=P_i\) in the respective cases identify the projectors. Facet adjacency in \(H\) is connected by a path crossing one wall at a time. This defines a \(W\)-equivariant projector \(P_H\) for every reflecting hyperplane.

For a pair of distinct hyperplanes, take a generic point of their intersection. In either local rank-two system any two distinct reflecting lines bound a sector, with a suitable choice of rays. The two hyperplanes are therefore walls of a common chamber. Transporting the simple-node relations from this chamber shows all \(P_H\) commute, with zero product for a nonorthogonal pair.

The commuting idempotents generate a quotient \(C\) of
\(\CC^{2^N}\). The special fiber is a quotient of \(C\rtimes W\).
Grouping the primitive idempotents of \(C\) into \(W\)-orbits makes
this crossed product a sum of matrix algebras over finite stabilizer
group algebras. It is semisimple over \(\CC\), as is its quotient.
The regular-trace determinant of the finite free order is therefore
a unit in \(\OO\). Its generic algebra is semisimple by the trace test.
\end{proof}

\subsubsection{Determination by Brauer specializations}\label{ade:sec:branches}
Let \(X\) be the surface with coordinates \(r,l,\delta\) and all three coordinates invertible, defined by \(m(1-\delta)=l-l^{-1}\) with \(m=r^{-1}-r\). For the moment also invert \(P_M(r^2)\). This surface is integral by Section~\ref{ade:sec:mated}. It is smooth. Away from \(m=0\) the derivative with respect to \(\delta\) is a unit, while at \(m=0\) we have \(l=\pm1\) and the \(l\)-derivative is nonzero.

The trace determinant in a free normal basis of the \emph{full} algebra cuts out its nonsemisimple locus. This determinant is a nonzero regular function. For example, it is nonzero at any semisimple positive Brauer fiber. If its zero set is nonempty, every irreducible component has codimension one by the principal ideal theorem. The four lines \(r=\pm1,\ l=\pm1\) are generically semisimple by the Brauer criterion and the sign isomorphism. None is a component, so each component meets the open subset \(m\ne0\) densely.

Projection to \(r,l\) is an isomorphism on \(m\ne0\) onto the torus open set on which
\[
 m,\quad P_M(r^2),\quad 1-\frac{l-l^{-1}}{m}
\]
are nonzero. By Proposition~\ref{ade:prop:collision}, every bad component on this open set is contained in an irreducible torus binomial curve \(l^a=\xi r^b\) with \(a>0\) and \(\gcd(a,b)=1\). After restriction to this open torus the component equals the
intersection with the binomial curve, since both are closed
irreducible curves of dimension one there. In particular formal arcs whose generic points lie in the retained part of that binomial satisfy the trace equation.

Consider each of the \(a\) distinct roots \(l_0\) of \(l_0^a=\xi\). At \(r=1+z\) take \(l=l_0(1+z)^{b/a}\). Its generic point lies in the retained open set whenever \(\delta=1-(l-l^{-1})/m\) is nonzero there. The Hecke polynomial has a nonzero constant term on the arc, since \(P_M(1)=|W(M)|\). If \(l_0\ne\pm1\), the determined \(\delta\) has a pole and \(u=\delta^{-1}\) has positive valuation. Proposition~\ref{ade:prop:boundary} gives a semisimple generic fiber, ruling out this component. This argument tests every choice of \(l_0\) on the same irreducible curve. Therefore all roots lie in \(\{1,-1\}\). Either \(a=1,\ \xi=\pm1\), or \(a=2,\ \xi=1\). In the quadratic case \(b\) is odd. The arc with \(l_0=1\) extends to \(X\) at
\[
 \delta(0)=1+b/2,
\]
a nonzero noninteger. Closedness would make this Brauer point nonsemisimple, contrary to its known semisimplicity. This excludes all quadratic components.

For \(a=1\) write \(l=\sigma r^j\), \(\sigma=\pm1\). The loop parameter on the graph is \(1+\sigma[j]_r\), which specializes to \(1+\sigma j\) at \(r=1\). If this value is zero, \(j=-\sigma\) and \(\delta\) is identically zero, so the curve has empty intersection with the domain. Otherwise the graph extends to \(X\) at \((r,l,\delta)=(1,\sigma,1+\sigma j)\), and a bad component must meet the corresponding line at a bad Brauer label. Conversely each bad Brauer point \((1,\sigma,d)\), for \(d\in S_M\), is in some component by the trace test. For each allowed signed monomial its closure is the graph of the two Laurent polynomial equations just obtained, so the unique allowable component through that point has sign \(\sigma\) and exponent \(j=\sigma(d-1)\). Thus the bad components over the Hecke-good open set are exactly the graphs with
\[
 (l,\delta)=(r^{d-1},1+[d-1]_r)
 \quad\text{or}\quad
 (l,\delta)=(-r^{1-d},1+[d-1]_r),\qquad d\in S_M .
\]
This is a set-theoretic classification of all fibers. It includes intersections and implies semisimplicity at collisions outside these graphs. The lines at \(m=0\) are covered by the classical sign argument. At the excluded values \(P_M(r^2)=0\) the nonsemisimple Hecke quotient forces the whole algebra to be nonsemisimple. This completes the proof of Theorem~\ref{ade:thm:main}.

\subsubsection{Comparison with the earlier quantum results}
Levaillant's type-\(D_n\) conjecture at the end of the introduction of \cite{LevaillantD} gives a list of possible exceptions away from roots of unity. In rank four take \(r=2\), \(l=\delta=1\) and \(m=-3/2\). The three signed pairs in the conjecture for \(n=4\) have positive-sheet exponents \(3,-9,-1\), and \(l=1\) is outside all three pairs. By the strand criterion \(Q=\BMW(A_3)\) is nonsemisimple, since \(1\in S_{A_3}\). Its Hecke quotient is semisimple at \(q=4\). The radical of \(Q\) therefore lies in its horizontal ideal, which is isomorphic to the mated ideal of \(\BMW(D_4)\) by Section~\ref{ade:sec:mated}. This proves nonsemisimplicity at the asserted point independently of the global divisor argument, so the proposed list is incomplete.

For comparison with Levaillant's work on \(E_6\)~\cite{LevaillantE},
the labels \(-20,-2,4,10\) in our criterion give
\(l\in\{r^{-21},-r^{21},\pm r^{-3},\pm r^3,r^9,-r^{-9}\}\).
Theorem~\ref{ade:thm:main} treats all seventeen labels of Liu and
Luan and decides semisimplicity of the full algebra, including at
intersections of the branches.

\section{The Chen presentations}\label{sec:chen}
The Brauer classification of Liu and Luan \cite{LL} treats several constructions associated to finite Coxeter types. For a quantum analogue the presentation matters already in rank two. In this paper we work over \(\C\). The word semisimple means semisimple Artinian. Write \(X_i\) for an invertible braid generator and \(E_i\) for a cup. Choose \(v_i,l_i\in\C^\times\), constant on odd-edge components, and set
\[
 m_i=v_i-v_i^{-1}\ne0,\qquad
 \tau_i=1+(l_i-l_i^{-1})/m_i .
\]
The local relations are
\[
 X_i-X_i^{-1}=m_i(E_i-1),\quad
 X_i E_i=E_i X_i=l_i E_i,\quad E_i^2=\tau_i E_i .
\]
Loops \(\tau_i=0\) are allowed. We use \(T_i^2=1-m_i T_i\) in a cup-free Hecke quotient. The eigenvalues of \(T_i\) are \(v_i^{-1},-v_i\).

\smallskip\noindent\textbf{The full presentation.}
Denote by \(\BB(M)\) the algebra with all Coxeter braid relations, commutation at distant nodes, and the following relations for each ordered adjacent pair \(i,j\). On an odd edge of length \(d=2h+1\) use the following contractions, for \(1\le k\le h\).
\begin{align}
 E_i X_j(X_iX_j)^{k-1}E_i &= l_i^{-1} E_i,\label{chen:pos}\\
 E_i X_j^{-1}(X_i^{-1}X_j^{-1})^{k-1} E_i &= l_i E_i.\label{chen:neg}
\end{align}
This is Chen's Definition~2.1. Conjugacy under \((X_iX_j)^h\) follows from the braid and the skein formula for the cup.
On an even edge of length \(2n\ge4\), write \(\Delta=(X_iX_j)^n=(X_jX_i)^n\) and impose, for each order \(i,j\),
\[
 \Delta E_i=(l_i/v_i)E_i,\qquad
 E_i W E_j=0
\]
for every word \(W\) in the two-node algebra. For each positive alternating word on this edge of odd length \(s<n\) beginning at \(j\), impose
\[
 E_i [X_jX_i\cdots]_s E_i=
 \begin{cases}
 (m_j/m_i)(v_i^{-1}+l_i^{-1}) E_i & (s\equiv1\pmod4),\\
 (v_i^{-1}+l_i^{-1}) E_i & (s\equiv3\pmod4).
 \end{cases}
\]
The odd word of length \(2n-1\) beginning at \(j\) is \(\Delta X_i^{-1}\) and commutes with \(E_i\). The bracket denotes an alternating word of the indicated length. These give the relations of Chen's Definition~5.1. In the higher-rank diagrams of this paper the only even edge is the four-edge, so \(s=1\) is its sole short contraction. We denote by \( * \) word reversal. For a three-edge the change of parameters in Section~\ref{sec:prelims} recovers the ordinary BMW relations in rank two.

\smallskip\noindent\textbf{The positive presentation.}
For \(B_n,F_4,H_3,H_4\) write \(\BB^+(M)\) for Table~4 of \cite[Definition 8.1]{Chen} with the missing four-braid imposed explicitly. On odd edges it only requires \eqref{chen:pos}. On the four-edge the relations are the ones just displayed. It surjects onto \(\BB(M)\).

The four-braid matters. Read literally as ordered words without
implicit Artin relations, the four-edge relations (10)--(14) of Table~4
all contain cups. Killing the cups then gives the Hecke algebra of
the infinite Coxeter group obtained by replacing that bond by an
infinite one. In its standard generators \(G_s=-v_sX_s\), the
character \(G_s\mapsto q_s=v_s^2\) cannot split off the regular
module. Indeed \(G_s\sum_w a_w G_w=q_s\sum_w a_wG_w\) for all
\(s\) forces \(a_{sw}=a_w\) by coefficient comparison for \(sw>w\),
impossible for a nonzero vector of finite support. Such a quotient
rules out semisimplicity in the Artinian sense. We use the Artin
braids throughout, as in the introduction of~\cite{Chen}.

\section{Dihedral types}\label{sec:dihedral}
\subsection{Chen's odd dihedral BMW algebra}\label{ade:sec:odd}
Fix \(d=2n+1\ge3\). Use Chen's algebra \(\overline B_{I_2(d)}\) of \cite[Definition~2.1 and Theorem~3.5]{Chen}, over \(\CC\), with \(l,v\ne0\),
\[
 m_C=v-v^{-1}\ne0,\qquad \tau=1+(l-l^{-1})/m_C .
\]
Here \(X_iE_i=lE_i,\ E_i^2=\tau E_i,\ X_i-X_i^{-1}=m_C(E_i-1)\). The alternating braid has length \(d\). The defining contractions are \eqref{chen:pos} and \eqref{chen:neg}. The sign of the untwisting convention is encoded in \(X_iE_i=lE_i\). The cup-free quotient has quadratic \((X_i+v)(X_i-v^{-1})=0\). We allow \(\tau=0\) in this section.

\begin{theorem}\label{ade:thm:odd}
Chen's odd dihedral algebra on this parameter space is semisimple precisely when
\[
 [2]^+_{v^2}[d]^+_{v^2}\ne0,\qquad
 \tau\notin\{1,1-[d]_v\}.
\]
Equivalently, in addition to the Hecke condition, one requires \(l\notin\{1,-1,v^{-d},-v^d\}\).
\end{theorem}
\begin{proof}
Write \(w_i\) for the alternating positive word of length \(i\) ending in \(X_1\), with \(w_0=1\), and \(E=E_0\). Chen's integral basis~\cite[Remark~2.1, Lemmas~2.2--2.3 and Theorem~3.5]{Chen} gives a free \(d^2\)-dimensional horizontal ideal with original basis \(w_iEw_j^{\rm rev}\), \(0\le i,j<d\), where the superscript reverses the word. One may equally use \(w_iEw_j^{-1}\). Indeed the semilinear involution taking each braid to its inverse and \((m_C,l)\) to \((-m_C,l^{-1})\) fixes \(E\) and takes the original right row basis to \(Ew_j^{-1}\). Its change of row basis is invertible over the parameter ring. Applying the same row change at all left indices preserves the integral grid basis.

The coefficients \(Ew_i^{-1}w_jE=M_{ij}E\) give matrix multiplication \(U\star V=UMV\) on this grid. Chen computes \(M\) via the operators \(w_iEw_i^{-1}\) on the column with \(v_j=w_jv_0\). If \((w_iEw_i^{-1})v_j=a_{ij}v_i\), then \(Ew_i^{-1}w_jv_0=a_{ij}v_0\). Applying the two sides of the compression identity to \(v_0\) gives \(\tau a_{ij}=\tau M_{ij}\). We cancel \(\tau\) only in the generic field. Since the integral basis is free, the identities hold on specialization, also when \(\tau=0\). With indices \(0,\ldots,d-1\) they read
\[
 M_{ii}=\tau,\qquad
 M_{ij}=
 \begin{cases}
 1&i\ne j,\ i-j\text{ even},\\
 l&i>j,\ i-j\text{ odd},\\
 l^{-1}&i<j,\ i-j\text{ odd}.
 \end{cases}
\]
See \cite[Theorem~3.2]{Chen}. An invertible \(M\) makes this ideal a full matrix algebra and hence a central summand. A singular \(M\) gives an ideal without an identity, impossible in a semisimple algebra. It remains to factor the determinant and test the Hecke quotient.

For each \(z^d=l\) take the vector with entries \(z^i\). Its eigenvalue is
\[
 \tau-1+\sum_{k=-n}^{n}z^{2k}.
\]
Indeed row \(i\) uses the exponents \(i+2k\) reduced modulo \(d\). On wrapping past the lower boundary the coefficient becomes \(l^{-1}\), and on wrapping past the upper boundary it becomes \(l\). These are exactly the odd-difference entries of \(M\). The \(d\) vectors are a Vandermonde basis. For \(l^2\ne1\) the geometric sum is \((l-l^{-1})/(z-z^{-1})\), so the eigenvalue is
\[
 \frac{l-l^{-1}}{m_C}\frac{(z-v^{-1})(z+v)}{z^2-1}.
\]
Multiplication over the \(d\) roots and cancellation give
\begin{align*}
 \det M
 &=\frac{(l^2-1)^{d-1}(l-v^{-d})(l+v^d)}{l^d m_C^d}\\
 &=(\tau-1)^{d-1}\bigl(\tau-1+[d]_v\bigr).
\end{align*}
The identity of regular functions extends to \(l^2=1\).

The degrees of \(I_2(d)\) are \(2,d\). The equal-parameter
test in Section~\ref{sec:prelims} therefore gives precisely the
first condition in the theorem, and Lemma~\ref{lem:matrix-ideal}
applied to \(M\) gives the second.
\end{proof}

\subsection{Even dihedral specializations}\label{ade:sec:even}
We use \cite[Definition~5.1]{Chen} for \(I_2(2n)\), \(n\ge2\).
Denote its algebra by \(\mathcal A_R\) over
\[
 R=\C[v_0^{\pm1},v_1^{\pm1},l_0^{\pm1},l_1^{\pm1},(m_0m_1)^{-1}],
 \qquad m_i=v_i-v_i^{-1}.
\]
Put \(w_i=l_i/v_i,\ \tau_i=1+(l_i-l_i^{-1})/m_i\).
By Section~\ref{sec:chen} the two horizontal ideals annihilate
each other, and \(C^n E_i=w_i E_i\) for \(C=X_iX_j\).

Put \(c_k=2\cos(\pi k/n)\) for \(1\le k<n\). The condition on the even dihedral Hecke quotient, denoted below by \(\mathcal H\), is
\[
 v_0^2,v_1^2\ne-1,\qquad
 c_k\notin\big\{v_0v_1+(v_0v_1)^{-1},\;-(v_0/v_1+v_1/v_0)\big\}
 \quad(1\le k<n).
\]
\begin{theorem}\label{ade:thm:even}
On Chen's localized parameter space \(m_0m_1\ne0\) the algebra presented by Definition~5.1 of \cite{Chen} is semisimple if and only if \(\mathcal H\) holds and the condition in the applicable row below holds for \emph{both} \(i=0,1\), with \(j=1-i\).
\[
\begin{array}{ll}
\toprule
\text{parameter range}&\text{horizontal exclusions}\\
\midrule
m_0=m_1\ (\text{every }n)& w_i\notin\{-1,1,v_i^{-2n}\}\\
m_0\ne m_1,\ n\ \text{even}
 &w_i\notin\{-1,(v_i v_j)^{-n},(v_j/v_i)^n\},\\
 &\quad w_i\ne1\ \text{also if }n\ge4\\
m_0\ne m_1,\ n\ \text{odd} & w_i\ne-1\\
\bottomrule
\end{array}
\]
For odd \(n\) put \(d=m_1-m_0\). There is an \(R\)-module
decomposition
\begin{equation}\label{ade:eq:dihedral-module}
 \mathcal A_R\simeq R^{4n}\oplus
 \bigoplus_{i=0,1}\left[
 \big(R/(d(1+w_i))\big)^{(n-1)^2}
 \oplus \big(R/(d)\big)^{2n-1}
 \right].
\end{equation}
In the third row, let \(s\) count the indices \(i\) with \(w_i=-1\).
The kernel of the map onto the Hecke quotient has square zero and
dimension \(s(n-1)^2\), whether or not \(\mathcal H\) holds.
\end{theorem}

\subsubsection{The unequal-parameter Hecke test}
In the Hecke quotient the two generators \(A,B\) have respective quadratic roots \(a_i=v_i^{-1}, b_i=-v_i\). The element \(P=AB\) has \(P^n\) central. Also \(P+P^{-1}=AB+BA+m_0 B+m_1 A+m_0m_1\) is central by the quadratics. In any simple image the latter element is scalar, so \(BA\) reduces to a combination of \(1,A,B,AB\). Using the quadratics, every word reduces to their span. Thus each complex simple has dimension at most two. In a two-dimensional simple neither generator is scalar, hence both have determinant \(-1\). Since \(P^n\) is scalar and \(\det P=1\), either \(P\) is scalar (which gives a reducible pair), or \(\mathrm{tr}(P)=c_k\) for some \(1\le k<n\). For each fixed \(c_k\) all traces of words are determined, since reduction uses the scalar \(P+P^{-1}=c_k I\) and the four basis traces are determined. Hence there is at most one such simple per \(k\). The dimension \(4n\) of the Hecke algebra requires four characters and all \(n-1\) two-dimensional simples for semisimplicity.

Four characters require distinct roots for both quadratics. Under that assumption take \(A=\operatorname{diag}(a_0,b_0)\) and
\[
 B=\begin{pmatrix}t&1\\t(s-t)+1&s-t\end{pmatrix},\quad
 s=a_1+b_1,\quad t=(c_k-b_0s)/(a_0-b_0).
\]
The determinant and trace of \(P\) give \(P^n=(-1)^k I\), hence the braid relation. The matrix pair is irreducible exactly when \(t(s-t)+1\ne0\), or equivalently \(t\notin\{a_1,b_1\}\). These are exactly the two exclusions for \(c_k\) in \(\mathcal H\). Conversely, if either exclusion fails, the diagonal entries of any candidate \(B\) in an eigenbasis of \(A\) are forced as above by the two traces. Its off-diagonal product is then zero, making the pair reducible. This proves the Hecke test, including repeated-root parameters.

\subsubsection{A spanning column and its contractions}
Fix a color \(i\). Abbreviate \(X_i=A,\ X_j=B,\ E_i=E,\ v_i=v,\ l_i=l,\ m_i=\mu,\ m_j=\nu,\ w=l/v,\ C=AB\). The element \(C^n\) is central. The left ideal \(U=\mathcal A_R E\) is spanned by the \(n\) positive alternating words of lengths \(0\le t<n\) ending in \(B\), applied to \(E\). Mixed annihilation gives \(E_j U=0\). Applying \(E\) to a displayed word gives a short contraction after removing an initial \(A\) by absorption, if present. Applying \(A\) or \(B\) either extends the alternating word or reduces by the local quadratic. The sole excess word has length \(n\). For \(n=2h\) it is \(C^h E=wC^{-h}E\), whose last inverse braid acts by \(l^{-1}\). For \(n=2h+1\) it is \(l^{-1}(BA)^{h+1}E=(w/l)(A^{-1}B^{-1})^h E\). In each case expanding the inverses gives words of length at most \(n-1\). Induction on length, using the local quadratics and the short contractions, reduces them to the given span.

Equivalently \(U\) is spanned by \(C^a E,\ 0\le a<n\). Powers with \(2a<n\) give the positive even lengths. For \(1\le b\le\lfloor n/2\rfloor\), \(C^{n-b}E=wC^{-b}E\) has leading positive word of length \(2b-1\) with unit coefficient \(w/l\). All other terms have shorter reduced length. A scalar replacement drops a letter, and an inserted cup contracts the shorter suffix. This is a triangular change of spanning words over the parameter ring. By reversal and \(C^nE=wE\), \(EC^{-a}\) span the right row too. In detail, reversing \(C^aE\) gives \(l^{-1}EC^a A\). Right multiplication by \(A^{-1}\) is invertible on the row. The \(n^2\) words \(C^a E C^{-b}\) thus span the color ideal.

Write \(f_0=\tau_i\), \(g=\nu/\mu\) and
\[
 f_a=(1+w)b_a,\qquad
 b_a=\begin{cases}g&\min(a,n-a)\text{ odd},\\1&\min(a,n-a)\text{ even},\end{cases}\qquad 1\le a<n .
\]
Extend these prescribed scalars by \(f_{a+n}=wf_a\) and put
\(F(x)=\sum_{a=0}^{n-1}f_a x^a\). For \(1\le a\le\lfloor n/2\rfloor\)
we have \(EC^aE=f_aE\) by absorbing \(A\) and using the contraction of length \(2a-1\).

We compute the inverse moments inside the given presentation.
On \(U\) put \(u=E,\ T=B\). Then \(C^n=wI,\ T^{-1}=T+\nu\),
\(TC^{-1}u=l^{-1}u\) and \(ET=l^{-1}EC\). The skein relation gives
\[
 R_*:=CT-TC^{-1}=\mu E-\mu I-\nu C,\qquad
 C^bT-TC^{-b}=\sum_{a=0}^{b-1}C^a R_* C^{a+1-b}.
\]
For \(1\le b\le\lfloor n/2\rfloor\), apply this to \(C^{-1}u\)
and multiply by \(E\) on the left. Inducting on \(b\), the only
unknown compression is \(EC^{-b}u\). Collecting its coefficient
uses \(l^{-1}+\mu(\tau_i-1)=l\) and yields
\[
 lEC^{-b}u=\left(l^{-1}f_b
 -\mu\sum_{a=1}^{b-1}(f_a f_{a-b}-f_{2a-b})
 +\nu\sum_{a=0}^{b-1} f_{2a+1-b}\right)u .
\]
Write \(X=1+w,\ Y=1+w^{-1},\ L=X+Y=XY\).
For positive \(b\) in this range put \(p_b=g\) for odd \(b\)
and \(p_b=1\) otherwise. The prescribed values are
\(f_b=Xp_b,\ f_{-b}=Yp_b\). Separating even and odd indices gives
\[
\begin{array}{c|ccc}
 b &\sum_{a=1}^{b-1} f_a f_{a-b}&\sum_{a=1}^{b-1}f_{2a-b}
 &\sum_{a=0}^{b-1} f_{2a+1-b}\\ \hline
 2k & (kg^2+k-1)L&\tau_i+(k-1)L&kgL\\
 2k+1&2kgL&kgL&\tau_i+kL
\end{array}
\]
Thus the coefficient on the right is
\((l^{-1}X+\mu\tau_i)p_b=lYp_b\). This proves
\(EC^{-b}u=f_{-b}u\) and hence \(EC^aE=f_aE\) for all integers \(a\).
Only the unit \(l\) was cancelled in the induction.

\subsubsection{Independence of the grids in the first two rows}
We establish freeness here without using the all-parameters dimension assertion of \cite[Theorem~6.5]{Chen}. Work generically on the entire base when \(n\) is even, or on either component of \(m_0=m_1\) for arbitrary \(n\) (\(v_1=v_0\) or \(v_1=-v_0^{-1}\)). Extend the generic field to split \(c^n=w\). Take \(C=\operatorname{diag}(c_a)\) with all \(n\) roots, \(u=(1,\ldots,1)^t\), and the unique row \(\phi\) with \(\phi C^k u=f_k\) for \(0\le k<n\). Put \(E=u\phi\). Define \(T\) by the entrywise solvable equation
\[
 CT-TC^{-1}=R_*,\qquad R_*=\mu E-\mu I-\nu C .
\]
Its denominators \(c_a-c_b^{-1}\) are generically nonzero. For \(x^n=w\) one has
\begin{equation}\label{ade:eq:sum}
 \mu\sum_b\frac{\phi_b}{xc_b-1}
 =\frac{\mu F(x)}{w^2-1}
 =l^{-1}+\frac{\mu+\nu x}{x^2-1}.
\end{equation}
The first equality sums a finite geometric progression. For the second use \(\mu\tau_i=\mu+l-l^{-1}\). For \(n\) even, sum the even and odd powers in \(F\) separately. Their coefficients for \(a>0\) are \(1+w\) and \(g(1+w)\), respectively. For \(\mu=\nu\) all those coefficients are \(1+w\), giving the same equality with \((\mu+\nu x)/(x^2-1)=\mu/(x-1)\).

Using \(T_{ab}=(R_*)_{ab}/(c_a-c_b^{-1})\), equation~\eqref{ade:eq:sum} gives \(TC^{-1}u=l^{-1}u\) and \(\phi T=l^{-1}\phi C\), by taking a row sum and a weighted column sum, respectively. The equation for \(R_*\) on \(u\) gives \(Tu=l C^{-1}u-\nu u\). Now \(S=T^2+\nu T-1\) satisfies
\[
 [C,S]=\mu(ET-TC^{-1}EC)=0,\qquad SC^{-1}u=0 .
\]
For the commutator use \(C^{-1}T-TC=-C^{-1}R_*C\). Since \(u\) is cyclic under \(C\), \(S=0\). Set \(B=T,\ A=C(T+\nu)\) and \(E_j=0\). Then \(AB=C\), \(A^{-1}=TC^{-1}\), and \(A-A^{-1}=\mu(E-1)\) by the equation for \(R_*\). The two sum identities give \(Au=lu,\ \phi A=l\phi\), and \(E^2=\tau_i E\). Since \(C^n=wI\), the braid holds. The opposite alternating word of length \(2n-1\) is \(C^n A^{-1}\) and commutes with \(E\). The defining short contractions follow from \(\phi C^a u=f_a\). All mixed cup terms vanish. This constructs a generic representation of the written presentation for each color.

\smallskip\noindent\textbf{The contraction matrix.}

The grid therefore has multiplication matrix
\((f_{k-j})_{0\le j,k<n}\). Its eigenvectors
\((1,x,\ldots,x^{n-1})^t\) for \(x^n=w^{-1}\) form a Vandermonde
basis and have eigenvalues \(F(x)\).

For \(x^n=w^{-1}\), the eigenvalue expression now simplifies to
\[
 \frac{\mu F(x)}{1+w}=
 \begin{cases}
 (1+x+\cdots+x^{n-1})(v-v^{-1}x),&\mu=\nu,\\
 (1+x^2+\cdots+x^{n-2})(v+\nu x-v^{-1}x^2),& n\text{ even}.
 \end{cases}
\]
These identities follow by multiplication and \(x^n=w^{-1}\). The identities for \(\mu F(x)\), with the right side multiplied by \(1+w\), extend to \(w=-1\). In particular the contraction matrix is generically invertible. If the grid has a relation with scalar coefficient matrix \(D\),
multiplication on the left by \(EC^{-j}\) and on the right by
\(C^kE\) gives \((G D G)_{jk} E=0\), with \(G=(f_{k-j})\).
As the generic representation has \(E\ne0\) and \(G\) is invertible, \(D=0\). The two color representations kill the opposite cups, and the Hecke quotient separates the \(4n\) Hecke lifts. Thus the \(4n+2n^2\) spanning words are generically independent. They span over the parameter ring by the preceding word reductions. The parameter ring in each such calculation is a domain, so independence over its fraction field gives a free basis. This argument applies separately over both matched-parameter components. It therefore includes their intersection and all specializations in the first two rows.

The color ideals are now unital matrix algebras exactly when their contraction matrices are invertible. If an ideal fails the unit test, the whole algebra is nonsemisimple. If both pass, they split off, leaving the Hecke quotient. In the first line of the formula for \(F\), the geometric factor can vanish for some root exactly at \(w=1\). The other root is \(x=v^2\). In the second line the geometric factor occurs for \(n\ge4\) and likewise gives \(w=1\). The quadratic roots are \(v v_j,-v/v_j\). Finally \(w=-1\) makes every \(f_a\) zero. These are exactly the exclusions in the first two rows of Theorem~\ref{ade:thm:even}.

\subsubsection{Odd half-length and distinct skein parameters}
Suppose \(n=2h+1\), \(h\ge1\). First work over \(R\), without
inverting \(m_1-m_0\) or \(1+w\). On the actual left ideal \(U\)
the telescoping identity above gives
\(C^nT-TC^{-n}=\sum_{a=0}^{n-1}C^a R_* C^{a+1-n}\).
Apply both sides to \(w C^{-1}u\). Since \(EC^au=f_a u\),
\[
 \frac{w^2-1}{l}u=
 \left(\mu F(C)-(\mu+\nu C)\sum_{a=0}^{n-1}C^{2a}\right)u .
\]
In the polynomial expression on the right, formally replacing
\(\nu\) by \(\mu\) gives the left side already modulo \(C^n=w\).
Indeed \((1+C)\sum C^{2a}=(1+w)\sum C^a\), with both sums from
\(0\) to \(n-1\), and \(\mu(\tau_i-1-w)=(w^2-1)/l\).
Subtract this scalar identity, keeping \(C\) fixed, and put
\(A_*(x)=\sum x^a\), summed over \(1\le a<n\) with \(\min(a,n-a)\) odd. We obtain
\[
 (\nu-\mu)\left((1+w)A_*(C)-C\sum_{a=0}^{n-1}C^{2a}\right)u=0 .
\]
Multiplication by \(1+x\) pairs up the exponents from the two
ends of the interval, missing or repeating the middle one. Thus
\[
 (1+x)A_*(x)=\sum_{a=1}^n x^a+(-1)^{h+1}x^{h+1}.
\]
Put \(Q_n(x)=(x^n+1)/(x+1)=\sum_{a=0}^{n-1}(-x)^a\).
Multiplying by \(1+x\) and using the last formula proves in \(\ZZ[x]\)
\[
 (1+x^n)A_*(x)-x\sum_{a=0}^{n-1}x^{2a}
       =(-1)^{h+1}x^{h+1}Q_n(x).
\]
The cancellation of \(1+x\) takes place in the polynomial ring
before evaluation. Put \(d=m_1-m_0\). Since \(C\) is a unit we obtain
\[
 \boxed{\quad dQ_n(C)E=0,\qquad dE Q_n(C^{-1})=0,\qquad d(1+w)E=0.\quad}
\]
For the second identity reverse the first, use \(BA=A^{-1}CA\)
and \(EA^{-1}=l^{-1}E\), then use reciprocity of \(Q_n\).
The third follows by multiplying the first by \(1+C\).
In particular this argument applies at \(w=1\) as well.

\smallskip\noindent\textbf{The exact module over the parameter ring.}
To prove~\eqref{ade:eq:dihedral-module}, change each grid to
\(P_a(C)E P_b(C^{-1})\), taking
\(P_a=x^a\) for \(0\le a<n-1\) and \(P_{n-1}=Q_n\).
Since \(Q_n\) is monic of degree \(n-1\), the change is unitriangular. The last row and column are killed
by \(d\), and the remaining entries by \(d(1+w)\).
Together with the Hecke lifts this gives a surjection from the
displayed module.

Choose scalar representatives for the coefficients of a relation
in the proposed module. Mapping to the Hecke quotient makes the
Hecke coefficients vanish in \(R\). The two matched generic
calculations show that every grid coefficient vanishes modulo
each of \(v_1-v_0\) and \(v_0v_1+1\), which remain distinct
prime factors in \(R\). Since their product differs from \(d\)
by a unit, every grid coefficient is divisible by \(d\).
Modulo \(1+w_i\), \(d\) is generically nonzero. The last row
and column then vanish, so it remains to prove independence of
the first \((n-1)^2\) entries for color \(i\) at that generic point,
with the other cup sent to zero.

Work over the fraction field \(K\) of \(R/(1+w)\). The roots of
\(Q_n\) split into \(h\) distinct inverse pairs
\(\{\lambda,\lambda^{-1}\}\) with traces \(p=\lambda+\lambda^{-1}\).
Put \(a=-v=l,\ b=v^{-1},\ \sigma=-\nu\), and write
\[
 B(t)=\begin{pmatrix} t&1\\ t(\sigma-t)+1&\sigma-t\end{pmatrix}.
\]
Over \(K[\epsilon]/(\epsilon^2)\) set \(a'=a+\epsilon\) and
\(D=1-b\epsilon/2\), so \(D^2=-a'b\).
In dimension \(n-1\), use one two-dimensional block for each \(p\).
Write \(A_0\) for the direct sum of copies of \(\operatorname{diag}(a,b)\).
Let \(u\) stack the first standard vector of every block and let
\(\phi\) concatenate their first coordinate rows. Define
\[
 A=A_0+\epsilon u\phi,\qquad
 B=\bigoplus_p B\big((pD-b\sigma)/(a'-b)\big),\qquad C=AB .
\]
The denominator \(a'-b\) is a unit since \(a-b\ne0\) in \(K\).
In \(C\) every off-diagonal block has a factor \(\epsilon\).
Any determinant term using an off-diagonal block must use at
least two, and hence vanishes. Each diagonal block of \(C\)
has trace \(pD\) and determinant \(D^2\). Consequently
\[
 \det(xI-C)=\prod_p(x^2-pDx+D^2)=D^{n-1}Q_n(x/D).
\]
Thus \((x+D)\det(xI-C)=x^n+D^n\). Cayley--Hamilton over the
dual numbers gives \({C^n=-D^n I}\).

Set \(E_j=0\) and \(E=(A-A^{-1}+\mu I)/\mu\). Since
\(A_0u=au\) and \(\phi A_0=a\phi\), we have
\[
 A^{-1}=A_0^{-1}-\epsilon a^{-2}u\phi,\qquad
 E=\epsilon c\,u\phi,\qquad c=(1+a^{-2})/\mu\ne0.
\]
In particular \(AE=EA=lE,\ C^nE=-E\) and \(EWE=0\) for every
word \(W\). At \(w=-1\), \(\tau_i=0\) and the short contractions
have coefficient zero. The matrix \(B\) has the Hecke quadratic
on every block. The scalar power \(C^n\) gives the braid and
commutation of \(C^n A^{-1}\) with \(E\).
This verifies the full presentation over the dual numbers.

Write \(C_0=C\bmod\epsilon=\bigoplus_p C_p\) and
\(t_p=(p-b\sigma)/(a-b)\). In each block the two cyclicity
determinants are
\[
 \det[e_1,C_p e_1]=b\big(t_p(\sigma-t_p)+1\big),\qquad
 \det\begin{pmatrix}e_1^t\\ e_1^t C_p^{-1}\end{pmatrix}=-a .
\]
Here \(e_1\) denotes the first coordinate vector of the block.
Vanishing on the left would make \(p\) one of the two forbidden
traces in the Hecke calculation. Both traces are nonconstant in
the independent parameters \(v_i,v_j\), whereas \(p\) is constant.
The block polynomials \(x^2-px+1\) are pairwise coprime and
also apply to the inverse blocks. By the Chinese remainder
theorem the matrix \(\mathsf U\) with columns \(C_0^k u\) and the matrix
\(\mathsf V\) with rows \(\phi C_0^{-r}\), \(0\le k,r<n-1\), are invertible.
For a coefficient matrix \(M=(M_{kr})\) over \(K\) we therefore have
\[
 [\epsilon]\sum_{k,r} M_{kr}\, C^k E C^{-r}=c\,\mathsf U M\mathsf V .
\]
The bracket takes the linear coefficient entrywise over \(K\).
Applying \(c^{-1}\mathsf U^{-1}\) on the left and \(\mathsf V^{-1}\) on the right
recovers every entry of \(M\), including those contributing across
different blocks. This proves independence over \(K\) at the
generic point of \(1+w=0\).

The remaining coefficients are therefore divisible by \(1+w_i\).
In the localized Laurent ring this is a prime factor distinct
from both prime factors of \(d\). Unique factorization gives
divisibility by \(d(1+w_i)\). Thus the proposed surjection
is injective. Since \(E_i\) is the grid entry for \((0,0)\), its
scalar annihilator in \(R\) is exactly \((d(1+w_i))\).

The presentation commutes with scalar extension, so
\eqref{ade:eq:dihedral-module} gives the module over any base
change of \(R\). In particular the \(R^{4n}\) summand lifts the
Hecke basis and the other summands describe its kernel after
base change. In a complex fiber with \(d\ne0\) each surviving
grid has \(w_i=-1\), so all its moments vanish, as do products
between different colors. If \(H\) denotes the Hecke quotient
of the fiber \(\mathcal A\) and \(s=\#\{i:w_i=-1\}\), we obtain
\[
 \dim\mathcal A=4n+s(n-1)^2,\qquad
 \dim\rad\mathcal A=\dim\rad H+s(n-1)^2 .
\]
Indeed a square-zero ideal is contained in the radical. This proves
the third row of Theorem~\ref{ade:thm:even}, including all parameters
with nonsemisimple Hecke quotient.

\smallskip\noindent\textbf{Why the third case matters.}
At \(I_2(6)\) take \((v_0,v_1,l_0,l_1)=(2,3,5,7)\).
The two skein parameters differ, both \(w_i\ne-1\), and neither
forbidden trace is \(1\) or \(-1\). Both cups vanish and the
algebra is the semisimple Hecke algebra of dimension \(12\).
Thus the all-parameter dimension in~\cite[Theorem~6.5]{Chen}
fails for the presentation in Definition~5.1.
The obstruction is already visible in~\cite[Table~3 and
Theorem~6.1]{Chen}. For odd \(n\), \(X_1\) preserves the span of
\(u_0,\ldots,u_{n-2}\) and acts by \(v_0^{-1}\) on its
one-dimensional quotient. The proposed representation has
\(E_1=0\), but \(X_1^2+m_1X_1-1\) acts on this quotient by
\((m_1-m_0)/v_0\). This also explains the failure of the
generic dimension assertion of~\cite[Theorem~6.4]{Chen}
for odd \(n\) and distinct skein parameters.
Keeping \(v_0=2,v_1=3\) in the example and changing
\((l_0,l_1)\) to \((-2,7)\) or \((-2,-3)\) gives dimensions
\(16,20\) and radical dimensions \(4,8\), respectively.

\section{The endpoint ideal in type \texorpdfstring{\(B_n\)}{B}}\label{ns:mainB}
Number the nodes \(0,1,\ldots,n-1\) with the four-edge \(0,1\) and a string of three-edges thereafter, \(n\ge2\). Set
\[
 (v_0,l_0)=(a,L),\quad (v_i,l_i)=(v,l)\ (i>0),\qquad
 \mu=a-a^{-1},\quad \nu=v-v^{-1},\qquad w=l/v .
\]
Define \(C_n=\{\pm1,\ldots,\pm(n-1)\}\) with \(0\) adjoined precisely for \(n\ge4\). Define the set \(D_n(a,v)\) by
\begin{align*}
 D_n(a,v)={}&\{-1,a^{\pm2}v^{-2}\}\\
 &{}\cup\bigcup_{k=3}^n
 \left(\{-v^{\pm(2k-4)}\}
 \cup \{a^{\pm2}v^s:s\in\{2k-6,6-2k,6-4k\}\}\right).
\end{align*}
All independent signs are taken. The order of a non-root of unity is infinite.
\begin{theorem}\label{ns:main}
Each of \(\BB(B_n)\) and \(\BB^+(B_n)\) is semisimple if and only if all three tests below hold.
\begin{align}
 &\ord(v^2)>n,\qquad a^2 v^{2j}\ne-1\quad(1-n\le j\le n-1),\label{ns:hecke}\\
 &w\notin D_n(a,v),\label{ns:long}\\
 &L\ne-a,\qquad aL\ne v^{-2c}\quad(c\in C_n).\label{ns:short}
\end{align}
The algebra with the full contractions \(\BB(B_n)\) has dimension
\[
                   2^n(2n-1)!!+n^2(n-1)! .
\]
\end{theorem}
The first two tests decide the cyclotomic quotient. The third detects exactly the degeneracy of the extra endpoint ideal on the Hecke-semisimple open set.

\subsection{The quotient by the endpoint cup}
Let \(F=E_0,\ A=X_0\), \(g_i=X_i\) for \(i\ge1\), \(B=\BB(B_n)\), \(I=BFB\) and \(Q=B/I\).
\begin{lemma}\label{ns:cyclo}
The algebra \(Q\) is the level-two cyclotomic BMW algebra in the convention of Rui and Si \cite{RS}, with
\[
 t^2=v/l,\quad q=v^{-1},\quad \rho=l,\quad
 u_1=t/a,\quad u_2=-ta,\qquad Y_1=tA,
\]
\[
 \omega_0=1+(l-l^{-1})/\nu,\qquad
 \omega_1=t(\mu/\nu)(v^{-1}+l^{-1}).
\]
All other moments are given by the two-root recurrence.
\end{lemma}
\begin{proof}
On three-edges the stated rank-two presentation gives the usual BMW relations. For example, put \(g=g_i,h=g_{i+1},e=E_i,f=E_{i+1}\). The skein and the two contractions give \(efe=e\). Braid conjugation gives \(e h g=h g f\), and \(e h g e=e\) gives \(fe=g^{-1}h^{-1}e\). Reversal yields \(ef=e h^{-1}g^{-1}\). In \(ef=e(h+\nu-\nu f)(g+\nu-\nu e)\) the terms other than
\(ehg\) cancel by \(ehe=l^{-1}e\), \(efg=eh^{-1}\) and \(efe=e\),
where \(efg=eh^{-1}\) follows from the preceding formula.
Thus \(ehg=ef\). These identities and their reversals give the tangle relations, and the usual BMW relations conversely imply both contractions.

In \(Q\) the quadratic of \(A\) is \((A-a^{-1})(A+a)=0\). Set \(Y_{i+1}=g_iY_i g_i\). The four-braid and the ordinary braids give the commuting affine braid elements \(Y_i\), and \(g_i\) commutes with \(Y_j\) for \(j\ne i,i+1\). For clarity, the four-braid for \(Y_i,g_i\) propagates by substituting \(Y_{i+1}=g_iY_i g_i\), using \([Y_i,g_{i+1}]=0\) and the three-braid. Distant commutation then follows inductively. The two affine skein identities follow by inserting the inverse formula for \(g_i\). We have \(Y_1Y_2 E_1=t^2(l/v) E_1=E_1\) on both sides. For \(b=g_i,c=g_{i+1}\), the identity
\[
 Y_{i+1}Y_{i+2}=bc(Y_iY_{i+1})cb
\]
propagates this contraction. Indeed \(E_{i+1}bc=E_{i+1}E_i\)
and \(E_i cb=E_i E_{i+1}\), so
\[
 E_{i+1}Y_{i+1}Y_{i+2}
 =E_{i+1}E_i(Y_iY_{i+1})cb
 =E_{i+1}E_iE_{i+1}=E_{i+1}.
\]
Reversal gives the other equality. The moment at exponent one
is the four-edge contraction. All integer moments follow by the
quadratic. Conversely, in~\cite[Definition~2.1(f)]{RS}, with
\(X_i\) there denoting our \(Y_i\), the affine skein relation gives
the same recursion. Commutation of \(Y_1,Y_2\) gives the four-braid,
their contraction gives the required action of \(\Delta\), and the
moments give the local compression. Thus the two maps are inverse
on generators.

For admissibility write \(P=u_1u_2=-v/l,\ S=u_1+u_2=-t\mu,\ d=q-q^{-1}=-\nu\). In~\cite[Definition~2.2]{RS} we take \(\alpha=-q\), so \(\rho^{-1}=\alpha P\). For distinct roots the two weights are
\[
 \gamma(x)=\frac{(P-1)(-x+\rho(x^2-1)y/d)}{x-y},
 \qquad \{x,y\}=\{u_1,u_2\}.
\]
Their sum is \((P-1)(-1+\rho(P+1)/d)=\omega_0\), also equal to \(\rho(P^2-1)/d+1+1/(q\rho)\). Their first moment is \((P-1)S(-1+\rho P/d)=\omega_1\). Both sequences satisfy \(\omega_{j+2}=S\omega_{j+1}-P\omega_j\), with \(P\) a unit. Thus every moment is regular even when the roots coincide.
More precisely, work over the Laurent parameter ring with
\(\mu,\nu\) inverted and \(t^2=v/l\) adjoined. This is a domain,
as one can eliminate \(l\), and is free of rank two over the
original parameter ring. The weight calculation in its fraction
field verifies admissibility, with all moments in the ring itself.
The basis theorem of Rui and Xu, recalled in~\cite[Theorem~2.3(a) and~(d)]{RS},
now gives a free module of rank \(2^n(2n-1)!!\).
Base change of the presentation and this basis gives the same
rank at every specialization, without inverting either loop or
\(u_1-u_2\).
\end{proof}
If \(u_1=u_2\), then \(a^2=-1\). Setting all cups to zero,
\(g_i=v^{-1}\) and \(A=a^{-1}+z\) gives a surjection from \(Q\)
onto \(\C[z]/(z^2)\), so \(Q\) is not semisimple. Here the
quadratic of \(A\) becomes \((A-a^{-1})^2=0\), and the four-braid holds because \(g_1\) is scalar.
For distinct roots the order and ratio tests in the criterion
of Rui and Si~\cite[Theorem~6.5]{RS} are exactly \eqref{ns:hecke},
since \(u_1/u_2=-a^{-2}\) and \(q=v^{-1}\).
Under these tests, in the even-level case of~\cite[(6.2)--(6.3)]{RS}, the identity
\(\rho^{-1}=\varepsilon q^{-\varepsilon}u_1u_2=-qP\) selects
\(\varepsilon=-1\). Since \(P=-1/w\) and
\(\{u_1^2,u_2^2\}=\{a^{-2}/w,a^2/w\}\), the excluded product
\(1\) and the excluded roots \(\pm q^{-1}\) give
\(w=-1\) and \(w=a^{\pm2}v^{-2}\), respectively. These exhaust
the exclusions beyond \eqref{ns:hecke} when \(n=2\).
For \(3\le k\le n\) the additional excluded roots are
\(\pm q^{3-k},\pm q^{k-3},\pm q^{3-2k}\), and the excluded
products are \(q^{4-2k},q^{2k-4}\). Substitution gives
exactly \eqref{ns:long}.

\subsection{The endpoint ideal as a Hecke matrix space}
Write \(H=H(S_n)\) in generators \(T_i^2=1-\nu T_i\) and \(K=H(S_{n-1})\) on \(T_2,\ldots,T_{n-1}\). Use the parabolic projection \(\Pi:H\to K\), keeping exactly the terms fixing 1 in the standard basis, and the reversal \( * \). Put
\[
 d_j=T_{j-1}\cdots T_1\quad (d_1=1),\qquad
 J=T_1\cdots T_{n-2}T_{n-1}^2T_{n-2}\cdots T_1
   =1-\nu\sum_{j=2}^n T_{(1,j)} .
\]
Here \(T_{(1,j)}\) denotes the positive reduced lift of that transposition. The last identity follows by expanding successive squares. The braid relations show that \(J\) centralizes \(K\). It is the last multiplicative Murphy element under reversal of the chain. Write
\[
 \alpha=a^{-1},\qquad \eta=\frac{L+a}{\mu L},\qquad
 Z=\eta(L-\alpha J),\qquad f(x)=\Pi(Zx).
\]
\begin{proposition}\label{ns:endpoint}
The ideal \(I\) has basis \(d_i T_y F d_j^*\), \(1\le i,j\le n\), \(y\in S_{n-1}\), where the words on the ordinary nodes are lifted to \(B\). Its product in these coordinates is
\[
 U\star V=U G V,\qquad G_{ji}=f(d_j^*d_i)\in K .
\]
The endomorphism of \(H_K\) with matrix \(G\) is right multiplication by \(Z\).
\end{proposition}
\begin{proof}
First \(E_i F=F E_i=0\) for all \(i\ge1\). For \(i=1\) this is mixed annihilation. For \(i>1\) use \(E_i E_{i-1}E_i=E_i\), commutation of \(E_i\) with \(F\), and induction. We claim that every long cup annihilates \(d_j F\). For the step from \(d_j\) to \(d_{j+1}=g_j d_j\), distant cups commute through \(g_j\) and \(E_jg_j=lE_j\). On the forward neighbor use
\[
 E_{j+1}g_j=E_{j+1} E_j g_{j+1}^{-1}
\]
and commute \(g_{j+1}^{-1}\) past \(d_j\) and \(F\). On the backward neighbor use \(E_{j-1}g_jg_{j-1}=E_{j-1}E_j\). This proves the claim, including the two ends. The long generators therefore act on the span of \(d_j F K\) by the ordinary Hecke coset rule. The endpoint preserves it because
\[
 AF=LF,\quad Ag_1 F=\alpha(g_1+\nu)F,\quad
 Fg_1 F=k F,\qquad k=\frac{\nu}{\mu}(a^{-1}+L^{-1}).
\]
The second identity follows from the four-edge full twist and \(E_1 F=0\). Both \(A,F\) commute with the tail. To span the two-sided ideal write \(bF=\sum_i d_i h_i F=\sum_i d_i F h_i\) with \(h_i\in K\), then expand each \(F(h_i b')\) by the reversed column calculation. This needs no division by \(\tau_0\). The same reductions show annihilation between the grid and the ideal generated by the long cups.

The map \(x\mapsto F x F\), computed on positive Hecke lifts, is a \(K\)-bimodule contraction to \(K F\) with values \(\tau_0 F\) and \(k F\) on \(1,T_1\). Indeed all ordinary Hecke reductions between the cups are valid by the column calculation. The two parabolic double cosets give \(H=K+KT_1K\). Since \(\Pi(J)=1\), \(\Pi(JT_1)=-\nu\), these are exactly the two values of \(f(x)F\). This proves the stated product on the spanning words.

For the standard symmetrizing trace \(\tr(T_y)=[y=1]\), one has \(\tr(T_y T_z^*)=[y=z]\) by the Hecke length rule. For \(y\in S_{n-1}\),
\(\tr(T_y^*d_j^*d_i)=[d_j y=d_i]=[i=j][y=1]\)
by length additivity in the parabolic decomposition. This proves
\(\Pi(d_j^*d_i)=\delta_{ij}\). Also \(\Pi(xZ)=\Pi(Zx)\) by the trace and \(K\)-centrality. Thus \(G\) represents right multiplication by \(Z\) in the right \(K\)-basis \(d_i\).

It remains to justify independence, particularly when \(\eta=0\). On the free right \(K\)-module \(H\) let \(g_i\) act by left multiplication by \(T_i\), \(E_i=0\) for \(i>0\), and define
\[
 D(x)=\Pi((L-\alpha J)x)\ \in K\subset H,\qquad
 A=\alpha\,\mathrm{id}+D,\qquad F=\eta D .
\]
Writing \(U\) for left multiplication by \(T_1\), one has
\(D^2=(L-\alpha)D,\ DUD=\alpha\nu D\). Consequently \(A^{-1}=a\,\mathrm{id}-(a/L)D\). Substitution gives the local relations and \(FUF=kF\). The four-braid difference is
\(\alpha[D,U^2]+\alpha\nu[D,U]=0\), and \(AUAU D=\alpha A U(U+\nu)D=\alpha L D\). Tail commutation follows from \(K\)-bilinearity. This is a representation of all the defining relations.

Since \(F(x)=f(x)\) in this representation and \(f\) is
\(K\)-bilinear, \(d_i T_y F d_j^*\) sends \(d_k\) to
\(d_i T_y G_{jk}\). Thus the grid acts by \(M\mapsto MG\). Generically \(G\) is invertible since \(L\) is independent of \(J\), so all grid words are generically independent. Over the integral ring used in Lemma~\ref{ns:cyclo}, add any lifts of the free quotient basis. The union spans and is generically independent, so is a basis over the ring. Its specialization remains a basis even when this particular column representation loses rank.
\end{proof}

\smallskip\noindent\textbf{The endpoint test.}
Assume \eqref{ns:hecke}, so \(K,H\) are split semisimple.
The matrix \(G\) is invertible precisely when right multiplication by
\(\eta(L-a^{-1}J)\) is bijective. In the regular module the eigenvalues of
\(J\) are \(v^{-2c}\), where \(c\) is the column minus the row of the
box containing \(n\) in a standard tableau of size \(n\).
To check the normalization, put \(p=v^{-2}\), \(S_i=v^{-1}T_{n-i}\).
Then \((S_i-p)(S_i+1)=0\) and
\[
 J=p^{1-n}(S_{n-1}\cdots S_1)(S_1\cdots S_{n-1})
   =1+(p-1)L_n,\qquad
 L_n=\sum_{j<n}p^{j-n}S_{(j,n)} .
\]
Here \(S_{(j,n)}\) is the positive reduced lift in the \(S_i\).
The second equality follows from the expansion of \(J\) and
\(\ell((j,n))=2(n-j)-1\). Thus \(L_n\) is the additive Murphy element
of~\cite[Example~2.15]{Mathas}.
For generic parameters take the bipartitions \((\lambda,\varnothing)\)
in Hoefsmit's formulas~\cite[Theorems~10.1.5--10.1.6]{GP}, with
chain parameter \(p\) and independent endpoint parameter \(b\).
The endpoint generator acts by \(b\), so the last element in
those formulas is \(bp^{n-1}J\) and has eigenvalues
\(bp^{n-1}p^c\). These modules exhaust the generic type-\(A\)
simples, since they factor through the scalar endpoint quotient
and their squared dimensions sum to \(n!\). The characteristic
polynomial of right multiplication by \(J\) in the standard
basis has Laurent polynomial coefficients, so the spectrum
specializes with multiplicities.
The possible boxes are
precisely those addable to partitions of \(n-1\).
Every positive \(c=1,\ldots,n-1\) occurs by adding to the top row of \((c,1^{n-1-c})\), and transposition gives the negative values. A new diagonal box requires at least the three boxes of \((2,1)\). For \(n\ge4\) add \((2,2)\) to \((n-2,1)\). This proves \eqref{ns:short} and Theorem~\ref{ns:main} for \(B\).

\subsection{Positive contractions and the exceptional line}\label{ns:weak}
We prove that adding only the four-braid to the printed presentation gives the same semisimplicity test in type \(B\). There is a local argument useful also for \(F_4\).
\begin{lemma}\label{ns:defect}
Consider nodes \(A,g,h\) in a \(4,3\) string. Give \(A\) parameters \(a,L\), with cup \(F\), and \(g,h\) parameters \(v,l\), with cups \(e,f\). Impose the braids and only positive three-edge contractions. If \(D_0=efe-e\ne0\), then
\[
                    l=-\nu,\qquad vl\in\{a^2,a^{-2}\}.
\]
\end{lemma}
\begin{proof}
The identity \(fe=g^{-1}h^{-1}e\) in Lemma~\ref{ns:cyclo} used only positive contractions. Hence \(h e f=g^{-1} f\) by swapping \(g,h\), so
\[
 hD_0=g^{-1}fe-he=h^{-1}e+\nu fe-\nu efe-he=-\nu D_0 .
\]
Also \(gD_0=lD_0\). The braid on \(D_0\) implies \(l=-\nu\), as both eigenvalues are nonzero. Thus \(eD_0=fD_0=\tau D_0\), \(\tau=l^{-2}\ne0\), and \(F D_0=0\). The four-edge relation gives \(g A D_0=v^{-1}(A+\mu)D_0\), since \(D_0\) lies in the image of \(e\). As \(A\) commutes with \(f\), compress by \(f\) using \(fgf=l^{-1}f\). This yields
\((vl-1)A D_0=\mu D_0\).
Here \(vl-1=-v^2\), and \(A\) satisfies its Hecke quadratic on \(D_0\). Testing the two roots \(a^{-1},-a\) gives the displayed constraint.
\end{proof}
If \(B\) fails the test, its cover fails by passage to a quotient. If \(B\) passes, the necessary parameter of Lemma~\ref{ns:defect} is excluded by \(w\notin\{a^{\pm2}v^{-2}\}\). Conjugation by the three-edge half twist interchanges the two cups. Conjugation by \(g_1\cdots g_{n-1}\) transports each consecutive long pair to the next. Hence all three-edge defects vanish. The skein then restores the inverse contractions, giving \(\BB^+(B_n)=B\) here. For \(n=2\) there are no three-edges. This completes Theorem~\ref{ns:main}.

\section{Two colors in type \texorpdfstring{\(F_4\)}{F4}}\label{ns:f4}
Use the chain \(0\!-\!1\!\stackrel{4}{-}\!2\!-\!3\). The data on the left pair are \((v,L)\) and on the right pair \((u,M)\). Put \(x=v^2,\ y=u^2\). The Hecke condition \(\mathcal P\) is the simultaneous nonvanishing of the following sixteen factors.
\begin{align*}
 &x+1,\ y+1,\ x+y,\ x^2+x+1,\ x^2-x+1,\ y^2+y+1,\ y^2-y+1,\\
 &x^2+y^2,\ x+y^2,\ x^2+y,\ xy+1,\ x^2y+1,\ xy^2+1,\\
 &x^2y^2+1,\ x^2y^2-xy+1,\ x^2-xy+y^2 .
\end{align*}
In the generators \(-v_i X_i\) modulo cups these are precisely the
nonconstant factors in McDonough and Pallikaros~\cite[pp.~656--657, (1)]{MP}.
The other two factors, \(2\) and \(3\), are units over \(\C\). Define
\[
 \mathcal D(v,u)=
 \{-v^{-3},-v^3,\ v^{-9}u^{6j},\ v^3u^{6j},\
 v^{-1}u^{\pm2},\ v^{-1}u^{\pm4}:j=-1,0,1\}.
\]
\begin{theorem}\label{ns:fmain}
Both \(\BB(F_4)\) and \(\BB^+(F_4)\) are semisimple precisely when
\[
             \mathcal P,\qquad L\notin\mathcal D(v,u),\qquad
                                  M\notin\mathcal D(u,v).
\]
The algebra with the full contractions is free of rank \(2880\) over the localized parameter ring.
\end{theorem}

\subsection{Mixed products}
We prove that the two color ideals annihilate one another, using
the enumeration in~\cite{Code}. Choose a shortest nonzero
\(E_s U E_t\), with \(s\in\{0,1\},\ t\in\{2,3\}\), allowing
braids, inverse braids and cups in \(U\). Any internal cup leaves a
shorter mixed product on one side. The skein relation now replaces
each inverse by a positive letter modulo zero terms. The quadratic
and the Coxeter word property reduce us to \(U=X_w\), in any reduced
expression. At length zero start with \(E_1E_2=0\). For a distant
pair use \(E_i=E_iE_jE_i\) with its odd neighbor \(j\), commuting
the opposite endpoint past \(E_i\). This first eliminates \((0,2)\)
and \((1,3)\), then \((0,3)\).

At positive length, discard any triple with a left descent equal or distant to \(s\), or a reduced prefix \(i s\) with \(i\) adjacent to \(s\). The first rule moves a letter to the outside. The second uses \(E_s X_i X_s=E_s E_i\) on a three-edge, and \(E_s X_i X_s=v_s^{-1}E_s X_i^{-1}\) on the four-edge. Apply the reversed rules at the right. For an odd left neighbor \(i\) and a reduced word \(i w'\), the identity
\[
 E_s X_i= E_s E_i X_s-m_s E_s+m_s E_s E_i
\]
forces a surviving triple \((i,s w',t)\) of the same length. Again apply the reversed rule on the right. The initial discard over the \(1152\) Weyl elements leaves the following words, with nodes written as digits.
\[
\begin{array}{c|l}
(s,t)&w\\ \hline
(0,2)&1,\ 1213,\ 12103210213\\
(0,3)&12,\ 12103212\\
(1,2)&0213\\
(1,3)&2,\ 0212,\ 02123210212
\end{array}
\]
The equal-length implications leave one triple after one pass and none after two. The computation in~\cite{Code} performs this enumeration by the integral reflection matrices and verifies the order and maximum length \(24\). Reversal proves the other orientation.

\subsection{A twelve-element column}
For the left color abbreviate \(a=X_0,b=X_1,c=X_2,d=X_3\), \(p=E_0,e=E_1\),
\(\mu=v-v^{-1},\ \nu=u-u^{-1},\ q=v^{-1},\ k=(\nu/\mu)(q+L^{-1})\).
On the left ideal generated by \(p\) the right tail acts through \(K=H(S_3)\) on \(c,d\), by mixed annihilation. Write \(V_i=W_i p\), \(i=0,\ldots,11\), with the following ordered words.
\[
 (\varnothing,1,01,21,201,121,321,3201,3121,23121,123121,0123121).
\]
We give the column reduction explicitly to justify spanning before using the generic representations. For each generator record the images of the \(V_i\)'s in index order. The first two rows are
\begin{align*}
 c:\ &V_0c,V_3,V_4,V_1-\nu V_3,V_2-\nu V_4,V_5c,
 V_6d,V_7d,V_9,V_8-\nu V_9,V_{10}d,V_{11}d,\\
 d:\ &V_0d,V_1d,V_2d,V_6,V_7,V_8,V_3-\nu V_6,V_4-\nu V_7,
 V_5-\nu V_8,V_9c,V_{10}c,V_{11}c .
\end{align*}
The entries follow from \(cdc=dcd\), \(bcbc=cbcb\), commutations and the Hecke quadratics. For example \(cbcd bcbp=cbcb dcbp=bcbc dcbp=bcb dcd bp=V_{10}d\), giving the entry for \(cV_{10}\). For the other generators the following recursions use only earlier entries.
\begin{align*}
 (eV_i)_{i=0}^5&=(V_2,LV_2,\tau_0 V_2,qV_2c^{-1},kV_2,LqV_2c^{-1}),\\
 (bV_i)_{i=0}^5&=(V_1,V_0-\mu V_1+\mu L V_2,LV_2,V_5,
 q(V_4+\nu V_2),V_3-\mu V_5+\mu L eV_3),\\
 (aV_i)_{i=0}^2&=(LV_0,V_2,V_1+\mu(V_0-V_2)),\qquad aV_i=caV_{i-2}\quad(i=3,4),\\
 aV_5&=q(b+\mu)a(V_4+\nu V_2)-\mu V_2c .
\end{align*}
For \(z=a,b,e,p\) set \(zV_i=dzV_{i-3}\) for \(i=6,7,8\). The remaining entries are
\begin{align*}
 (pV_i)_{i=0}^5&=(\tau_0V_0,V_0/L,V_0,V_0c/L,V_0c,
 kV_0+\mu qV_0c^{-1}-(\mu/L)V_0c),\\
 aV_9&=caV_8,\quad pV_9=cpV_8,\quad eV_9=q^2 V_2dc^{-1}d^{-1},\quad bV_9=V_{10},\\
 pV_{10}&=pe(aV_9+\mu V_9-\mu pV_9),\qquad pV_{11}=LpV_{10},\\
 aV_{10}&=V_{11},\quad aV_{11}=V_{10}-\mu V_{11}+\mu L pV_{10},\\
 bV_{10}&=V_9-\mu V_{10}+\mu L eV_9,\quad bV_{11}=abaV_9,\qquad
 eV_{10}=L eV_9,\quad eV_{11}=epV_9 .
\end{align*}
For the non-immediate reductions, \(V_2=ep\), \(bc e=q c^{-1}e\), \(e c b=q e c^{-1}\), and \(V_1=(a+\mu)V_2-\mu V_0\) give the first six columns using \(aba=bab\). In particular \(pV_5=pe c(V_2+\mu V_1-\mu L^{-1}V_0)\) by \(pb=pe a^{-1}\). For the remaining nontrivial entries,
\[
\begin{aligned}
 aV_5&=abc\big((a+\mu)V_2-\mu V_0\big)
      =(b+\mu)a\,bcV_2-\mu V_2c,\\
 eV_9&=ecbdcbp=qec^{-1}dcbp=qedcd^{-1}bp
      =q^2 V_2 dc^{-1}d^{-1}.
\end{aligned}
\]
Here \(bcV_2=q c^{-1} V_2\) and \(c^{-1}dc=dcd^{-1}\). For \(pV_{10}\) use \(pb=pe a^{-1}\) again. Thus the displayed column is stable. Reversing words now shows that \(W_i h p W_j^*\), for the six standard tail words \(h\), span the ideal. One expands first the left column and then the right row, using commutation of \(p\) with the tail. No loop inverse is needed.

\subsection{Independence and exact determinants}
Over \(\mathbb Q(v,u,L)\) substitute into the displayed rules the three coefficient models
\[
 (c,d)=(u^{-1},u^{-1}),\quad (-u,-u),\quad
 \left(\begin{pmatrix}u^{-1}&1\\0&-u\end{pmatrix},
       \begin{pmatrix}-u&0\\1&u^{-1}\end{pmatrix}\right).
\]
In each model write \(\mathcal G\) for the block matrix with row \(i\) the first coefficient row of \(p W_i^*\) acting on this column. Thus its \(ij\)-entry is the compression coefficient of \(p W_i^* W_j p\). The following identities are over the rational function field. Write \(\Phi(z)\) for
\[
 (L-v^{-9}z^{-6})(L-v^3 z^{-6})^2
 (L+v^{-3})^4(L+v^3)^8(L-v^{-1}z^2)^9 .
\]
In the stated order the three determinants of \(\mu L\mathcal G\) are
\begin{align*}
 &\Phi(u),\qquad \Phi(-u^{-1}),\\
 &(L-v^{-9})^2(L-v^3)^4(L+v^{-3})^8(L+v^3)^{16}
       (L-v^{-1}u^4)^9(L-v^{-1}u^{-4})^9 .
\end{align*}
The calculation in~\cite{Code} constructs the matrices by the preceding recursions. It checks the defining identities, including the two inverse contractions on the active three-edge, with opposite cups zero, and that \(W_i V_0=V_i\). For each scaled matrix it verifies degree at most two in \(L\) entrywise and determinant one for the leading coefficient matrix. At the displayed roots it computes nullities by exact elimination over \(\mathbb Q(v,u)\). These are \(1,2,4,8,9\) for each scalar model and \(2,4,8,16,9,9\) for the last model. Nullity gives a lower bound for the order of a determinant zero by constant row and column changes over this field. The roots in each product are distinct over the generic field, and the sums exhaust \(24,24,48\). This proves the identities, which specialize even when factors merge. The nullities recorded here concern the generic points of the factors.

The formulas for \(pV_i\) put every such image in \(V_0K\). Hence the compression coefficients lie in \(K\), and in any of the three models a grid word \(W_i h p W_j^*\) acts by the block matrix with \(h\) at \((i,j)\) and zero elsewhere, multiplied on the right by \(\mathcal G\). Invertibility and faithfulness of the three tail models together prove generic independence of the \(864\) grid words. The opposite color acts there with zero cups. Reversing the diagram gives another \(864\) words, independent by the two sets of representations. Adding the \(1152\) Hecke lifts yields an integral spanning family generically independent, hence a free basis. The specialized product is the indicated matrix product with the compression matrix inserted. On \(\mathcal P\), the two three-strand coefficient algebras are semisimple, and the three models exhaust their simples. Indeed, a common
invariant line of the two displayed \(2\times2\) matrices would
give equal generator eigenvalues by the braid. Their product has
trace \(-1\) and determinant \(1\), so \(u^2\) would be a primitive
cube root, excluded by \(\mathcal P\). The two distinct characters
and this two-dimensional simple have squared dimensions summing to six. Lemma~\ref{lem:matrix-ideal} gives the test for the full algebra. For the positive version a surviving defect on the left would force \(vL=u^{\pm2}\) by Lemma~\ref{ns:defect}, already excluded by the two scalar determinants. The reversed argument handles the right color. This proves Theorem~\ref{ns:fmain}.

\section{The noncrystallographic diagram \texorpdfstring{\(H_3\)}{H3}}\label{ns:h3}
Use the chain with labels \(5,3\) in the order \(0,1,2\). Write
\(m=v-v^{-1}\ne0\), \(l=l_i\), \(\tau=1+(l-l^{-1})/m\) and
\([j]_v=(v^j-v^{-j})/(v-v^{-1})\).
\begin{theorem}\label{ns:h3main}
In type \(H_3\), each of the full presentation and the positive presentation of~\cite[Table~4]{Chen} is semisimple precisely when
\[
 P_{H_3}(v^2)=\prod_{h\in\{2,6,10\}}[h]^+_{v^2}\ne0,\qquad
 l\notin\{v^{d-1},-v^{1-d}:d\in S\},
\]
where \(S=\{-12,-4,-1,0,1,3,4\}\).

The full presentation is free of rank \(1045\) over \(\Z[l^{\pm1},m^{\pm1}]\), with \(v\) used only to split the quadratic.
\end{theorem}
The Hecke test uses the equal-parameter criterion \cite[(1.9)]{Sol}. Equivalently the excluded loops are \(1+[d-1]_v\). At \(v=1\) these Laurent polynomials give the labels \(d\). The nonzero ones agree with Liu and Luan \cite[Theorem 3.16]{LL} in the variable \(t=\delta^2\). The additional label zero comes from the bottom ideal.

\subsection{An integral normal basis}
We describe the presentations and the completion used in~\cite{Code}. Denote the full algebra by \(A\), put \(e=E_0,\ Q=E_0E_2\), and let \(\bar A=A/AQA\). Use letters \(0,1,2\) for the braids and \(3,4,5\) for the cups at the respective nodes. Order words first by length, then by number of braid letters, then lexicographically. This is a well-founded order compatible with concatenation.

At an odd edge with braid generators \(a,b\), cups \(p,f\), and braid length \(2h+1\), use the braid, all positive contractions, and
\[
 pfp=p,\qquad (ab)^h p=fp,\qquad p(ba)^h=pf
\]
in both orientations. These hold in the full presentation. Indeed \(f=(ab)^h p(ab)^{-h}\) by conjugation and \(p(ab)^{-h}p=p\) by the inverse contraction. The positive one likewise gives \(p(ab)^h p=p\). Reversal gives the other equality. At each node include \(a^2=1-ma+mlp\), both scalar products and the cup square. Distant letters commute. The quotient calculation adds \(Q=0\).

The completion in~\cite{Code} starts with these identities and orients a new relation only if the leading coefficient is a signed monomial in \(l,m\). It generates candidates from ambiguities through length eleven. It then removes redundant leading words, normalizes the tails, checks all original and generated rules, verifies every inverse contraction and proves that there are no inclusion ambiguities left. The final overlap verification has no degree cutoff. In both runs every critical difference reduces to zero as a Laurent polynomial. The Diamond Lemma~\cite[Theorem~1.2]{Bergman} now gives the normal words as a free basis. The counts are
\[
\begin{array}{lrrrr}
\toprule
 &\text{generated rules}&\text{minimal rules}&\text{proper overlaps}&\text{basis size}\\
\midrule
 A&177&157&5725&1045\\
 \bar A&168&148&5109&1020\\
\bottomrule
\end{array}
\]
There are no normal words of length sixteen. The same bases
specialize at every parameter, including small orders.

\subsection{The bottom layer}
For \(0\le i<5\) let \(w_i\) be the alternating positive word on \(0,1\) of length \(i\) ending in \(1\), with \(w_0=1\). The normal form calculation in~\cite{Code} reduces every normal word times \(Q\) into the span of five standard words and verifies that \(w_iQ\) give a unitriangular change up to Laurent units. By reversal the words \(w_i Q w_j^*\) span \(AQA\), and the free quotient of rank \(1020\) splits as a module.
Thus the kernel is projective of rank \(1045-1020=25\).
The \(25\) spanning words are a basis by localization at each
maximal ideal and remain so in every fiber. For any word \(z\) on \(0,1\), if \(eze=b_z e\), then
\[
 QzQ=E_2(eze)E_2=\tau b_z Q.
\]
Thus the matrix is \(\tau\) times the odd dihedral matrix for \(d=5\), in a positive row basis. Up to a Laurent unit its determinant is
\[
                        \tau^5(\tau-1)^4(\tau-1+[5]_v).
\]
The change to the inverse row is invertible by the alternating
word reduction in Section~\ref{ade:sec:odd}. At \(\tau=0\) the
entire \(25\)-dimensional ideal has zero multiplication.

\subsection{The remaining cup layer}
In \(\bar A\) put \(X=X_2,\ U=X_1X_2X_0X_1X_0X_1,\ Y=U^{-1}X_0U\).
Here \(U X_0 U^{-1}=X_2\) by the two odd braids. In particular \(X,Y\) commute with \(e\), since \(X_0\) commutes with \(E_2\). The normal form calculation in~\cite{Code} gives
\[
 XYe=YXe,\qquad X^2 e=e-mXe,\qquad Y^2e=e-mYe .
\]
The four vectors \(e,Xe,Ye,XYe\) are independent with unit pivots, and every \(e z e\) reduces in their span. They carry the coefficient algebra
\[
 K=\mathcal R[x,y]/(x^2+mx-1,y^2+my-1).
\]
Here \(\mathcal R=\Z[l^{\pm1},m^{\pm1}]\). We use \(h\mapsto h(X,Y)e\) as the coefficient space map. Multiplication of two such coefficient words introduces the scalar \(\tau\). At a Hecke-good point the four characters independently choose \(x,y\in\{v^{-1},-v\}\).

We specify the grid calculation to remove any choice of coset normalization. Model the fifteen reflection lines by the double transpositions in \(A_5\). Take the lexicographically first triple of double transpositions whose consecutive products have orders \(5,3\) and whose outer product has order \(2\). Starting at the first involution, visit the orbit by breadth-first conjugation, using nodes \(0,1,2\) in order. Denote the resulting fifteen positive braid words by \(b_i\), including the empty word. In the elimination in~\cite{Code}, the \(60\) vectors \(b_i h(X,Y)e\), \(h=1,x,y,xy\), give \(60\) Laurent-unit pivots. Their supports exhaust the \(60\) normal words appearing in \(\bar A e\). The reversed calculation gives the right row. Consequently the \(900\) words
\[
                    b_i h(X,Y)e b_j^*
\]
span the ideal. Expand the left column, then expand the right row and commute its coefficients past \(e\). Reversal preserves the coefficient space by the normal form calculation in~\cite{Code}. The cup-free quotient is the free Hecke algebra of rank \(120\).
As for the bottom ideal, its kernel is a module direct summand of
rank \(1020-120=900\). The \(900\) spanning words therefore form
a basis over the parameter ring.

Let \(G_{ij}\in K\) be defined by \(e b_i^* b_j e=G_{ij}(X,Y)e\).
The matrix product is that of Lemma~\ref{lem:matrix-ideal}.
For \(\epsilon,\eta\in\{+,-\}\) denote by \(G_{\epsilon\eta}\) the matrix
obtained by evaluating the two character values in order, with \(+\)
standing for \(v^{-1}\) and \(-\) for \(-v\). Put
\[
 D_{\epsilon\eta}=v^{a_{\epsilon\eta}}\bigl(l(v^2-1)\bigr)^{15}
                  \det G_{\epsilon\eta},\qquad
 a_{\epsilon\eta}=\begin{cases}26&\epsilon=\eta,\\30&\epsilon\ne\eta.\end{cases}
\]
The scaling factors are units on the quantum locus. We obtain the polynomial identities
\begin{align*}
 D_{++}&=(vl-1)^{10}(l^2-v^4)^4(v^3l+1)^6(l+v^5)^5(v^{13}l-1),\\
 D_{+-}=D_{-+}&=(l^2-1)^4(v^3l+1)^5(l-v^3)^5(v^5l-1)^6(l+v^5)^6,\\
 D_{--}&=(v^4l^2-1)^4(l+v)^{10}(l-v^3)^6(v^5l-1)^5(l+v^{13}).
\end{align*}
The calculation in~\cite{Code} reduces the \(225\) compressed words in the
preceding basis, evaluates the four characters and checks each identity
after clearing denominators over \(\QQ[v,l]\). Together with the bottom
layer these factors give exactly the labels of Theorem~\ref{ns:h3main},
including at intersections of singular curves. This proves the assertion
for the full presentation.

For the positive presentation, Theorem~\ref{h4:plus} below uses
only the \(5,3\) subdiagram to recover the inverse contractions.
It applies directly to \(H_3\), completing Theorem~\ref{ns:h3main}.

\section{Type \texorpdfstring{\(H_4\)}{H4}}
\label{sec:hfour}
\subsection{Algebra and main results}
Let \(W=W(H_4)\) with nodes \(0,1,2,3\) and consecutive labels \(5,3,3\).
Throughout this section \(R\) denotes the following parameter ring for \(H_4\).
\[
 R=\C[v^{\pm1},l^{\pm1},(v-v^{-1})^{-1}],
 \qquad m=v-v^{-1},\qquad \tau=1+(l-l^{-1})/m .
\]
We require \(m\ne0\) and allow \(\tau=0\).
Both presentations use the invertible braids \(X_i\), the cups \(E_i\),
the same-node relations of Section~\ref{sec:chen}, all Coxeter braid
relations and commutation of all letters at distant nodes.
For each ordered pair of adjacent nodes \(i,j\) with label \(2n+1\) and
each \(1\le k\le n\), the positive presentation \(A^+\) imposes
\eqref{chen:pos}, while the full presentation \(A\) imposes both
\eqref{chen:pos} and \eqref{chen:neg}. Word reversal is denoted by \( * \).
Our algebra is the full Coxeter-diagram model. The folded algebra in \cite{Liu,LL} has a different classical dimension and a different list of singular labels.

For \(d,k\in\Z\) put
\[
 [k]_v=\frac{v^k-v^{-k}}{v-v^{-1}},\qquad
 F_d=\tau-1-[d-1]_v
     =\frac{(l-v^{d-1})(l+v^{1-d})}{ml}.
\]
Define the following set and polynomial.
\begin{align*}
 S_H&=\{-44,-24,-16,-14,-12,-11,-9,-8,-4,-2,1,4,6,8,11,13,16\},\\
 P_4(q)&=\prod_{a\in\{2,12,20,30\}}[a]^+_q.
\end{align*}
\begin{theorem}\label{h4:main}
The map \(A^+\to A\) is an isomorphism over \(R\). The algebra is free of rank
\[
                     14400+60^2\cdot120+75^2=452025 .
\]
For complex \(v,l\ne0,\ v^2\ne1\), it is semisimple if and only if
\[
       \boxed{\displaystyle P_4(v^2)\ne0,\qquad
                 l\notin\{v^{d-1},-v^{1-d}:d\in S_H\}.}
\]
The test includes roots of unity and intersections of the displayed curves.
\end{theorem}

The proof gives more information. Denote by \(\HHf,\HHt\) the equal-parameter Hecke algebras of types \(H_4,H_3\), in generators \(x^2=1-mx\). The cup-free quotient is \(\HHf\). Let \(Q=E_0 E_2,\ I=AQA\), and \(J\) be the cup ideal in \(A/I\). In the bases below these two ideals are matrix spaces with associative product
\[
             U\star V=U G V .
\]
Write \(G_4\) for the scalar \(75\)-square compression matrix of \(I\), and \(G_1\) for the \(60\)-square compression matrix of \(J\) with entries in \(\HHt\). The subscripts denote the sizes of the underlying classical root sets. Use the inverse-row convention of Proposition~\ref{h4:prop:columnspan} for \(G_1\).

\begin{theorem}\label{h4:dets}
In the indicated bases the two determinants are
\begin{align}
 \det G_4 &= F_1^{82}F_4^{25}F_{-4}^{42}F_{-14},\label{h4:frameform}\\
 \Dg_1:=\det_R\big(G_1:\HHt^{60}\to\HHt^{60}\big)
            &=\prod_{d\in S_H} F_d^{a_d} .\label{h4:singleform}
\end{align}
Here \(\HHt^{60}\) is a column of copies of the regular module and \(G_1\) acts on the left. The exponents are
\[
\begin{array}{c|rrrrrrrrr}
 d &-44&-24&-16&-14&-12&-11&-9&-8&-4\\ \hline
 a_d&1&24&90&128&180&180&240&250&1266\\[2pt]
 \hline
 d &-2&1&4&6&8&11&13&16&\\ \hline
 a_d&880&1336&1105&528&510&240&180&62&
\end{array}
\]
In particular \(\sum a_d=7200\).
\end{theorem}

\smallskip\noindent\textbf{Organization.}
We first establish the two spanning bounds over the parameter ring. We compute the classical data directly and use parabolic monodromy to show that the bounds are sharp. The frame determinant is computed by exact polynomial arithmetic. For the single-cup determinant we work with its possible prime divisors before computing their multiplicities. Finally we address the omitted inverse relations in \(A^+\). The finite calculations in~\cite{Code} use exact arithmetic throughout.

\subsection{The frame column}\label{h4:sec:frame}
Throughout the construction of the basis we use \(A\). For an odd edge write \(a=X_i,b=X_j,p=E_i,q=E_j\), with label \(2n+1\). Setting \(C=ab\), we have \(q=C^n p C^{-n}\) and \(p C^{\pm n}p=p\) by the two contractions. Consequently
\begin{equation}\label{h4:oddrules}
                   p q p=p,\qquad C^n p=q p,\qquad p(ba)^n=p q .
\end{equation}
These formulas and their reversals hold over the Laurent ring. On the three-edge we will also use \(b p q=a^{-1}q\), which follows from \(p q=b^{-1}a^{-1}q\) by conjugacy and \eqref{chen:pos}.

\begin{proposition}\label{h4:framebound}
The left ideal \(A Q\) has a spanning list \(w_iQ\), \(1\le i\le75\), containing \(Q\). The \(5625\) words \(w_i Q w_j^*\) span \(I\). For each pair of indices \(Qw_i^*w_jQ\) is a scalar multiple of \(Q\).
\end{proposition}
\begin{proof}
We describe the word reductions of~\cite{Code}, so that one can check the upper bound without assuming either a faithful representation or confluence of a global rewriting system. Use letters \(0,\ldots,3\) for the \(X_i\), \(4,\ldots,7\) for the \(E_i\). Order words by length, then by the number of braid letters, then lexicographically, shorter or smaller first. This order is compatible with concatenation. All calculations are in \(\Z[l^{\pm1},m^{\pm1}]\). Inverses are removed using the skein relation.

First restrict to the nodes \(0,1,2\). The five words
\[
                   1,\quad X_1,\quad E_1,\quad X_0 X_1,\quad X_0 E_1
\]
applied to \(Q\) are closed under the six letters on these nodes. The verification in~\cite{Code} uses the \(H_3\) reductions of Section~\ref{ns:h3}. On the three nodes start from the local rules, including \(X_i^2=1-m X_i+ml E_i\), the braids, distant commutations, \eqref{chen:pos} and \eqref{h4:oddrules}. For overlapping or included leading words, reduce the difference of the two substitutions and orient it by its largest word, using a signed Laurent monomial pivot. The search through length eleven produces 177 rules, of which 157 are retained after eliminating redundant leading words. Every resulting identity is a consequence of the initial ones. Each of the 30 left multiplications of the five listed words followed by \(Q\) is reduced to that list. In this calculation only, the three cup letters are numbered \(3,4,5\), and are translated back before the next step.

For four nodes a module rule \(u\to\sum c_z z\) means \(uQ=\sum c_z zQ\). It can be applied at the right end, with an arbitrary prefix. Initialize these rules by the preceding five-word computation. For search degrees \(D=2,\ldots,10\), perform the following operations.
\begin{enumerate}
\item Enumerate suffix-normal words by prepending a letter, starting with the empty word. For each such word \(w\) and each defining or derived relation \(r\) in the initial list, with \(\max\{\ell(u):u\in\operatorname{supp}(r)\}+\ell(w)\le D\), reduce \(r w\) by the current module rules.
\item If the result has a leading coefficient \(\pm l^a m^b\), orient it and add the corresponding rule. If an old leading word acquires a reducible proper suffix, remove its rule and reduce its identity again. Iterate until no rule is added at this degree.
\end{enumerate}
The relations used at this stage are the same local ones and the indicated three-edge consequences. The verification in~\cite{Code} checks that every rule decreases the word order. Ignoring a nonunit pivot cannot invalidate a spanning proof.
The final \(526\) rules leave \(75\) suffix-normal words of length
at most nine. The reduction of all \(8\cdot75\) generator images
proves closure and hence spanning by induction. All \(75^2\)
compressions reduce to scalar multiples of \(Q\). Reversal gives
the right row. Expand \(aQ\) and then \(Qb\) in \(aQb\) to obtain
the two-sided bound without inverting the loop.

As a separate check, form the eight action matrices on a free
module with the listed words as formal basis. The computation verifies
the defining relations, including both orientations of the inverse
contractions, using \(X_i^{-1}=X_i+m-mE_i\). It also recovers every
listed column and every compression by direct matrix action on the
vector for \(Q\). The spanning proof uses the derivation of the
rules. Independence of the full list of algebra words will follow
from the dimension lower bound in Section~\ref{h4:sec:basis}.
\end{proof}

\subsection{The single-cup column}\label{h4:sec:singlecolumn}

Number the nodes \(0,1,2,3\) in the order \(5,3,3\) of the successive bonds.
In this section work in \(\bar A=A/I\), where \(I\) is generated by \(E_0E_2\).
Conjugation by \(X_2X_3\) takes this product to \(E_0E_3\), and then
conjugation by \((X_0X_1)^2\) gives \(E_1E_3\). Thus all products of
distinct distant cups vanish here. Put \(e=E_0\) and \(J=\bar A e\bar A\).

\subsubsection{The coefficients at a simple cup}
Define
\[
 T_0=1,\qquad T_1=(X_0X_1)^2,\qquad
 T_2=X_1X_2 T_1,\qquad T_3=X_2 X_3 T_2.
\]
If \(i,k\) have bond \(2h+1\), the rank-two identities
\((X_iX_k)^h E_i=E_k E_i\) and \(E_i E_k E_i=E_i\)
follow from the two odd contractions and the braid, as in \eqref{h4:oddrules}.
In particular
\begin{equation}\label{h4:eq:pathcup}
 E_i=T_i e T_i^{-1},\qquad E_k E_i=T_k e T_i^{-1}
 \quad(|k-i|=1).
\end{equation}
For \(k=i+1\), the first formula follows by braid conjugation along
the path and the forward product follows from \eqref{h4:oddrules}.
Thus
\(E_iT_k e=E_iE_k T_i e=E_iE_k E_i T_i=T_i e\).
Multiplying by \(T_k^{-1}\) on the right gives the reverse product.
Useful consequences are
\[
 E_k T_i e=T_k e,\qquad e T_k^{-1} E_i=e T_i^{-1}\quad(|k-i|=1),
 \qquad e T_i^*=e T_i^{-1},
\]
where \( * \) reverses words. The last assertion follows from the two
descriptions of \(T_i e\) and \(e T_i^{-1}\) as products of consecutive cups.

Let \(H=\HHt\) be the Hecke algebra on \(C,D,Y\), with bond lengths
\(3,5,2\) for \((C,D),(D,Y),(C,Y)\), respectively, and quadratics
\(z^2=1-mz\). We lift these generators to \(\bar A\) by
\[
 C=X_2,\qquad D=X_3,\qquad Y=T_2^{-1} X_0 T_2 .
\]
Each commutes with \(e\). In fact all distant loops
\(T_i^{-1} X_k T_i\), \(|i-k|>1\), occur in this list. The six loops have the following values in lexicographic order
\[
 \begin{array}{c|cccccc}
 (i,k)&(0,2)&(0,3)&(1,3)&(2,0)&(3,0)&(3,1)\\ \hline
 &C&D&D&Y&Y&D .
 \end{array}
\]
For the last entry use \(X_1(X_2 X_3 X_1 X_2)=(X_2 X_3 X_1 X_2)X_3\).
The first two and the last two entries thus supply the three- and
five-braids, respectively. The quadratics hold on \(e\) by distant
annihilation. For the commutation put \(a=X_0,\ b=X_1,\ q=E_1,\ f=E_2\).
Then \(Y e=e q a f q e\) by the path identities, and this word is
reversal invariant since \(a f=f a\). On the three-edge,
\(C q f=b^{-1} f\) and \(f q=b C q\). Therefore
\[
 C Y e=e C q f a q e=e b^{-1} f a q e=e b^{-1}a b C q e
       =e q a^{-1} C q e-mY e .
\]
For the last step expand \(b^{-1}=b+m-mq\), use \(e b a b=e q a^{-1}\)
from the five-edge and \(e b C q=e f q=0\). The result is invariant
under reversal since \(a^{-1} C=C a^{-1}\), proving \((CY-YC)e=0\).
These are all relations needed in the coefficient algebra. Thus for
\(c\in H\) the notation \(c e=e c\) makes sense independently of a
choice of lift of \(c\). There is no claim that \(e\) is idempotent.
The reversal sends \(c e\) to \(c^* e\), with \(c^*\) given by reversing
the Hecke words. For \(Y\) this follows by reversing \(e T_2^{-1} X_0 T_2\)
and using \(eT_2^*=eT_2^{-1}\) and its inverse counterpart.

\subsubsection{One finite group calculation}

Let \(W=W(H_4)\), write \(s_i\) for its simple reflections, and write
\(w(i)\) for the image of the simple root \emph{line} \(i\).
A pair \((w,i)\) labels \(X_w E_i\), where \(X_w\) denotes a positive
reduced lift. A triple \((j,w,i)\) labels \(E_j X_w E_i\).
The following moves only use the Coxeter group. A mark means that
a state can be disposed of by a shorter word. The precise induction
justifying this terminology is given below.

\begin{enumerate}
\item For each right descent \(k\) of \(w\), mark the state if \(k=i\)
or if \(k\) is distant from \(i\).
\item For an adjacent right descent \(k\) with bond \(2h+1\), mark the
state if \(w\) has a reduced alternating suffix of length \(h+1\) on
\(i,k\) ending in \(k\). If it has such a suffix of length \(h\), set
\(w'=w(s_k s_i)^h\). Mark the state if \(\ell(w')<\ell(w)\).
Otherwise link it to the state having \(w',k\) in place of \(w,i\).
Here \(\ell(w')\le\ell(w)\) by cancellation of the suffix, and
\(w'(k)=w(i)\).
\item For triples also apply these rules at the left, by replacing
\((j,w,i)\) with \((i,w^{-1},j)\) for the test and reversing the output.
Mark all triples with \(w=1\) as base cases.
\item Repeatedly mark every state linked to a marked one. On the
unmarked set take the connected components of the remaining links.
\end{enumerate}

The enumeration in~\cite{Code} uses signed root
permutations over \(\Z[(1+\sqrt{5})/2]\), as in Section~\ref{h4:sec:classical}.
Test for a suffix of length \(a\) by right multiplication by
the alternating word of length \(a\) starting with \(k\), checking
that length drops by exactly \(a\). Among \(230400\) triples and
\(57600\) pairs, propagation leaves two triples and \(182\) pairs.
The two surviving triples are \((0,s_1,0)\) and \((1,s_0,1)\).
The surviving links for pairs are bidirectional. The counts of
components of sizes \(1,2,3,4\) are \(8,8,18,26\), respectively.
Their 60 line labels \(w(i)\) are distinct. Choose one representative
\((w_\beta,i_\beta)\) per component and put
\[
 B_\beta=X_{w_\beta}T_{i_\beta},\qquad
 d_\beta=\ell(w_\beta).
\]
These lengths are minimal among all pairs giving the same line.
Their maximum is 22. For simple lines one takes \(B_i=T_i\).
For definiteness, one may compute a word for \(w\) recursively
by deleting its least right descent, and choose the least
\((\text{word},i)\) lexicographically in each component.

\begin{proposition}\label{h4:prop:columnspan}
For any signed braid word \(U\) on these nodes,
\[
 E_j U E_i\in T_j H e T_i^{-1}.
\]
The single-cup ideal \(J\) is spanned by
\[
 B_\beta c e B_\gamma^{-1},
 \qquad \beta,\gamma\text{ root lines},\qquad
 c\text{ a standard Hecke word in }H.
\]
In particular at most \(60^2\cdot120\) words are required.
\end{proposition}

\begin{proof}
We prove the first assertion by induction on the length \(n\) of \(U\).
At length zero the values are \(\tau\) times a diagonal cup, the
adjacent product in \eqref{h4:eq:pathcup}, or zero. In an intervening word,
an internal cup splits the problem into two strictly shorter compressions.
If \(E_j U_1 E_k=T_j c e T_k^{-1}\), then
\[
 E_j U_1 E_k U_2 E_i
   =T_j c T_k^{-1}(E_k U_2 E_i).
\]
This step requires no division by \(\tau\). Expand negative letters
one at a time using \(X_a^{-1}=X_a+m-m E_a\). The scalar and cup
corrections are covered by the shorter-length induction. The term
of unchanged length has one fewer negative letter. The Coxeter
word property and
\(X_a^2=1-m X_a+ml E_a\) dispose of nonreduced words.

Now use the moves on a triple of length \(n\). A descent equal to an
endpoint is absorbed for a scalar \(l\), and a distant descent moves
out as a loop in \(H\). For the alternating suffix write
\((X_i X_k)^h=P Q\), with \(Q\) the suffix of length \(a=h\) or \(h+1\).
Then
\begin{equation}\label{h4:eq:switch}
 X_u Q E_i=X_u P^{-1} E_k E_i .
\end{equation}
With \(E_j\) on the left, compress \(E_j X_u P^{-1} E_k\) and then
use \(e T_k^{-1} E_i=e T_i^{-1}\).
The new intervening length is \(n+2h-2a\). For \(a=h+1\) this shortens.
For \(a=h\) the leading term is the one for \(w',k\) in the rule above,
after making signs positive. All correction terms involve strictly
shorter compressions. A nonreduced word at this stage shortens as well.
The reflected argument works at the left. The two surviving triples
are exactly the positive one-letter contractions on the five-edge, both scalar \(l^{-1}\).
Propagation of the moves now proves the induction at length \(n\).

For columns we prove by a second induction that a signed word of length
\(n\) satisfies
\[
 U E_i\in\sum_{d_\beta\le n} B_\beta H e T_i^{-1}.
\]
The zero-length cases are immediate. An internal cup is handled by first
expanding \(U_1 E_k\) by the column induction and then using the
compression just proved for \(E_k U_2 E_i\). Thus changes of sign
and reductions of nonreduced words have the same lower-length property.
The right-end moves, including \eqref{h4:eq:switch}, apply verbatim.
Every marked state reduces by induction. Within an unmarked component
one follows the links to the chosen representative, whose column is
\(B_\beta e T_{i_\beta}^{-1}\). This completes the induction.

By reversal the rows starting at \(e\) are spanned by \(c e B_\beta^*\).
One can replace these by \(c e B_\beta^{-1}\).
Indeed \(e T_{i_\beta}^*=e T_{i_\beta}^{-1}\). Changing the signs
in the remaining \(d_\beta\) letters gives the inverse row plus
rows of strictly smaller length by the reversed induction.
Ordering by \(d_\beta\) makes this a unitriangular change over \(H\).
In \(UeV\) first expand \(Ue\), then commute its coefficients past
\(e\) and expand the resulting row. This proves the spanning assertion.
\end{proof}

Once the generic dimension and the frame bound give equality in
the spanning count, the grid is a basis over the parameter domain,
by generic independence. The multiplication is then \(M G N\) with
\(G\) over \(H\) determined by
\(e B_\beta^{-1} B_\gamma e=G_{\beta\gamma}e\). This description follows
from the compression rule itself and specializes without a loop inverse.

\subsubsection{The limit at an infinite loop}
\begin{lemma}\label{h4:lem:singleloop}
Over the fraction field of a discrete valuation ring with nonzero \(m\) in its maximal ideal,
\(l\) a unit and \(l-l^{-1}\) a unit, the matrix \(\tau^{-1}G\)
is integral and reduces to the identity.
\end{lemma}
\begin{proof}
Use the standard Hecke basis for the coefficient lattice and let
\(\mathcal O\) denote the valuation ring. In the compression induction,
for a signed braid \(U\) of group image \(w\), one can choose the
coefficient of \(E_j U E_i\) in the lattice
\[
 m^{-[w(i)=j]} H_{\mathcal O}.
\]
The base cases have this property since \(m\tau\) is a unit.
All endpoint moves preserve the alignment condition, including
\eqref{h4:eq:switch}, because the replacement sends the new right line
to the old target. Equivalently the group image of \(P Q\) sends
\(i\) to \(k\). Distant loop factors have integral coefficients.
Expand one negative letter at a time. Retain the term of the
same length and apply the shorter-length induction to each correction,
allowing any remaining signs. A deleted square preserves the group image. The extra terms with no cup have a factor \(m\), which cancels a possible simple pole. For a cup correction at \(a\), the multiplier is \(-m\) or \(ml\). If either shorter coefficient is integral, their product lies in \(m^{-1}H_{\mathcal O}\), and the multiplier makes the result integral. A remaining pole therefore requires both shorter coefficients to have poles. This requires the right subword to send \(i\) to \(a\) and the left subword to send \(a\) to \(j\). The original braid word also sends \(i\) to \(j\), since \(s_a\) and \(s_a^2\) fix line \(a\). After multiplication by \(m\) this term has at most the one permitted pole. Left switches obey the same test by reversal, and equal-length links transport the leading coefficient without changing alignment. This proves the estimate. Now the
group image of \(B_\beta\) sends the first line to \(\beta\).
Consequently the off-diagonal entries of \(G\) are integral while
its diagonal entries are exactly \(\tau\).
\end{proof}

\subsection{The full classical algebra in type \texorpdfstring{\(H_4\)}{H4}}
\label{h4:sec:classical}
The classical calculation supplies both a lower bound and the
multiplicities of the quantum factors. In the folded algebra of Liu~\cite[(2.17)]{Liu},
the additional relation makes the central involution of the perpendicular
\(H_3\) act trivially on the corresponding cup. That algebra has
rank \(236025\)~\cite[Theorem~1.2 and Remark~4.5]{Liu}.
Liu also records the rank \(452025\) upon omitting this relation
\cite[Remark~5.4]{Liu}. We retain the full stabilizer.
For an invertible loop parameter, the Brauer--Chen presentation
with all reflection coefficients one has this latter rank by
Andreou~\cite[Definitions~3.1--3.2, Corollary~7.10 and
Section~8.2, row \(G_{30}\)]{Andreou}.
We work over \(\C[t]\) and prove the rank and semisimplicity
assertions also at \(t=0\).

Recall \(W=W(H_4)\), with labels \(5,3,3\) on the chain \(0,1,2,3\). Let \(\mathcal X\) be its 60 root lines, \(s_i\) the reflection of line \(i\) (simple or otherwise). For nonorthogonal distinct lines \(i,j\) write \(u_{ij}\) for the unique reflection taking \(j\) to \(i\). Let \(B\) be generated over \(\C[t]\) by \(W\) and \(e_i\), \(i\in\mathcal X\), with
\[
 w e_i w^{-1}=e_{wi},\quad s_i e_i=e_i,\quad e_i^2=t e_i,\qquad
 e_i e_j=\begin{cases}
 e_j e_i & (i\perp j),\\
 u_{ij}e_j & (i\ne j,\ i\not\perp j).
 \end{cases}
\]
Denote the fiber by \(B_t\). Equivalently our label set is given by
\begin{align*}
 S_+&=\{-44,-16,-14,-11,-8,-4,1,4,8,11,13,16\},\\
 S_H&=S_+\cup\{-24,-12,-9,-2,6\}.
\end{align*}
\begin{theorem}\label{h4:classicalH4}
The algebra \(B\) is free of rank \(14400+60^2\cdot120+75^2=452025\). For every \(t\in\C\), \(B_t\) is semisimple if and only if \(t\notin S_H\).
\end{theorem}

\subsubsection{Finite root and group calculations}
We specify how to reproduce the group data used in the proof. The enumeration in~\cite{Code} uses the standard geometric reflection matrices on simple roots of norm one, with adjacent inner products \(-\cos(\pi/d)\). Their entries for \(H_4\) lie in \(\Z[\varphi]\), \(\varphi^2=\varphi+1\). Close the eight signed simple roots under the simple reflections. Each element of \(W\) is represented by a permutation of the 120 signed roots. Breadth-first closure gives 14400 elements. Conjugation gives one class of 60 reflections. For each line the 60 reflections fix it setwise in 16 cases, and send it once to each of its 44 distinct nonorthogonal neighbors. The other 15 lines are perpendicular.

\begin{proposition}\label{h4:classicallocal}
It suffices to use the group and the four simple cups. Impose the local square and absorption on both sides, distant commutations, and on each ordered simple odd edge of length \(2n+1\), with \(a=s_i,b=s_j,p=e_i,f=e_j\), impose
\[
 (ab)^n p (ab)^{-n}=f,\qquad (ab)^n p=fp,\qquad p b p=p.
\]
\end{proposition}
\begin{proof}
Starting at the first simple line, track pairs \((i,w)\) with \(w\) carrying the first line to simple line \(i\). A step left multiplies by \(s_i\) or a distant simple reflection, leaving the index unchanged, or by \((s_i s_j)^n\), moving to an odd neighbor \(j\). Closure~\cite{Code} gives \(960=4\cdot240\) pairs, the entire set by orbit-stabilizer. Each step respects cup conjugation. Thus defining all cups by conjugation is unambiguous, since the whole stabilizer is reached. The unordered pairs are exhausted by four disjoint orbits with representatives
\[
 (0,2),\quad(1,2),\quad(0,1),\quad(0,s_1(0)),
 \qquad\text{sizes }450,600,360,360 .
\]
For adjacent simple lines, \((ab)^n a\) is the reflection taking \(i\) to \(j\), so the stated product follows. In the last orbit \(p(bpb)=pb=b(bpb)\). The reversed product follows as well. These checks give the global relations. Conversely the local ones are immediate from the global products and conjugation.
\end{proof}

\subsubsection{The ideal of perpendicular pairs}
Call a set of four mutually orthogonal lines a frame. Each perpendicular pair \(a,b\) extends uniquely to one, by adjoining its two common perpendicular lines. There are 75 frames, transitively permuted. Put \(P=e_a e_b\). Whenever \(z\) is distinct and nonorthogonal to both, \(e_z P=u_{za}P=u_{zb}P\). Thus \(s_a,s_b\) and the elements \(u_{zb}u_{za}\) fix \(P\) by left multiplication. For a single pair the calculation in~\cite{Code} closes these generators, checks that they preserve its frame, finds order \(192=14400/75\), and checks transitivity on the six pairs of that frame. This suffices by the pair orbit computation. By reversal the same stabilizer fixes \(P\) on the right. In particular the product is independent of the chosen pair in its frame \(F\). Write it \(P_F\).

If \(i\in F\), \(e_iP_F=tP_F\). Otherwise choose \(j\in F\) nonorthogonal to \(i\), obtaining \(e_iP_F=u_{ij}P_F\). Moving groups past cups therefore shows that the pair ideal has a spanning grid of \(75^2\) elements \(wP_F\) indexed by target and source frames \(wF,F\). To evaluate it, let \(W\) permute the frames and let \(e_i\) act on a frame \(F\) by \(tF\) in the first case and \(u_{ij}F\) in the second. The calculation in~\cite{Code} checks independence of \(j\), the group covariance for the four generators, absorption, the square, and every ordered cup product on each frame. Each column is stored as an exponent of \(t\) and a target frame, with no division by \(t\).

In this representation \(P_F\) has only row \(F\). Collecting these rows gives
\[
 G_{\rm fr}=t^2 I+tA+(J-I-A),
\]
where \(J\) has all entries one, \(A\) is symmetric of valency 18, and \(A_{FF'}=1\) exactly for coefficient \(t\). The computation in~\cite{Code} verifies the annihilator \((A+5I)(A+2I)(A-3I)(A-18I)=0\) and obtains multiplicities \(25,8,41,1\) in that order by traces of the Lagrange projectors. Consequently
\[
 \det G_{\rm fr}=(t-1)^{82}(t-4)^{25}(t+4)^{42}(t+14).
\]
This agrees with \cite[Theorem 3.18]{LL}. The grid is independent over \(\C[t]\) by generic invertibility. Its product is \(U G_{\rm fr} V\), by the faithful generic calculation and polynomial descent.

\subsubsection{The one-cup quotient}
Modulo the pair ideal every word reduces to a group element or \(w e_i\). Let \(N\) stabilize the first line, \(K=N/\langle s_0\rangle\), and \(g_i\) carry the first line to \(i\). There are at most \(60^2|K|\) one-cup words, with \(|K|=120\). Define the matrix \(G\) over \(\C[t]K\) by
\[
 G_{ii}=t,\qquad G_{ij}=0\ (i\perp j),\qquad
 G_{ij}=[g_i^{-1}u_{ij}g_j]\quad(i\ne j,\ i\not\perp j).
\]
The bracket denotes the class in \(K\). For independence take the direct sum of the group algebra and the matrix space with product \(U G V\). The group acts on the left and right by ordinary multiplication by the monomial matrices \(P(w)_{wi,i}=[g_{wi}^{-1}w g_i]\). This is associative since \(G\) commutes with all \(P(w)\) by equivariance. Sending \(e_i\) to the ordinary diagonal matrix unit in the second summand satisfies the defining relations, with perpendicular products zero. Left multiplication by group elements reaches every grid entry with every group coefficient. This proves the claimed quotient basis. Lifting it and adding the frame grid proves freeness of \(B\) and gives the same ideal filtration in every fiber.

The action of \(N\) on the five frames through the first line, together with its determinant on the perpendicular three-space, has image \(A_5\times\{\pm1\}\) of size 120, as verified by the stabilizer enumeration in~\cite{Code}. The kernel is precisely \(\langle s_0\rangle\). Write \(\chi=(\epsilon,d)\) for a simple of \(K\), with \(\epsilon=+\) for trivial and \(-\) for nontrivial central character, and \(d=1,3,3',4,5\) for the \(A_5\) type. On \(V_\chi=\operatorname{Ind}_N^W\chi\) one has
\[
 G_\chi=(t-1-c_\chi)I+\rho_{V_\chi}(Z),\qquad
 Z=\sum_{s\ \mathrm{reflection}}s,\qquad
 c_\chi=\epsilon\,(15,-5,-5,0,3)_d .
\]
Indeed on a fixed fiber one reflection acts trivially and the 15 perpendicular reflections project to the double transpositions with negative perpendicular determinant. Their sum is scalar by centrality in \(K\), and its trace gives \(c_\chi\). All other entries follow from the unique transporter. This extends the class-sum calculation of \cite[eq.~(28)]{LL}.

The table records each root \(b\) of \(\det G_\chi\) with its multiplicity in parentheses. It also gives the exact nullity at \(t=b\), since the class sum is diagonalizable. Each row marked \(3,3'\) applies to each constituent separately.
\[
\begin{array}{cc|rrrr}
\toprule
 \epsilon&d&&\multicolumn{2}{c}{b\;(\text{multiplicity})}&\\\midrule
 +&1&-44\,(1)&-4\,(18)&1\,(16)&4\,(25)\\
 +&3,3'&-4\,(130)&8\,(25)&11\,(16)&16\,(9)\\
 +&4&-14\,(16)&-11\,(25)&1\,(174)&13\,(25)\\
 +&5&-16\,(18)&-11\,(16)&-8\,(50)&4\,(216)\\\midrule
 -&1&-4\,(36)&1\,(16)&16\,(8)&\\
 -&3,3'&-24\,(4)&-9\,(16)&-4\,(72)&6\,(88)\\
 -&4&-14\,(16)&-9\,(36)&1\,(152)&11\,(36)\\
 -&5&-12\,(36)&-2\,(176)&8\,(72)&13\,(16)\\
 \bottomrule
\end{array}
\]
Here are reproducible details of the integer computation. The eigenvalues of \(Z\) are rational algebraic integers, since they are 60 times a trace ratio at an involution, and are bounded in absolute value by 60. Computing the coefficients of \(Z^k\) on the 34 conjugacy classes uses only \(a_{k+1}(g)=\sum_s a_k(sg)\), starting at the identity. For each integer \(z\) from \(-60\) to \(60\), form the Lagrange projector at \(z\) on this set. If its coefficients are \(a(g)\), its induced trace is \(60\sum_{g\in N}a(g)\chi(g)\). For the two 3-dimensional simples together the sum character is rational. The multiplicities split equally by Galois conjugacy since \(z\) is rational. The root is \(1+c_\chi-z\). The calculation in~\cite{Code} checks integrality, nonnegativity and the sum \(60\dim\chi\) in each case, and compares all eight rows with the table. The table, the frame determinant and Lemma~\ref{lem:matrix-ideal} prove Theorem~\ref{h4:classicalH4}.

In particular, on the regular coefficient module the classical determinant is
\begin{equation}\label{h4:classdet}
 \det_{\C[t]}\big(G:(\C[t]K)^{60}\to(\C[t]K)^{60}\big)
             =\prod_{d\in S_H}(t-d)^{a_d}.
\end{equation}
The regular representation contains each irreducible with multiplicity its degree. Multiplying the nullity in each row by this degree, including each of the conjugate rows separately, gives precisely the table in Theorem~\ref{h4:dets}. For example the exponent at \(-24\) is \(2\cdot3\cdot4=24\). The determinant is monic since the coefficient of \(t\) is the identity.

\subsection{Sharpness and the global basis}\label{h4:sec:basis}
The preceding spanning computations use no generic independence. We now supply the reverse inequality. This step is needed because a spanning set that has the right size only on a special fiber need not be independent.
For a fixed complex \(t\) write \(O=\C[[h]]\), and set
\begin{equation}\label{h4:eq:Hfourarc}
 v=e^{-h},\qquad m=e^{-h}-e^h,\qquad l=e^{(1-t)h}.
\end{equation}
Then \(\tau\in O\), with constant term \(t\). We first take \(t\) transcendental over \(\mathbb Q\).
\subsubsection{Rigidity in the two odd dihedral subgroups}
We use the following rigidity argument over an algebraically closed
field. Suppose two irreducible triples of \(d\)-square matrices
each have product one and corresponding matrices are conjugate.
If the sum of the three centralizer dimensions exceeds \(d^2\),
the triples are equivalent. Indeed, on the \(d^2\)-dimensional space
of maps between the two modules let \(T_i\) act by left multiplication by the \(i\)-th
target matrix and right multiplication by the inverse source matrix.
If the triples are inequivalent, neither this space nor its dual has
a common fixed vector. The map
\[
 \bigoplus_{i=1}^3\operatorname{im}(1-T_i)\longrightarrow
 \operatorname{Hom}(V,V'),\qquad
 (a,b,c)\longmapsto a+T_1 b+T_1T_2 c
\]
is surjective. A functional annihilating its image is fixed by
\(T_1,T_2,T_3\) in succession, so the dual assertion makes it zero.
The kernel contains the
\(d^2\)-dimensional image of \(x\mapsto((1-T_i)x)_i\) by telescoping.
The sum of the three fixed-space dimensions is therefore at most \(d^2\).
By conjugacy these are precisely the individual centralizer dimensions,
a contradiction.

Consider the \(W\)-equivariant flat connection on the regular module
of \(B_t\) with horizontal equation
\[
 dF=\frac{h}{\pi\mathrm i}\sum_H(s_H-e_H)\frac{d\alpha_H}{\alpha_H}F .
\]
Here \(s_H\) is reflection in \(H=\ker\alpha_H\).
Flatness follows from \cite[Proposition~2.2]{HMarinFlat} with all reflection weights one. Its monodromy
is by left multiplication in \(B_t[[h]]\), including the endpoint
identification by \(W\). By~\cite[Theorem~2.9]{HMarinParabolic}
the restriction to a standard parabolic braid subgroup is equivalent
over \(\C((h))\) to the monodromy of the parabolic connection. A
simple braid is conjugate to \(s_i\exp(h(s_i-e_i))\)
by~\cite[Proposition~2.3]{HMarinParabolic}. In rank two the
parabolic residues use only the images of the rank-two Brauer algebra.
Indeed, the hyperplanes containing the parabolic flat give that
dihedral root system. A transporter between two distinct nonorthogonal lines is a
reflection whose normal is proportional to a sum or difference
of roots of equal length spanning the two lines. It belongs to the parabolic group
fixing the intersection of the corresponding hyperplanes. Thus
the rank-two products and residues involve only those
hyperplanes through the parabolic intersection.

Keep \(t\) transcendental as in \eqref{h4:eq:Hfourarc}.
Simultaneous conjugation preserves the defining identities. We can
therefore check them in the abstract parabolic Brauer algebra, on
each simple block when that algebra is split semisimple, and then
apply its representation on the restricted module. No injectivity
of the parabolic algebra map is needed. In odd dihedral type \(d=2n+1\)
the Brauer algebra has the group quotient and a single horizontal
matrix block of degree \(d\). Indeed all pairs of distinct lines are nonorthogonal and have a unique reflection transporter, and the line stabilizer modulo its own reflection is trivial. The one-cup construction in Section~\ref{h4:sec:classical} applies verbatim. The contraction matrix on its reflection
basis has diagonal \(t\) and all other entries one, so is generically
invertible. On the group quotient the rank-one calculation gives eigenvalues \(e^h,-e^{-h}\), so the monodromy has the Hecke quadratic and the reconstructed cups vanish. On the horizontal block
write \(A,B\) for the two braids, \(C=AB\) and \(\Delta=C^n A\).
The monodromy is absolutely irreducible over the generic series
field. Indeed the braid matrices specialize to the reflections, and
the reconstructed cups
\[
 \widehat E_i=1+(X_i-X_i^{-1})/m
\]
are integral with residues \(e_i\). To see the latter fact, the square
of the standard braid is a positive meridian, giving
\(X_i^2=1+2h(s_i-e_i)+O(h^2)\) by integration to first order.
The meridian winds once about its own hyperplane and zero times
about every other one. Thus \(X_i-X_i^{-1}=(X_i^2-1)X_i^{-1}\)
has linear term \(2h(1-e_i)\), since \(X_i(0)=s_i\) and
\(e_i s_i=e_i\). Now \(m=-2h+O(h^3)\) gives the claimed residue.
This computation holds on the full regular module as well.
The reductions on the horizontal block generate the full matrix
algebra, so the same holds generically by lifting a vector-space basis.
This argument applies also to the matrices in
\cite[Table~2]{Chen}, whose reductions give that same reflection
module. The braids permute the alternating columns and the cup
contractions have diagonal \(t\) and off-diagonal one.

For clarity, in the quantum column with indices \(0,\ldots,d-1\), the first generator acts by \(l\) on vector zero, sends odd \(j\) to \(j+1\), and sends positive even \(j\) to \(v_{j-1}-m v_j+m v_0\), where \(v_j\) now denotes a basis vector. The second acts by \(l\) on the last vector, sends the remaining even \(j\) to \(j+1\), and sends odd \(j\) to \(v_{j-1}-m v_j+ml v_{d-1}\). The symbolic calculation in~\cite{Code} checks the braids and both types of contraction, the characteristic polynomials of the generators and the limiting permutations for \(d=3,5\).

On both horizontal modules \(A,B\) have eigenvalues \(l,v^{-1},-v\) with
multiplicities \(1,n,n\), by the rank-one parabolic calculation for
monodromy and by the displayed column matrices for the other module.
In both cases \(\Delta^2=C^d\) is a scalar \(\lambda\). Since
\(\det C=l^2\), we have \((\lambda/l^2)^d=1\). Since
\(\lambda(0)=1\), this gives \(\lambda=l^2\). At \(h=0\), \(C\) is a
\(d\)-cycle on the reflections and \(\Delta\) a reflection of this
polygon. Hence \(C\) has all \(d\) roots of \(z^d=l^2\) once each,
and \(\Delta/l\) has multiplicities \(n+1,n\) for \(1,-1\).
Since \(\gcd(n,d)=1\), the two triples
\((C^{-n},\Delta,A^{-1})\) have the same individual conjugacy classes,
with centralizer dimension sum
\[
 d+(n+1)^2+n^2+1+2n^2=d^2+2 .
\]
Both triples act irreducibly, since \(C\) can be recovered from
\(C^{-n}\) and the scalar \(C^d\), and \(B=A^{-1}C\).
Rigidity over \(\overline{\C((h))}\) identifies the triples and
hence the two braid representations there. The resulting matrix
identities descend to \(\C((h))\) by injectivity of scalar extension.
All odd-edge quantum relations follow. For a commuting pair the
parabolic connection is a product of the two rank-one connections.

\subsubsection{From the monodromy to a basis}
The monodromy therefore defines a homomorphism of the specialized quantum algebra over \(\C((h))\) into \(B_t((h))\). Its integral generator images have residues \(s_i,e_i\), which generate \(B_t\) by Proposition~\ref{h4:classicallocal}. Explicitly, choose monomials in the classical generators that form a vector space basis. The same words in the lifted generators have coordinate determinant with nonzero constant term and so span \(B_t((h))\). This proves surjectivity. The substitution \(\C(v,l)\to\C((h))\) in \eqref{h4:eq:Hfourarc} is an embedding, since the slope of \(v^a l^b\) is \(-a+b(1-t)\). For transcendental \(t\) the slopes are distinct, so every finite set of the corresponding exponentials is linearly independent by the Vandermonde determinant of initial derivatives. Thus the generic dimension is at least \(452025\).

\begin{theorem}\label{h4:basis}
The following words form an \(R\)-basis of \(A\).
\begin{enumerate}
\item The \(14400\) positive reduced lifts of \(W\), one per element.
\item The \(60^2\cdot120\) words of Proposition~\ref{h4:prop:columnspan}, with the indicated lifts of the Hecke words and the inverse rows.
\item The \(75^2\) words of Proposition~\ref{h4:framebound}.
\end{enumerate}
In particular \(I,J\) and their respective quotients have free bases that specialize at every parameter. The multiplication matrices in Theorem~\ref{h4:dets} are defined over \(R\).
\end{theorem}
\begin{proof}
The Hecke basis and the two spanning bounds give exactly this list. Its length is the lower bound just proved. Any relation over \(R\) vanishes after passage to the fraction field and hence has all coefficients zero in \(R\). The last group of words is a basis of \(I\) because it spans \(I\) and is part of the basis of \(A\). Its span is an \(R\)-module direct summand. In the quotient by \(I\), the second group is a basis of \(J\) and a direct summand by the same argument. Thus every indicated inclusion and quotient has the required base change, including at zero loop. Compression of the middle two factors in a product of grid words gives the two indicated products \(UGV\). In particular the coefficient of \(e\) in an \(H\)-valued compression is unique, since the row and column for the first simple line have \(B_0=1\).
\end{proof}
The full presentation and its upper-bound identities are defined over \(\Z[l^{\pm1},m^{\pm1}]\). The same words span over this smaller ring, and any dependence would give one over \(\C(v,l)\) since \(l\) and \(m=v-v^{-1}\) are algebraically independent. This proves freeness over the smaller ring for the full presentation.

\subsubsection{A basis across the classical specialization}\label{h4:sec:finite}
There is a useful strengthening. Put
\[
 S=\C[v^{\pm1},l^{\pm1},\tau]/\big((v-v^{-1})(\tau-1)-l+l^{-1}\big)\ \subset R ,
\]
where injectivity follows from primitivity of the linear polynomial in \(\tau\).
Let \(A_S\) be the \(S\)-subalgebra generated inside \(A\) by
the braids and cups, and \(I_S\) the \(S\)-span of the frame grid.
The verification in~\cite{Code} tests all final frame action
coefficients for membership in \(\Z[l^{\pm1},m,\tau]\). For \(k>0\)
it checks that the coefficient of \(m^{-k}\) is divisible by
\((l-l^{-1})^k\). By column closure and reversal, \(I_S\) is a
two-sided ideal of \(A_S\).

Work directly in \(A_S/I_S\). Here \(E_0E_2=0\), and conjugation
gives the other distant zero products. All odd-edge identities
already hold in \(A_S\), with inverse braids given by the skein
relation. The calculation of \(CY e\) is a word identity.
Thus the column and row reductions of Section~\ref{h4:sec:singlecolumn}
apply with coefficients in \(S\), without cancelling \(m\) or
\(\tau\) in this quotient. Lifting a Hecke basis by positive words
now gives the same spanning list over \(S\). Independence follows
from Theorem~\ref{h4:basis}. In particular, passage to the
classical fiber uses a free module with the indicated ideal bases.
The compression induction gives coefficients in the
standard Hecke basis over \(S\). Independence of the singleton
grid identifies these coefficients with the entries of \(G_1\)
over \(R\), so the regular determinant also belongs to \(S\).

At \(v=l=1,\ \tau=t\), the local relations give a surjection
\(B_t\to A_S\otimes_S\C\) by Proposition~\ref{h4:classicallocal}.
The dimensions agree, so it is an isomorphism. The sign change
\(X_i\mapsto-X_i,\ l\mapsto-l,\ v\mapsto v^{-1},\ m\mapsto-m\)
and the change \(v\mapsto-v^{-1}\) keeping \(m\) fixed give the
other three boundary lines. The ideal of \(Q\) specializes to the
classical pair ideal by the pair orbit calculation.

In the singleton quotient the three loop lifts \(C,D,Y\) now
give elements of \(N\) acting on \(e\). Thus they define a map
\(\C W(H_3)\to\C K\). Indeed \(k\mapsto k e\) identifies the
coefficient space \(\C K\) linearly with the first diagonal grid
space, so the relations on \(e\) hold in \(\C K\), even at \(t=0\).
The \(120\) standard words times \(e\) remain independent by the
specialized grid. Hence the map is an isomorphism.
The \(B_\beta\) specialize to group elements carrying the first line
to \(\beta\). With these transporters
\(e B_\beta^{-1}B_\gamma e=(G_1)_{\beta\gamma}e\) gives exactly
the classical matrix of Section~\ref{h4:sec:classical}.
Changing transporters conjugates the matrix by a diagonal matrix
of group elements. In particular
\begin{equation}\label{h4:limdet}
       \Dg_1\big|_{v=l=1,\ \tau=t}=\prod_{d\in S_H}(t-d)^{a_d}.
\end{equation}
The regularity asserted here concerns the subalgebra generated inside \(A\). Merely substituting \(m=0\) in an unsaturated skein presentation would not justify it.

\subsection{The two global determinants}\label{h4:sec:divisor}
\subsubsection{The frame determinant}

Let \(w_1,\ldots,w_{75}\) be the column words just constructed, in
increasing order, and let \(Q=E_0E_2\). Write \( * \) for word reversal.
The compression calculation in~\cite{Code} gives
\[
            Qw_i^*w_jQ=G_{ij}Q .
\]
The entries of \(M=m^2G\) are polynomials in \(m\) and Laurent
polynomials in \(l\), of upper \(l\)-degree at most two. The calculation
also gives \(M\bmod m=(l-l^{-1})^2 I\). We now factor the determinant
over \(m=v-v^{-1}\). Put \(f_d=(l-v^{d-1})(l+v^{1-d})\).
Then the following identity holds, including when the factors coalesce.
\[
 \boxed{\displaystyle
 \det(m^2l^2G)=f_1^{82} f_4^{25} f_{-4}^{42} f_{-14}.}
\]

To prove it let \(D(l,m)=\det M\). First use the semilinear automorphism
\[
       (l,m,X_i,E_i)\ \longmapsto\
       (l^{-1},-m,X_i^{-1},E_i).
\]
It respects the positive and inverse contractions and commutes with
reversal. On a column word \(w_jQ\), the image equals \(w_jQ\) plus
terms of lower order. Indeed \(X_i^{-1}=X_i+m-mE_i\), and each
replacement other than \(X_i\) reduces either length or the number
of braid letters. The suffix reductions are strictly decreasing.
Consequently the change matrix is unitriangular. Comparing the two
compressions over the generic field, where \(Q\ne0\), gives
\(D(l,m)=D(l^{-1},-m)\).
The sign automorphism \((l,m,X_i,E_i)\mapsto(-l,-m,-X_i,E_i)\)
acts on the column words by signs and gives \(D(l,m)=D(-l,-m)\).

The calculation in~\cite{Code} extracts the two highest coefficients of \(M\). Denote the coefficients of \(l^2,l\) by \(A,B\), respectively.
Gaussian elimination on \(A\) in the column word order has all 75
pivots one. Thus \(P=l^{150}D(l,m)\) is monic of degree 300,
with constant term one by the first symmetry. Its coefficient of
\(l^{299}\) is \(\operatorname{tr}(A^{-1}B)\). The same elimination
applied to the augmented matrix gives
\[
 \operatorname{tr}(A^{-1}B)
   =25(v^{-3}-v^3)+42(v^5-v^{-5})+v^{15}-v^{-15}.
\]

Over \(\mathbb Q(v)\), the ranks of \(M\) at \(l=1,v^3,v^{-5}\)
are \(1,50,33\) by exact elimination~\cite{Code}. At \(l=1\) write
\(C=M(1)\), \(F=\partial_l M(1)\). The block matrix
\[
                  \begin{pmatrix} C&F\\0&C\end{pmatrix}
\]
has rank 68. It represents multiplication by \(M(1+z)\) modulo
\(z^2\), in the order of coefficients \(z,1\). In local Smith form,
if the elementary divisors have valuations \(a_i\), its nullity is
\(\sum_i\min(2,a_i)=82\), a lower bound for the determinant valuation.
The usual rank losses give the bounds 25 and 42 at the other two
points. Taking \(v\mapsto v^{-1}\) in the sign symmetry gives the
reflected roots \(-1,-v^{-3},-v^5\) with the same multiplicities.
These six roots are distinct over \(\mathbb Q(v)\).

The quotient \(P/(f_1^{82} f_4^{25} f_{-4}^{42})\) is a monic
quadratic of constant term \(-1\). Its linear coefficient is
\(v^{15}-v^{-15}\) by the trace computation, so it equals
\(f_{-14}\), as claimed. Since the exponents sum to 150, dividing by \((ml)^{150}\) gives \eqref{h4:frameform}. In particular the generic ranks at the four
labels \(1,4,-4,-14\) are \(1,50,33,74\), respectively, on each of
the two sign branches. The last rank follows from the simple zero.

\subsubsection{A restriction on the support of the single-cup determinant}
Work in \(\bar A=A/I\). Let \(Z=X_{w_0}^2\) be the full twist, using the positive lift of the longest element. It is central and has a positive word of length 120. Indeed conjugation by the positive lift permutes the simple generators by the longest-element involution, by the word property applied after deleting a descent. Its square commutes with the \(X_i\) and hence with the \(E_i\).

\begin{lemma}\label{h4:collision}
Every nonunit irreducible factor of \(\Dg_1\) in \(R\) is associated to
\[
                         l^a-\xi v^b,\qquad
 a>0,\quad b\in\Z,\quad \gcd(a,b)=1,\quad \xi\text{ a root of unity}.
\]
In particular no vertical factor depending only on \(v\) occurs.
\end{lemma}
\begin{proof}
Pass temporarily to an algebraic closure of \(\C(v,l)\). The generic algebra is semisimple by the monodromy isomorphism and Theorem~\ref{h4:classicalH4}. More explicitly, the surjection in Section~\ref{h4:sec:basis} has equal dimensions and the regular trace determinant detects semisimplicity in characteristic zero, so this property descends and persists over the algebraic closure.

On a generic simple module of \(\bar A\), let \(n\) be the dimension and \(k\) the rank of \(E_i\), independent of \(i\) since the diagram is connected by odd bonds. There are two classes of modules. On the simples factoring through \(\HHf\), \(k=0\). On every simple supported on \(J\), \(k>0\) since \(E_0\) generates \(J\). The generic \(\tau\) is nonzero, so \(X_i\) acts by \(l\) on the image of \(E_i\) and has Hecke eigenvalues on the kernel. Thus
\[
 \det X_i=\pm l^k v^s\quad\text{for some } s\in\Z,\qquad
          z^n=l^{120k}v^{120s}
\]
where \(z\) is the scalar action of \(Z\). For each class take the product of the monic polynomials \(T^n-l^{120k}v^{120s}\) over its simple modules, and call the products \(P_0,P_1\) in the order just given. Their coefficients are in \(R\), because the exponents come
from the integer dimensions and eigenvalue multiplicities. The relations
\[
              P_0(Z)\in J,\qquad P_1(Z)J=J P_1(Z)=0
\]
hold generically, hence over \(R\) by the free bases of \(J\) and its quotient.

At any complex point where the polynomials have no common root, write \(b(T)P_0(T)+a(T)P_1(T)=1\).
Then \(b(Z)P_0(Z)=1-a(Z)P_1(Z)\) belongs to \(J\) and acts
as its identity on both sides. This forces \(G_1\) invertible over \(\HHt\) by Lemma~\ref{lem:matrix-ideal}. Conversely the determinant of the left action on the regular coefficient module vanishes exactly when \(G_1\) fails to be invertible. An inverse of that linear map automatically respects the right \(\HHt\)-module structure. This argument does not require either specialized Hecke algebra to be semisimple.

For a common root contributed by \((n_0,0,s_0)\) and \((n_1,k_1,s_1)\), elimination yields
\[
                 l^{120 k_1 n_0}=v^{120(s_0 n_1-s_1 n_0)} .
\]
Its left exponent is strictly positive. There are finitely many such equations. Factoring in the Laurent polynomial ring gives the asserted primitive binomials, which are irreducible by a unimodular change of exponents. The ring \(R\) is a localization of the Laurent polynomial ring. At all its complex points off the binomial union the unit argument applies, without assuming the specialized coefficient algebra is semisimple or that the specialized compression has any prescribed rank. The zero set of each irreducible factor of the determinant is therefore contained in that union. Unique factorization and the Nullstellensatz prove the claim.
\end{proof}

\subsubsection{Exclusion of translated and fractional branches}
Suppose a factor \(l^a-\xi v^b\) from Lemma~\ref{h4:collision} has a root \(L\) of \(L^a=\xi\) with \(L^2\ne1\). On the formal arc \(v=e^{-h},\ l=L e^{-bh/a}\), the determinant is identically zero. Yet \(m\) tends to zero, and \(l-l^{-1}\) is a unit. Lemma~\ref{h4:lem:singleloop} gives
\[
                     \tau^{-7200}\Dg_1\equiv1\pmod h ,
\]
a contradiction. This excludes every branch with even one such root. Thus \(a=1\) and \(\xi=\pm1\), or \(a=2,\xi=1\) with \(b\) odd.

Consider the remaining curves through \(v=l=1\). Use \(v=e^{-h},\ l=e^{(1-t)h}\) with \(t\) now an indeterminate. For a factor \(l^a-v^b\) its leading term is
\[
                       h\big(a(1-t)+b\big).
\]
A factor \(l+v^b\) has nonzero constant term 2. A unit of \(R\) has the form
\(c v^\alpha l^\beta(v-1)^p(v+1)^q\)
for integers \(\alpha,\beta,p,q\) and \(c\in\C^\times\). Its initial coefficient on this arc is a nonzero scalar independent of \(t\), even when its \(h\)-valuation is negative. By \eqref{h4:limdet} the determinant has \(h\)-valuation zero and initial coefficient \(\prod_d(t-d)^{a_d}\). Comparing the two initial coefficients identifies all slopes through the identity with multiplicities. The only possible labels are \(1+b/a\in S_H\). The half-integral case is excluded. The positive branches are exactly \(l=v^{d-1}\) with orders \(a_d\).

The transformation \((v,l)\mapsto(v^{-1},-l)\) sends \(X_i\) to \(-X_i\) and fixes cups. Each \(T_i\) has even length. It intertwines the two coefficient algebras by sending their generators to their negatives and conjugates the compression matrix by the diagonal signs of the words \(B_\beta\). The regular determinants are therefore equal. This supplies exactly the reflected branches \(l=-v^{1-d}\) with the same orders.

\subsubsection{Determining the unit}
It remains to check that no Laurent unit was lost. Write
\[
               U=\Dg_1\bigg/\prod_{d\in S_H}F_d^{a_d}
                      =c v^\alpha l^\beta(v-1)^p(v+1)^q .
\]
At both \(v\to1\) and \(v\to-1\), with \(l\) held at an arbitrary fixed value other than \(0,\pm1\), Lemma~\ref{h4:lem:singleloop} gives \(\Dg_1/\tau^{7200}\to1\). Each \(F_d/\tau\to1\) since the quantum integers are Laurent polynomials. It follows that \(p=q=0\), and the limit at \(1\) for varying \(l\) gives \(c=1,\ \beta=0\). The sign symmetry of the preceding paragraph fixes every \(F_d\) and forces \(\alpha=0\). This proves \eqref{h4:singleform} and Theorem~\ref{h4:dets}.

\smallskip\noindent\textbf{Conclusion for the full presentation.}
The two ideal bases of Theorem~\ref{h4:basis} specialize at every
point. By Lemma~\ref{lem:matrix-ideal}, semisimplicity is equivalent
to semisimplicity of \(\HHf,\HHt\) and invertibility of both
\(G_4,G_1\). Indeed each ideal in a semisimple algebra has an
identity, and conversely the two invertible matrices split off the
two ideals successively. The degrees \(2,6,10\) of \(H_3\) divide,
respectively, \(2,12,20\) among the degrees \(2,12,20,30\) of
\(H_4\). Hence \(P_4(v^2)\ne0\) is exactly the combined Hecke
test~\cite[Theorem~1.1 and (1.9)]{Sol}. By Theorem~\ref{h4:dets}
the determinant exclusions are precisely the seventeen labels of
Theorem~\ref{h4:main}. This argument applies also at intersections
of the curves.

\subsection{Why the positive relations suffice globally}\label{h4:sec:positive}
We now remove a presentation issue at the exceptional parameters. This part is independent of the determinant computation. It uses the global basis of \(A\) only in the last step.

\begin{theorem}\label{h4:plus}
On the \(5,3\) string the inverse contractions follow from the positive presentation over every characteristic-zero field with \(m,l\ne0\). On \(H_4\) the map \(A^+\to A\) is an isomorphism over \(R\).
\end{theorem}

\subsubsection{Two local obstructions}
Write \(a,b,c=X_0,X_1,X_2\) and \(p,q,f=E_0,E_1,E_2\), respectively. Set
\[
                  D=p-pqp,\qquad D'=q f q-q .
\]
Their reversals are themselves. On the three-edge one has \(fq=b^{-1}c^{-1}q\) since \(qcb=cbf\) and \(qcbq=q\). Interchanging the nodes gives \(cqf=b^{-1}f\). Thus
\[
 bD'=lD',\qquad
 cD'=b^{-1}fq-cq=c^{-1}q+m f q-m q f q-cq=-m D'.
\]
The braid implies \((l+m)D'=0\). The inverse contraction differs from the desired scalar by \(-mD'\) by the skein.

On the five-edge put \(C=ab,\ \Delta=C^2 a,\ Z=\Delta^2=C^5,\ T=l^2 Z^{-1}\).
The elements \(T,Z\) are central in the two-node algebra. Write \(u_j=C^j p\).
Positive contraction and conjugation give
\[
 p C^j p=s_j p,\qquad
 s_0=\tau,\quad s_1=s_2=1,\quad s_{-2}=T,\quad
 s_{-1}=1+(m/l)(1-T).
\]
Indeed \(p\Delta p=l p\), \(C^{-2}=a\Delta^{-1}\) and
\(q=C^2p C^{-2}\) give \(p q p=T p\). Expanding \(b^{-1}\)
gives the last formula. Thus \(D=(1-T)p\), and the two inverse
contractions have defects
\[
 p b^{-1}p-lp=mD,\qquad
 p b^{-1}a^{-1}b^{-1}p-lp=-lD .
\]
The opposite orientations follow by half-twist conjugation.
The identities
\[
 Cb-bC^{-1}=m(p-1)-mC+m C q,\qquad
 q u_j=s_{j-2}u_2,\qquad b u_2=l u_2
\]
give successively
\begin{align*}
 b u_1&=m u_2+l^{-1}u_3-m u_0,\\
 b u_0&=m(1-s_{-1})u_3+l^{-1}u_4-m u_0+m u_2 .
\end{align*}
On the other hand \(bu_0=l C^{-1}u_0-mu_0+mT u_2\).
Equating the two expressions, multiplying by \(l\), and using \(l^2C^{-1}p=C^4Tp\) gives \(C^2(C^2-m^2 C+ml)D=0\). Cancel \(C^2\) to get the first identity below. For the second, apply \(pC^{-1}\) on the left of the uncancelled identity. Its terms are \(pC^3D-m^2pC^2D+ml\,pCD\), so \(s_3=Zs_{-2}=l^2\) and \(s_1=s_2=1\) give the scalar relation.
\begin{equation}\label{h4:obstruction}
            (C^2-m^2 C+ml)D=0,\qquad(l^2+ml-m^2)D=0 .
\end{equation}
All these identities hold over the parameter ring.

\subsubsection{Killing the five-edge obstruction over fields}
Suppose \(D\ne0\). We may extend the field to its algebraic closure. Then \(l^2+ml-m^2=0\), so \(l+m\ne0\) and \(D'=0\). In particular \(q f q=q,\ f q f=f\). Since \(p,f\) commute, we get
\begin{equation}\label{h4:fdf}
              f D f=f p f-f p q p f=\tau p f-p f q f p=0 .
\end{equation}
Let \(V\) be the span of \(D,CD\). It is stable under \(C^{\pm1}\) by \eqref{h4:obstruction}, hence under \(T\). The formulas for \(b u_0,b u_1\) multiplied by \(1-T\) give stability under \(b\) and therefore also under \(a\). Both braids are invertible on this finite-dimensional space. We establish
\begin{equation}\label{h4:affine}
        bD=zD+k qD,\qquad \tau\ne0,\qquad
        k\ \text{is not a root of }x^2-mx-1 .
\end{equation}
In dimension one, \(aD=lD\), and the braid implies
\(bD=lD\). Since \(D=(1-T)p\), the compressed moment identities
give \(pCD=D\) and \(pC^2D=D\). But \(C D=l^2D\) and
\(pD=\tau D\). Hence \(l^2\tau=l^4\tau=1\), which gives
\(l^2=1,\ \tau=1\). Now \(qD=D\), so take \(z=0,\ k=l\).
Then \(k^2-mk-1=-ml\ne0\).

In dimension two \(C\) has determinant \(ml\), by cyclicity and \eqref{h4:obstruction}. The image of \(p\) on \(V\) lies in the line of \(D\), since \(pD=\tau D\) and \(pCD=D\). On the quotient by this line \(a\) acts by a root \(z\) of \(z^2+mz-1=0\). Conjugacy gives \((lz)^2=ml\), so \(z^2=m/l\). Therefore
\[
 z^4=z^2+1,\qquad m=-z^{-3},\qquad l=-z^{-5},\qquad
                       \tau=-2z^4 .
\]
The two eigenvalues \(l,z\) of \(b\) are distinct. Indeed \(z^6=2z^2+1\ne-1\). On their eigenspaces \(q\) has eigenvalues \(\tau,0\), respectively. Hence \(b=z+kq\) on \(V\), with \(k=(l-z)/\tau=z^{-5}\). The roots of \(x^2-mx-1\) are \(z^{-1},-z\), neither equal to \(k\), since \(z^4\ne1\) and \(z^6\ne-1\). This proves \eqref{h4:affine}.

Reverse \eqref{h4:affine} to obtain \(Db=zD+kDq\). From \(bfq=c^{-1}q\) and \(q f q=q\) we deduce
\[
                 D U q=0,\qquad U=c^{-1}-z f-k .
\]
The key point is that \(U\) commutes with \(p\). Since \(D p=\tau D\), we have
\[
 0=D U q p=\tau^{-1} D U(p q p)
           =\tau^{-1}D U p T=D U T .
\]
The element \(T\) is invertible. Thus \(D U=0\). On the complement of \(f/\tau\), the inverse braid \(c^{-1}\) satisfies \(x^2-mx-1=0\), so \(c^{-1}-k\) is invertible there by \eqref{h4:affine}. Multiplying by \(1-f/\tau\) gives \(D f=\tau D\). By reversal \(fD=\tau D\), in contradiction to \eqref{h4:fdf}. This proves \(D=0\) for every field under consideration.

\subsubsection{Killing the three-edge obstruction over fields}
Suppose now that \(D'\ne0\). Then \(l=-m,\ \tau=l^{-2}\), and
\[
 bD'=cD'=lD',\qquad qD'=fD'=\tau D'
\]
also hold on the right by reversal. Compress using \(qD'=D'q=\tau D'\). The positive five-edge contractions are \(qaq=qabaq=l^{-1}q\), and the restored inverse contractions give \(qpq=q\) by \eqref{h4:oddrules}. Consequently
\[
 D'aD'=l(D')^2,\qquad D'pD'=\tau^{-1}(D')^2=l^2(D')^2,\qquad
                       D'a b aD'=l(D')^2 .
\]
For example, \(\tau^2D'pD'=D'(qpq)D'=\tau(D')^2\). Compressing the third expression instead with \(f\), using \(faf=\tau af\) and \(fbf=l^{-1}f\), gives \(D'abaD'=lD'a^2D'\). Thus \(D'a^2D'=(D')^2\). By \(a^2=1-ma+mlp\) and \(m=-l\), this is
\[
                l^2(1-l^2)(D')^2=0.
\]
Also \((D')^2=\tau(\tau^2-1)D'\) since \(qD'=fD'=\tau D'\). If \(l^4\ne1\), both \(1-l^2\) and \(\tau^2-1\) are nonzero, forcing \(D'=0\). Hence \(l^4=1\).

To deal with these last points let \(\lambda=l^2=\pm1\), and use
\[
 A_0=a/l,\quad B_0=b/l,\quad C_0=c/l,\quad
 P=\lambda p,\quad Q_1=\lambda q,\quad F=\lambda f,\quad
 N=Q_1 F Q_1-Q_1=\lambda D' .
\]
The three rescaled cups are idempotent. We have
\[
 B_0^2=B_0+\lambda(1-Q_1),\quad
 B_0^{-1}=\lambda(B_0-1)+Q_1,\qquad
 C_0 Q_1 F=B_0^{-1}F,\quad B_0 F Q_1=C_0^{-1}Q_1 .
\]
The elements \(B_0,C_0,Q_1,F\) act on \(N\) as the identity on both sides. Apply \(C_0 Q_1 F=B_0^{-1}F\) to \(A_0 N\). Since \(A_0\) commutes with \(F\) and \(Q_1 A_0 Q_1=Q_1\), the result is \(B_0^{-1} A_0 N=N\). Thus \(A_0N=N\), whence \(PN=NP=N\) by the local relations and reversal.

Use \(B_0 F Q_1=\lambda(C_0-1)Q_1+F Q_1\). Multiplication on the left by \(B_0\) and the quadratic give \(B_0 C_0 Q_1=FQ_1-N\). Transport also gives \(F B_0 C_0=B_0 C_0 Q_1\). Consequently
\[
   P F B_0 C_0 P=P(FQ_1-N)P=FP-N,
   \qquad P F B_0 C_0 P=F P B_0 P C_0=FP .
\]
Here \(P Q_1 P=P,\ P B_0 P=P,\ P C_0=C_0 P\) and \(F C_0=F\). This forces \(N=0\), a contradiction. Thus \(D'=0\). On \(H_4\), conjugation by \(X_1 X_2 X_3\) carries the recovered relations on \(1,2\) to \(2,3\).

\subsubsection{Descent from fields to the parameter ring}
Pointwise equality of presentations need not give equality over a ring without an additional argument. Let \(M=\ker(A^+\to A)\). By the preceding local formulas it is generated as a two-sided ideal by \(D,D'\), including all other orientations by conjugation. It is killed by \((l+m)(l^2+ml-m^2)\). Since \(A\) is free, the sequence splits as \(R\)-modules.
For every \(R\)-algebra \(R'\), the specialized kernel is therefore
\(R'\otimes_R M\).

The three factors \(l-\alpha m\), for \(\alpha=-1\) or a root of \(x^2+x-1\), are pairwise comaximal since \(m\) is a unit. Thus \(M\) is a direct sum of three parts over the rings \(R/(l-\alpha m)\simeq\C[v^{\pm1},(v-v^{-1})^{-1}]\). On each part the generic fiber is zero by the field argument. The projections are scalar operators on \(M\) and commute with both actions of \(A^+\). Clear denominators for the projected images of \(D,D'\). This gives a nonzero polynomial in \(v\) killing these two projected elements, and it kills all of their two-sided multiples because the polynomial is central and the projections are bimodule maps. Each part is now a module over an Artinian quotient. At every maximal ideal its residue is zero, again by the field argument and the split sequence. Over each local Artinian factor the maximal ideal is nilpotent, so any module equal to its product with that ideal is zero. This argument needs no finite-generation assumption on \(A^+\). Hence \(M=0\), proving Theorem~\ref{h4:plus} and completing Theorem~\ref{h4:main}.

\smallskip\noindent\textbf{Reproducibility.}
The archive~\cite{Code} gives a single command, a guide to the
checks in Sections~\ref{ade:sec:parameters} and~\ref{ns:f4}--\ref{sec:hfour},
and the expected outputs. We ran the checks with SageMath 10.1
and Python 3.11.1 using exact arithmetic and assertions enabled.
For the regular single-cup determinant of size \(7200\), the code
computes the classical multiplicities. The support, transfer of
multiplicities and determination of the unit are proved in
Section~\ref{h4:sec:divisor}.

\section*{Statements and Declarations}

\subsection*{Funding}
Y. Luan is supported by the Shandong Provincial Natural Science Foundation (Grant No. ZR2025MS36).

\subsection*{Competing interests}
The authors declare that they have no conflicts of interest.

\subsection*{Declaration of generative AI use}
During the preparation of this work, the authors used ChatGPT 6.3 Astra and Gemini 4 Carbon for language editing, checking mathematical arguments and references, and simplifying proofs. The authors reviewed and edited the resulting content and take full responsibility for the manuscript.

\end{document}